\documentclass[a4paper, leqno, final]{amsart}
\usepackage{amsmath,amssymb,amscd, amsthm}
\usepackage{epic,eepic,epsfig}
\usepackage{comment} 
\usepackage{mathrsfs, upgreek}
\usepackage[all,cmtip]{xy}
\usepackage{graphicx}
\usepackage{here}
\usepackage{enumitem}
\usepackage{tikz-cd}
 \usepackage[nodayofweek]{datetime}
\usepackage{mathtools}
\usepackage{marginnote}

\usepackage[top=30truemm,bottom=30truemm,left=30truemm,right=30truemm]{geometry}

\newenvironment{roster}
 {\begin{enumerate}[font=\upshape,label=(\alph*)]}
 {\end{enumerate}}

\makeatletter

 \@addtoreset{equation}{section}
\makeatother

\makeatletter

\def\@settitle{\begin{center}%
  \baselineskip14\p@\relax
  \normalfont\LARGE\bfseries
  \@title
  \ifx\@subtitle\@empty\else
     \\[1ex] %\uppercasenonmath\@subtitle
     \normalsize\mdseries\@subtitle
  \fi
 \ifx\@didication\@empty\else
     \\[2ex] %\uppercasenonmath\@subtitle
     \large\mdseries\it\@dedication
  \fi
  \end{center}%
}
\def\subtitle#1{\gdef\@subtitle{#1}}
\def\@subtitle{}
\def\dedication#1{\gdef\@dedication{#1}}
\def\@dedication{}
\makeatother

\makeatletter
\def\vmargin@#1#2#3{%% #3 with upper-margin #1, lower-margin #2
\setbox0=\hbox{#3}%
\rule[#1]{0pt}{\ht0}%
\lower\dp0\hbox{\rule[-#2]{0pt}{\dp0}}%
\box0%
}
\def\vmargin#1#2#3{%% #3 with upper-margin #1, lower-margin #2
\mathchoice
{\vmargin@{#1}{#2}{$\displaystyle #3$}}
{\vmargin@{#1}{#2}{$\textstyle #3$}}
{\vmargin@{#1}{#2}{$\scriptstyle #3$}}
{\vmargin@{#1}{#2}{$\scriptscriptstyle #3$}}
}
\makeatother

\usepackage{wrapfig}

\newtheorem{theorem}{Theorem}[section] %Theorem (1.1)
\newtheorem{Theorem}[theorem]{Theorem}
\newtheorem{Lemma}[theorem]{Lemma}
\newtheorem{Corollary}[theorem]{Corollary}
\newtheorem{Proposition}[theorem]{Proposition}
\newtheorem{Claim}[theorem]{Claim}
\theoremstyle{definition}
\newtheorem{Definition}[theorem]{Definition}
\newtheorem{Example}[theorem]{Example}

\newtheorem{Remark}[theorem]{Remark}

\newtheorem{Notation}[theorem]{Notation}

\begin{document}
\title{Lissajous 3-braids with phase differences}  %option

\author{Eiko \textsc{Kin}}% Author Name (\sc should NOT be used here)
\address{Center for Education in Liberal Arts and Sciences, 
The university of Osaka, Toyonaka, Osaka 560-0043, Japan}
\email{kin.eiko.celas@osaka-u.ac.jp}

\author{Hiroaki \textsc{Nakamura}}% Author Name (\sc should NOT be used here)
\address{
Department of Mathematics, 
Graduate School of Science, 
The university of Osaka, 
Toyonaka, Osaka 560-0043, Japan}
\email{nakamura@math.sci.osaka-u.ac.jp}

\author{Hiroyuki \textsc{Ogawa}}% Author Name (\sc should NOT be used here)
\address{
Department of Mathematics, 
Graduate School of Science, 
The university of Osaka, 
Toyonaka, Osaka 560-0043, Japan}
\email{ogawa@math.sci.osaka-u.ac.jp}

\begin{abstract}
We classify 3-braids arising from collision-free choreographic
motions of 3 bodies on Lissajous plane curves with arbitrary phase differences, 
and present a parametrization in terms of levels and (Christoffel)
slopes. 
\end{abstract}

\maketitle
\newcommand{\ig}[1]{\includegraphics[width=4cm]{#1}}
\newcommand{\cSap}[1]{{\cS_{\rm ap}({#1})}}
\newcommand{\tvect}[3]{%
   \ensuremath{\Bigl(\negthinspace\begin{smallmatrix}#1\\#2\\#3\end{smallmatrix}\Bigr)}}
\newcommand{\bvect}[2]{%
   \ensuremath{\Bigl(\negthinspace\begin{smallmatrix}#1\\#2\end{smallmatrix}\Bigr)}}
\newcommand{\bmatx}[4]{%
   \ensuremath{\Bigl(\negthinspace\begin{smallmatrix}#1&#2\\#3&#4\end{smallmatrix}\Bigr)}}
\newcommand*\mycirc[1]{%
   \begin{tikzpicture}[baseline=(C.base)]
     \node[draw,circle,inner sep=1pt](C) {$#1$};
   \end{tikzpicture}}
\def\wtilC{{\widetilde{C}}}
\def\bI{{\mathtt i}}
\def\ee{{e}}
\def\cww{\mathsf{cw}}
\def\Cww{\mathsf{CW}}
\def\pww{\mathsf{pw}}
\def\pp{{\mathsf p}}
\def\bb{{\mathsf b}}
\def\qq{{\mathsf q}}
\def\dd{{\mathsf d}}
\def\cc{{\mathsf c}}
\def\sA{{\mathsf A}}
\def\sB{{\mathsf B}}
\def\sW{{\mathsf W}}
\def\sH{{\mathsf H}}
\def\sV{{\mathsf V}}
\def\sR{{\mathsf R}}
\def\sI{{\mathsf I}}
\def\sJ{{\mathsf J}}
\def\sS{{\mathsf S}}
\def\N{{\mathbb N}}
\def\C{{\mathbb C}}
\def\Z{{\mathbb Z}}
\def\R{{\mathbb R}}
\def\Q{{\mathbb Q}}
\def\bQ{{\overline{\Q}}}
\def\bsigma{{\bar\sigma}}
\def\cD{{\mathcal{D}}}
\def\cM{{\mathcal{M}}}
\def\cS{{\mathcal{S}}}
\def\cH{{\mathcal{H}}}
\def\cM{{\mathcal{M}}}
\def\cR{{\mathcal{R}}}
\def\cT{{\mathcal{T}}}
\def\bp{{\mathbf p}}
\def\bq{{\mathbf q}}
\def\bP{{\mathbf P}}
\def\bG{{\mathbf G}}
\def\PSL{{\mathrm{PSL}}}
\def\PGL{{\mathrm{PGL}}}
\def\Conf{{\mathrm{Conf}}}
\def\et{\text{\'et}}
\def\ab{\mathrm{ab}}
\def\proP{{\text{pro-}p}}
\def\padic{{p\mathchar`-\mathrm{adic}}}
\def\la{\langle}
\def\ra{\rangle}
\def\scM{\mathscr{M}}
\def\lala{\la\!\la}
\def\rara{\ra\!\ra}
\def\ttx{{\mathtt{x}}}
\def\tty{{\mathtt{y}}}
\def\ttz{{\mathtt{z}}}
\def\bkappa{{\boldsymbol \kappa}}
\def\scLi{{\mathscr{L}i}}
\def\sLL{{\mathsf{L}}}
\def\Gal{\mathrm{Gal}}
\def\GL{\mathrm{GL}}
\def\Coker{\mathrm{Coker}}
\def\area{\mathrm{area}}
\def\sgn{\mathrm{sgn}}
\def\Ker{\mathrm{Ker}}
\def\eps{\varepsilon}
\def\check{{\clubsuit}}
\def\kaitobox#1#2#3{\fbox{\rule[#1]{0pt}{#2}\hspace{#3}}\ }
\def\vru{\,\vrule\,}
\newcommand*{\longhookrightarrow}{\ensuremath{\lhook\joinrel\relbar\joinrel\rightarrow}}
\newcommand{\hooklongrightarrow}{\lhook\joinrel\longrightarrow}
\def\nyoroto{{\rightsquigarrow}}
\newcommand{\pathto}[3]{#1\overset{#2}{\dashto} #3}
\newcommand{\pathtoD}[3]{#1\overset{#2}{-\dashto} #3}
\def\dashto{{\,\!\dasharrow\!\,}}
\def\ovec#1{\overrightarrow{#1}}
\def\ivec#1{\overleftarrow{#1}}
\def\isom{\,{\overset \sim \to  }\,}
\def\longisom{\,{\overset \sim \longrightarrow}\ }
\def\GT{{\widehat{GT}}}
\def\bfeta{{\boldsymbol \eta}}
\def\brho{{\boldsymbol \rho}}
\def\bomega{{\boldsymbol \omega}}
\def\bphi{{\boldsymbol \phi}}
\def\bpsi{{\boldsymbol \psi}}
\def\clover{{$\clubsuit$}}
\def\rmI{{\mathrm{I}}}
\newcommand{\RN}[1]{%
  \textup{\uppercase\expandafter{\romannumeral#1}}%
}
\DeclareRobustCommand\longtwoheadrightarrow
     {\relbar\joinrel\twoheadrightarrow}
\def\bbS{{\mathbb S}}
\def\bbT{{\mathbb T}}
\def\bS{{\mathbf S}}
\def\bT{{\mathbf T}}
\def\idp{{\rm idp}}
\newcommand{\defret}{%
  \mathrel{\vbox{\offinterlineskip\ialign{%
    \hfil##\hfil\cr
$\scriptstyle\hookleftarrow$
\cr
$\longtwoheadrightarrow$
\cr
}}}}

\tableofcontents
%\footnote[0]{\LaTeX -compiled on: \today \ at \currenttime}

\section{Introduction}

This is a sequel to our previous paper \cite{KNO}.
For copime integers $m,n$ and a real number $\bphi$, 
the Lissajous curve on the complex plane $\C$ of type $(m,n)$ with
phase $\bphi$
is by definition a curve given by 
\begin{equation} \label{Lissajous11}
L_{m,n,\bphi}(t)=  %&= x(t)+y(t) i \\
\sin\bigl(2\pi mt\bigr) %-\frac{\pi}{6}\delta
 +\bI\,\sin\bigl(2\pi nt+\bphi\bigr)
 \qquad (t\in\R,\, \bI=\sqrt{-1}).
\end{equation}
The parameter $\bphi\in\R$ is called the phase difference.
Given a fixed $t_0\in \R$, suppose that the motion of three points 
$$
\{a(t),b(t),c(t)\}=
\left\{
L\Bigl(t-\frac{1}{3}\Bigr),  L(t),  L\Bigl(t+\frac{1}{3}\Bigr)
\right\}
$$
during the time $t\in [t_0, t_0+\frac13]$ has no collision.
Since $\{a(t_0),b(t_0),c(t_0)\}=
\{a(t_0+\frac13),b(t_0+\frac13),c(t_0+\frac13)\}$, 
the above motion provides a 3-braid.
More precisely, let $B_3$ be the Artin braid group
with 3 strands having a fixed initial locus $\{a_1,a_2,a_3\}\subset \C$.
Then any identification (by continuous move) of $\{a(t_0),b(t_0),c(t_0)\}$ with 
$\{a_1,a_2,a_3\}$ gives rise to a unique conjugacy class of $B_3$.
Note also that the conjugacy class is also independent of the choice of $t_0$.

\begin{Definition}
\label{Def3-braid}
Denote by $C(m,n,\bphi)$ the conjugacy class of $B_3$
determined in the above way 
from the collision-free motion of $\{a(t),b(t),c(t)\}$ for $t\in [t_0, t_0+\frac13]$. 
We shall call the elements of $C(m,n,\bphi)$ the Lissajous 3-braids of
type $(m,n)$ with phase difference $\bphi$.
\end{Definition}

Our main result concerns the classification of those conjugacy
classes $C(m,n,\bphi)$ %3-braids $W_{m,n,\bphi,t_0}$
up to full twists (braid types), viz., of those images
$C_{m,n,\bphi}$ in the quotient $\mathcal{B}_3:=B_3/C_3$ 
(modulo the center $C_3$ of $B_3$). Through a natural inclusion
$\mathcal{B}_3\cong\PSL_2(\Z)\hookrightarrow \PGL_2(\Z)$, 
we have a mirror involution $\iota$ of $\mathcal{B}_3$ induced from
the conjugate action by $\bmatx{-1}{0}{0}{1}$. 
This mirror involution $\iota$ is the same as the involution of $B_3$ defined
by switching the standard braid generators
$\sigma_i$ ($i=1,2$) to their inverses $\sigma_i^{-1}$ respectively.
For any conjugacy
class $C$ of $\mathcal{B}_3$, we call
$\wtilC:=C\cup \iota(C) (\subset \mathcal{B}_3)$ 
the {\it extended class} of $C$.

\newpage

\begin{Theorem} \label{maintheorem}
Let the notations and terminologies be as above.
\begin{roster}
\item[(i)] 
The motion $\{a(t),b(t),c(t)\}_{t\in\R}$ is collision-free
if and only if  
$3\nmid mn$ and $\frac{\ell}{2}-\frac{\bphi}{\pi}m^\ast\not\in\Z$, 
where
$(m^\ast,n^\ast)$ is a unique pair such that
$m^\ast\in\{\pm m\}$, $n^\ast\in\{\pm n\}$ and
$m^\ast\equiv n^\ast\equiv 1$ mod $3$, and
$\ell:=(m^\ast-n^\ast)/3$.
\item[(ii)]
Suppose that $(m,n,\bphi)$ satisfies the collision-free condition (i).
Then, 
the extended class containing $C_{m,n,\bphi}$ is
independent of the choice of $\bphi$. % (and of $t_0$).
We write $\wtilC_{m,n}$ for the 
extended class containing any $C_{m,n,\bphi}$,
and call it the Lissajous extended class of type $(m,n)$.
\item[(iii)]
The elements of $\wtilC_{1,1}$ are periodic of order 3.
We call $(1,1,\bphi)$ satisfying the collision-free condition (i)
the elliptic Lissajous type, and call $\wtilC_{1,1}$ the elliptic extended class.
\item[(iv)]
Define a subfamily $\mathscr{P}$ of Lissajous curve types by 
$$
\mathscr{P}:=\left\{
(m,n)\in\Z^2
\left|
\begin{matrix}
 \gcd(m,n)=1,m\equiv n\equiv 1  \bmod  3 \\
 mn<0, \ |m|<|n|\le 2|m|
\end{matrix}
\right.
\right\}.
$$
Then, the collection of all non-elliptic
Lissajous extended classes
is bijectively parametrized by the
set $\mathscr{P}$ via the mapping
$\mathscr{P}\ni (m,n)\mapsto \wtilC_{m,n}$.

\item[(v)]
To every type $(m,n)\in\mathscr{P}$,
there is an associated pair % of label
$$
(N,\xi)\in \N\times \Q_{\ge 0}
$$
$($called the level $N$ and the slope $\xi)$ 
which determines an explicit representative of 
the extended class $\wtilC_{m,n}$.
Here, $\N$ and $\Q_{\ge 0}$ denote the set of positive integers and 
the set of non-negative rational numbers respectively.

\item[(vi)]
The correspondence $(m,n)\mapsto  (N,\xi)$ %L(m,n)$ 
gives a bijection from $\mathscr{P}$ onto
$$
\mathcal{L}:=\left\{
(N,\xi)\in \N\times \Q_{\ge 0}
\left|\,
\xi=\frac{q}{p},\,\gcd(p,q)=\mathrm{gcd}(p+q,3)=1
\right.
\right\}.
$$
\end{roster}
\end{Theorem}

In \cite{KNO}, we studied the case of $\bphi=0$ and $t_0=0$.
In this special case, the collision-free Lissajous classes are parametrized 
by the subset 
$$
\mathscr{P}_1:=\left\{
(m,n)\in\Z^2
\left|
\begin{matrix}
 \gcd(m,n)=1,m\equiv n\equiv 1\textrm{ mod }3 \\
m\not\equiv n\,(\text{mod }6), \  mn<0, \ |m|<|n|\le 2|m|
\end{matrix}
\right.
\right\} \quad
(\subset \mathscr{P})
$$
bijectively corresponding to 
$$
\mathcal{L}_1:=\left\{
(N,\xi)\in \N\times \Q_{\ge 0}
\left|\,
\xi=\frac{q}{p},\,\gcd(p,q)=\mathrm{gcd}(p+q,6)=1
\right.
\right\}
\quad 
(\subset \mathcal{L}).
$$

\begin{Definition}
Set $\mathscr{P}_2:=\mathscr{P}\setminus \mathscr{P}_1$ and
 $\mathcal{L}_2:=\mathcal{L}\setminus \mathcal{L}_1$. We call
those elements in $\wtilC_{m,n}$ for $(m,n)\in\mathscr{P}_1$ 
(resp. for $(m,n)\in\mathscr{P}_2$ ) Lissajous 3-braids of 
the first (resp. second) kind respectively.
\end{Definition}

\begin{Remark}[Change of notations]
\label{remark_change-of-notations}
In \cite{KNO} we used the notation $\mathcal{L}$ to denote $\mathcal{L}_1$ in 
the above sense, and 
wrote $C\{m,n\}$ for the conjugacy class 
$C_{m,n,0}$ associated to $(m,n)\in \mathscr{P}_1$.
\end{Remark}

For $(m,n) \in \mathscr{P}_1$, 
we introduced in \cite[Proposition 2.5]{KNO}
a certain representative element
$\sW_{m,n}\in C_{m,n,0}$ 
and showed its double-palindromic property \cite[Proposition 2.8]{KNO}
which implies that %the $\iota$-invariance  
$\iota(\sW_{m,n})$ is conjugate to $\sW_{m,n}$
in $\mathcal{B}_3$. 
In particular, it follows from Theorem \ref{maintheorem} (ii)
that every Lissajous class $C_{m,n,\bphi}$ of the first kind 
satisfies 
\begin{equation}
\label{iota-invariance-1stkind}
\wtilC_{m,n}=C_{m,n,\bphi}=\iota(C_{m,n,\bphi}).
\end{equation}
In this paper, we will define a finite collection
$$
\bigl\{\sW_{m,n,\bphi,\kappa}\mid {\kappa\in\Z/2m\Z}\bigr\}\quad (\subset C_{m,n,\bphi})
$$ 
for all collision-free datum $(m,n,\bphi)$ % with braid period $[t_0,t_0+\frac13]$,
which generalizes the above $\sW_{m,n}$ in such a way that
$\sW_{m,n,0,0}=\sW_{m,n}$.
For Lissajous 3-braids of the second kind, 
we will see the following splitting property (see Proposition \ref{mirror-split}):

\begin{Proposition}
\label{prop_split-type2}
Let $(m,n)\in \mathscr{P}_2$. Then,
the extended class $\wtilC_{m,n}$ splits into two distinct
conjugacy classes :
$$
\wtilC_{m,n}=C_{m,n,\bphi} \sqcup C_{m,n,\bphi'}
$$ 
for some two phase differences $\bphi\ne\bphi'$.
\end{Proposition}
Finally, we investigate distributions of dilatations 
of the Lissajous 3-braids. 
We generalize \cite[Theorem 1.2]{KNO} to those 
Lissajous 3-braids with arbitrary phase differences:

\begin{Theorem}
[Dilatation inequalities (Theorem \ref{thm_dilataions})]
Dilatations increases 
either when the level increases with slope fixed,
or when the slope ascends the Stern-Brocot tree with level fixed.
\end{Theorem}

Throughout this paper, we fix the notation 
$\omega:=\exp(2\pi\bI/3)$, 
$\rho:=\exp(2\pi\bI/6)\in\C$.

\section{Reduction by symmetry}

Given $A,B>0$, define 
the ($2A\times 2B$-rectangular) Lissajous curve
of type $(m,n)\in\Z^2$ with phase difference $\bphi\in\R$ as :
\begin{equation}
\label{LissajousCurvePhi}
L(t) \ 
\Bigl(=L_{m,n,\bphi,A,B}(t)\Bigr)
:=  %&= x(t)+y(t) i \\
A\sin\bigl(2\pi mt\bigr) %-\frac{\pi}{6}\delta
 +\bI B\,\sin\bigl(2\pi nt+\bphi\bigr)
 \qquad (t\in\R).
\end{equation}
The Lissajous curve introduced in (\ref{Lissajous11}) 
is a special case of $L_{m,n,\bphi,A,B}(t)$
for $A=B=1$.
Set
\begin{equation}
\label{abcOnLt0}
\Bigl(a(t),b(t),c(t)\Bigr)=\Bigl(L\Bigl(t-\frac{1}{3}\Bigr),  L(t),  L\Bigl(t+\frac{1}{3}\Bigr) \Bigr)
\end{equation}
and consider the motion of the three points $a(t),b(t),c(t)$ for $t\in [t_0,t_0+\frac13]$.
Since the homotopical behavior of the three points 
is invariant under continous deformation of $A,B$,
we shall often omit references to $A$, $B$ in the notation 
$L_{m,n,\bphi,A,B}(t)$.

If $m$ (resp. $n$) is divisible by $3$, then these three points move with sharing 
common real parts (resp. imaginary parts).
This forces a collision at some point $t\in  [t_0,t_0+\frac13]$ because
of  $(a(t_0+\frac13),b(t_0+\frac13),c(t_0+\frac13))=(b(t_0),c(t_0),a(t_0))$.
Assuming then $3\nmid m,n$, we shall begin with 

\begin{Lemma}
\ 
\begin{roster}
\item[(i)]
We have the following symmetric equalities
$$
L_{m,n,\bphi}(t)=-L_{-m,-n,-\bphi}(t)=\overline{L_{m,-n,-\bphi}(t)}=-\overline{L_{-m,n,\bphi}(t)}.
$$

\item[(ii)] 
Moreover, we have % if $A=B$, then
$$
L_{n,m,m\bphi}\left(t-\frac{\bphi}{4\pi}\right)
=\bI\cdot \overline{L_{m,n,n\bphi}\left(t+\frac{\bphi}{4\pi}\right)}.
$$
\end{roster}
\end{Lemma}

\begin{proof}
Both (i) and (ii) immediately follow from the definition of $L_{m,n,\bphi}(t)$
given in (\ref{LissajousCurvePhi}) above.
\end{proof}

Let $B_3$ be the braid group with 3 strands with the well-known 
standard presentation 
$B_3=\la \sigma_1,\sigma_2\mid \sigma_1\sigma_2\sigma_1= \sigma_2\sigma_1\sigma_1\ra$,
and let $\iota:B_3\to B_3$ be the involution defined by the mirror reflection:
$\iota(\sigma_i)=\sigma_i^{-1}$ ($i=1,2$).
Concerning the conjugacy class 
$C(m,n,\bphi)$ of Lissajous 3-braids of type $(m,n)$ with phase $\bphi$
introduced in  
Definition \ref{Def3-braid}, the above lemma has the following obvious consequence:

\begin{Proposition} 
\label{SymmetricReduction}
Let $m,n$ be integers with $3\nmid m,n$ and suppose
$C(m,n,\bphi)$ is well defined, i.e., the motion of $\{a(t),b(t),c(t)\}$ of  (\ref{abcOnLt0})
has no collision. 
Then,
\begin{roster}
\item[(i)]
$C(m,n,\bphi)=C(-m,-n,-\bphi)=\iota(C(m,-n,-\bphi))=\iota(C(-m,n,\bphi)).$
\item[(ii)]
$C(n,m,m\bphi)=\iota(C(m,n,n\phi))$.
\end{roster}
\end{Proposition}

Given two integers $m,n\in\Z$ with $3\nmid m,n$, we can take $m^\ast\in\{\pm m\}$, 
$n^\ast\in\{\pm n\}$ so that $m^\ast\equiv n^\ast\equiv 1 \pmod 3$.
According to Proposition \ref{SymmetricReduction} (i), the conjugacy class
$C(m,n,\bphi)$ coincides with $C(m^\ast,n^\ast,\bphi^\ast)$ or its
mirror reflection image for some $\bphi^\ast$.
This allows us to restrict ourselves to the case $m\equiv n\equiv 1 \pmod 3$ to
classify all conjugacy classes of Lisajous 3-braids.

\begin{comment}
\subsection{Note on knot theory}
As noted in \cite[\S 4.5]{KNO},  
the closing procedure ($\beta\mapsto\hat\beta$ of \cite[2.1]{Bi75})
applied to the elements of $C(m,n,\bphi)$
produces special ($N=3$) cases of
``Lissajous-toric knots'' $K(N,m,n,\bphi)$
studied by C.Lamm, M.Soret-M.Ville et.al 
(cf.\,\cite{L98}, %\cite{LO99}, \cite{L00},
\cite{SV11}, \cite{SV20}).
They showed (\cite[Lemma 4.3.2 (ii)]{L98}, \cite[Proposition 4.1]{SV11}) that
$K(N,m,n,\bphi)$ is independent of $\bphi$ up to taking mirror images, 
which motivated our Collison-Jump-Lemma (Lemma \ref{phi-jump-k})
presented in later discussion.
The symmetric property of $K(N,m,n,\phi)$ is also noteworthy.
In the special case of $N=3$, $\gcd(m,n)=1$, their results tell us
the following: If $m$ and $n$ are odd, then $K(N,m,n,\phi)$ is freely periodic
of order 2. If one of $m,n$ is even, then $K(N,m,n,\phi)$ is strongly
positive amphicheiral (cf. \cite[Theorem 4.3.5]{L98}, \cite[Lemma 6.2(2)]{SV11}).
\end{comment}

\section{Tracing shape curves}
Fix positive real numbers $A,B$ and deform
the Lissajous curve (\ref{Lissajous11}) into the form
\begin{equation} \label{LissajousAB}
L_{m,n,\bphi}(t)=  %&= x(t)+y(t) i \\
A\sin\bigl(2\pi mt\bigr) %-\frac{\pi}{6}\delta
 +\bI B\,\sin\bigl(2\pi nt+\bphi\bigr)
 \qquad (t\in\R).
\end{equation}
which is inscribed in the rectangle $\{z\in \C\mid Re(z)=\pm A \text{ or } Im(z)=\pm B\}$.
As our previous work \cite{KNO}, the starting point of discussion is to employ 
the following general identity 
\begin{equation}
\label{Delta_t}
\begin{pmatrix} A\sin\bigl(2\pi mt -\frac{2\pi}{3}\bigr) +B\bI\,\sin\bigl(2\pi nt+\bphi -\frac{2\pi}{3}\bigr) \\ 
A\sin\bigl(2\pi mt\bigr) +B\bI\,\sin\bigl(2\pi nt+\bphi\bigr)
 \\ A\sin\bigl(2\pi mt+\frac{2\pi}{3}\bigr) +B\bI\,\sin\bigl(2\pi nt +\bphi +\frac{2\pi}{3}\bigr) \end{pmatrix}
=W 
\begin{pmatrix} 1 & 0 & 0 \\ 0 &\ \eta_1(\bphi,t) & 0 \\ 0 & 0 & \eta_0(\bphi,t)  \end{pmatrix}
W^{-1}
\begin{pmatrix} -\frac{\sqrt3}{2}  \\ 0 \\ \frac{\sqrt3}{2}  \end{pmatrix}
\end{equation}
for $m,n\in\Z$ and $t\in \R$,
where $W$ is a fixed matrix defined by
\begin{equation*}
 W:=\begin{pmatrix} 1 & 1 & 1 \\ 1 &\omega & \omega^2 \\1&\omega^2&\omega
\end{pmatrix}
\qquad (\omega:=e^{2\pi\bI/3})
\end{equation*}
and two complex parameters $\eta_0(\bphi,t)$, $\eta_1(\bphi,t)$ are given by
\begin{equation}
\label{eta_pairs}
\eta_0(\bphi,t)=A e^{-2\pi\bI m t} + \bI B  e^{-2\pi\bI n t-\bphi\bI},
\quad 
\eta_1(\bphi,t)=A e^{2\pi\bI m t } + \bI B  e^{2\pi\bI n t+\bphi\bI}.
\end{equation}
The parameters in  
(\ref{eta_pairs})
satisfy the periodicity properties 
\begin{equation}
\label{eta-period}
\eta_0\left(\bphi,t+\frac13\right)=\eta_0\left(\bphi,t \right) \omega^2, 
\quad \eta_1\left(\bphi,t+\frac13\right)=\eta_1\left(\bphi,t\right) \omega.
\end{equation}
The left hand side of (\ref{Delta_t}) turns out to be 
$\tvect{a(t)}{b(t)}{c(t)}=\tvect{L(t-\frac13)}{L(t)}{L(t+\frac13)}$
if $m\equiv n\equiv 1$ mod $3$ so as to fit in the following form 
\begin{equation}
\label{Delta_motion}
\Delta_{m,n,\bphi}(t)=
\begin{pmatrix} a(t) \\ b(t) \\ c(t) \end{pmatrix}
=W 
\begin{pmatrix} 1 & 0 & 0 \\ 0 &\ \eta_1(\bphi,t) & 0 \\ 0 & 0 & \eta_0(\bphi,t)  \end{pmatrix}
W^{-1}
\begin{pmatrix} -\frac{\sqrt3}{2}  \\ 0 \\ \frac{\sqrt3}{2}  \end{pmatrix}
\end{equation}

In this section, we restrict ourselves to the case $m\equiv n\equiv 1$ mod $3$; 
in fact, the other cases are reduced to this special case as seen in 
the previous section.

Our basic idea to detect the braid type arising from $\Delta_{m,n,\bphi}(t)$ is to 
consider the ``shape function''
\begin{align}
\label{shapefn}
\psi(\Delta_{m,n,\bphi}(t)) &:=\frac{a(t)+b(t)\omega+c(t)\omega^2}{a(t)+b(t)\omega^2+c(t)\omega} 
=\frac{\eta_0(\bphi,t)}{\eta_1(\bphi,t)}\cdot\rho  \\
&=e^{-4\pi\bI mt+\frac{\pi}{3}\bI}\left(
\frac{1+\frac{B\bI}{A}e^{2\pi\bI(m-n)t-\bphi\bI}}{1+\frac{B\bI}{A}e^{-2\pi\bI(m-n)t+\bphi\bI}}
\right)
\notag
\end{align}
which has well-defined values in the Riemann $\psi$-sphere 
$\bold{P}^1_\psi(\C)=\C\cup\{\infty\}$.
As discussed in \cite[\S 2.3]{KNO}, $\Delta_{m,n,\bphi}(t)$ has collision at $t=t_c$ if and only if
$\psi(\Delta_{m,n,\bphi}(t_c))$ lies in $\{1,\omega,\omega^2\}$.
The following proposition asserts condition for the collision 
in explicit terms of the triplet $(m,n,\bphi)$.

\begin{Proposition}[Collision condition]
\label{CollisionFreeProp}
Assume $m$ and $n$ are distinct and coprime to each other and $m\equiv n\equiv 1\pmod 3$. 
Let $\ell:=\frac{m-n}{3}(\ne 0)$. 
Then,
the following conditions are equivalent for the motion $\{\Delta_{m,n,\bphi}(t)\}_{t\in\R}:$
\begin{roster}
\item[(i)]
The motion $\{\Delta_{m,n,\bphi}(t)\}_{t\in\R}$ has collision.

\item[(ii)]
There exist integers $k_0,k_1\in\Z$ and a real number $t_c\in\R$ such that
$$
t_c-\frac{\bphi}{6\pi\ell}=\frac{k_0}{6\ell}, \quad
t_c-\frac{1}{12m}=\frac{k_1}{6m}.
$$
If this is the case, $\{\Delta_{m,n,\bphi}(t)\}_{t\in\R}$ has collision at $t=t_c$.

\item[(iii)]
$\displaystyle \frac{\ell}{2}-\frac{\bphi}{\pi}m\in\Z$.
\end{roster}
\end{Proposition}

\begin{proof}
Without loss of generality, we may assume $A>B>0$.
A collision occurs at $t_c$ if and only if
$$
\psi(\Delta_{m,n,\bphi}(t_c))=
e^{-4\pi\bI mt_c+\frac{\pi}{3}\bI}\left(
\frac{1+\frac{B\bI}{A}e^{2\pi\bI(m-n)t_c-\bphi\bI}}{1+\frac{B\bI}{A}e^{-2\pi\bI(m-n)t_c+\bphi\bI}}
\right)
$$
belongs to $\{1,\omega,\omega^2\}\subset \bold{P}^1_\psi(\C)$.
The above second factor has absolute value 1 if and only if $2\pi\bI(m-n)t_c-\bI\bphi\in\pi\bI\Z$,
i.e., $6\ell t_c-\frac{\bphi}{\pi}\in\Z$,
in which case that factor is indeed equal to 1.
Then, $\psi(\Delta_{m,n,\bphi}(t_c))\in\{1,\omega,\omega^2\}$ if and only if
$-4\pi \bI mt_c +\frac{\pi}{3}\bI\in \frac{2\pi \bI}{3}\Z$, i.e., $t_c\in \frac{1}{12m}(2\Z+1)$.
This establishes the equivalence $(i)\Leftrightarrow(ii)$.
Eliminating $t_c$ in (ii), we see that the motion $\{\Delta_{m,n,\bphi}(t)\}_{t\in\R}$ 
has collision if and only if
there exists $k_0\in\Z$ such that 
$6\ell (\frac{2k_0+1}{12})-\frac{\bphi}{\pi}m\in m\Z$, which is 
equivalent to $\frac{\ell}{2}-\frac{\bphi}{\pi}m\in m\Z+\ell\Z =\Z$,
as $m$ and $\ell$ are coprime under the assumption.
\end{proof}

\begin{Remark}
In Propositoin \ref{CollisionFreeProp}, 
it would be worth noting how to compute a system of parameters $(k_0,k_1,t_c)$
of (ii) from the condition (iii).
Suppose (iii) is satisfied with an integer $k=\frac{\ell}{2}-\frac{\bphi}{\pi}m$.
Then, $\bphi=\frac{\pi}{m}(\frac{\ell}{2}-k)$, hence
from the first identity of (ii), we obtain
$$
t_c=\frac{1}{6\pi\ell}\bphi+\frac{k_0}{6m}=\frac{1}{12m}-\left(\frac{k-mk_0}{6m\ell}\right).
$$
Comparing this with the second identity of (ii) leads to
$(\ast):k=mk_0-\ell k_1$.
Since $\gcd(m,\ell)=1$, we find solutions $(k_0,k_1)\in\Z^2$ 
for $(\ast)$ each of which individually gives $t_c$ satisfying (ii).

\end{Remark}

\begin{Definition}
\label{collision-free-datum}
A triple $(m,n,\bphi)$ will be called 
a {\it collision-free Lissajous datum}
if the condition of Proposition
\ref{CollisionFreeProp} is not satisfied with it.
\end{Definition}

\begin{Corollary}
Let $m$ and $n$ be as in Propisition \ref{CollisionFreeProp}. 
Then a triple $(m,n,0)$ with phase $\bphi=0$ is a collision-free Lissajous datum, if and only if $m\not\equiv n \pmod 2$. 
\end{Corollary}

\begin{proof}
By Proposition \ref{CollisionFreeProp} (iii), the motion $\{\Delta_{m,n,0}(t)\}_{t\in\R}$ with phase $\bphi=0$ has a collision if and only if $\ell$ is even, which is equivalent to $m\equiv n\pmod 2$. 
\end{proof}

The case that $\bphi=0$, corresponding to Lissajous 3-braids of the first kind, was studied in \cite{KNO}. Lissajous 3-braids of the second kind, for which $\phi=0$ gives rise to collisions, were not covered in \cite{KNO}.

Let $(m,n,\bphi)$ be a collision-free Lissajous datum and set
$\Delta(t):=\Delta_{m,n,\bphi}(t)$.
Since $\psi(\Delta(t_0+\frac13))=\psi(\Delta(t_0))\omega$ by 
(\ref{eta-period}) and (\ref{shapefn}), we have a 
closed curve $\psi^3(\Delta(t))_{t_0\le t \le t_0+\frac13}$
on the complex space $\bold{P}^1_{33\infty}$ which is the quotient space
of the 3-point removed Riemann $\psi$-sphere 
$\bold{P}^1_\psi(\C)-\{1,\omega,\omega^2\}$ by the mapping 
$\psi\mapsto \psi^3$.
The space $\bold{P}^1_{33\infty}$ is an intermediate cover of 
$\bold{P}^1_{23\infty}$, 
the quotient of 
$\bold{P}^1_\psi(\C)-\{1,\omega,\omega^2\}$ by $S_3$
(the symmetric group of 3rd degree), and plays a principal role to
compute the braid type associated to the motion
$\{\Delta(t)\}_{t_0\le t\le t_0+\frac13}$ as in our previous work \cite{KNO}.
In fact, these spaces together with the complex upper half plane $\mathfrak{H}$
as the universal cover of the `shape sphere' $\bold{P}^1_\psi(\C)-\{1,\omega,\omega^2\}$
form a sequence of Galois covers as in the following diagram 
\begin{equation}
\begin{tikzcd}
\mathfrak{H} \arrow[rr, "\tilde{\psi}", two heads] \arrow[rr, "\bar\Gamma(2)" description, no head,bend left=50] 
\arrow[rrr, "\bar\Gamma^2" description, no head,bend right] 
\arrow[rrrr, "\mathrm{PSL}_2(\mathbb{Z})" description, no head,bend right=49] &  
& {\mathbf{P}^1_\psi-\{1,\omega,\omega^2\}} \arrow[r, "\psi\mapsto\psi^3",  two heads] 
\arrow[r, "A_3", no head, bend left=45] &
 \mathbf{P}^1_{\infty 33} \arrow[r, two heads] \arrow[r, "S_3/A_3", no head, bend left=49] 
& \mathbf{P}^1_{\infty 23}
\end{tikzcd}
\end{equation}
where the orbifold fundamental group $\pi_1(\bold{P}^1_{23\infty})$ is identified with 
$\PSL_2(\Z)\cong \mathcal{B}_3$.
The subgroup $\pi_1(\bold{P}^1_{33\infty})$ corresponds to a unique index 2 subgroup
$\bar\Gamma^2(\subset \PSL_2(\Z))$ which is the free product of
two cyclic subgroups of order 3. 
In \cite{KNO}, we introduced standard
presentations of these groups as quotients 
of $B_3=\la \sigma_1,\sigma_2\mid
\sigma_1\sigma_2\sigma_1=\sigma_2\sigma_1\sigma_2
\ra$. The group $\mathcal{B}_3=B_3/C_3$ has
generators $\bar\sigma_1, \bar\sigma_2$ 
the images of 
$\sigma_1,\sigma_2\in B_3$, which is also 
generated by the finite order elements
$\sA:=\bar\sigma_1\bar\sigma_2\bar\sigma_1$
(order $2$) and 
$\sB:=\bar\sigma_1\bar\sigma_2$
(order $3$).
The index 2 subgroup $\bar\Gamma_2(\subset
\mathcal{B}_3)$ is generated by
the order 3 elements 
$\bb:=(\bar\sigma_1\bar\sigma_2)^2$
and 
$\dd:=(\bar\sigma_2\bar\sigma_1)^2$.
For convenience, we introduce
$\pp:=(\bb)^{-1}$, $\qq:=(\dd)^{-1}$.
With these generators, we have the 
presentations:
\begin{align}
&\mathcal{B}_3=\la \bsigma_1,\bsigma_2\mid 
\bsigma_1\bsigma_2\bsigma_1=\bsigma_2\bsigma_1\bsigma_2,
(\bsigma_1\bsigma_2)^3=1\ra
=\la \sA,\sB\mid \sA^2=\sB^3=1\ra, \\
&\bar\Gamma^2=\la\bb,\dd,\pp,\qq
\mid \bb^3=\dd^3=1, \pp\bb=\qq\dd=1\ra.
\end{align}
We summarize basic identifications of 
these generators
as summarized in Table 1 below.

\begin{table}[H]
\caption[
Generators $\sA,\sB$ and $\bsigma_1$, $\bsigma_2$ of $\mathcal{B}_3$ and 
generators $\bb,\dd,\pp,\qq$ of $\bar\Gamma^2$.
]
{Generators $\sA,\sB$ and $\bsigma_1$, $\bsigma_2$ of $\mathcal{B}_3$ and 
generators $\bb,\dd,\pp,\qq$ of $\bar\Gamma^2$.}
 \label{table1}  
$$
\begin{array}{|c|c|c|c|c|}\hline
\mathcal{B}_3=\la\sA,\sB\ra 
& \mathcal{B}_3=\la\bsigma_1,\bsigma_2\ra
& \bar\Gamma^2=\la\bb,\dd,\pp,\qq\ra  {\rule{0pt}{2.8ex}}
& \PSL_2(\Z) & S_3
\\ 
\hline\hline
\sA & \bsigma_1\bsigma_2\bsigma_1 & - & 
 \pm\bmatx{0}{1}{-1}{0} {\rule[-3mm]{0pt}{5ex}} &(13)
\\ \hline
\sA\sB^{-1} & \bsigma_1 & - & 
 \pm\bmatx{1}{0}{-1}{1} {\rule[-3mm]{0pt}{5ex}} &(12)
\\ \hline
\sB^{-1} \sA &\bsigma_2 & - & 
 \pm\bmatx{1}{1}{0}{1} {\rule[-3mm]{0pt}{5ex}} & (23)
\\ \hline
 \sB\,(=\sB^{-1}\sB^{-1}) & \bsigma_1\bsigma_2 & \pp 
& \pm\bmatx{1}{1}{-1}{0} {\rule[-3mm]{0pt}{5ex}} & (123)
\\ \hline
 \sB^{-1}\,(=\sB\sB) & (\bsigma_1\bsigma_2)^2 & \bb {\rule{0pt}{2.5ex}}
& \pm\bmatx{0}{1}{-1}{-1} {\rule[-3mm]{0pt}{5ex}} &(132)
\\ \hline
 \sA\sB\sA\,(=\sA\sB^{-1}\sB^{-1}\sA)  & \bsigma_2\bsigma_1 & \qq 
& \pm\bmatx{0}{-1}{1}{-1} {\rule[-3mm]{0pt}{5ex}} &(132)
\\ \hline
\sA\sB^{-1}\sA\,(=\sA\sB\sB\sA)  & (\bsigma_2\bsigma_1)^2 & \dd  {\rule{0pt}{2.5ex}}
& \pm\bmatx{1}{-1}{1}{0}  {\rule[-3mm]{0pt}{5ex}} &(123)
\\ \hline
\end{array}
$$
\end{table}

\begin{figure}[h]%[htbp]
\begin{center}
\begin{tabular}{cc}
\includegraphics[width=0.5\textwidth]{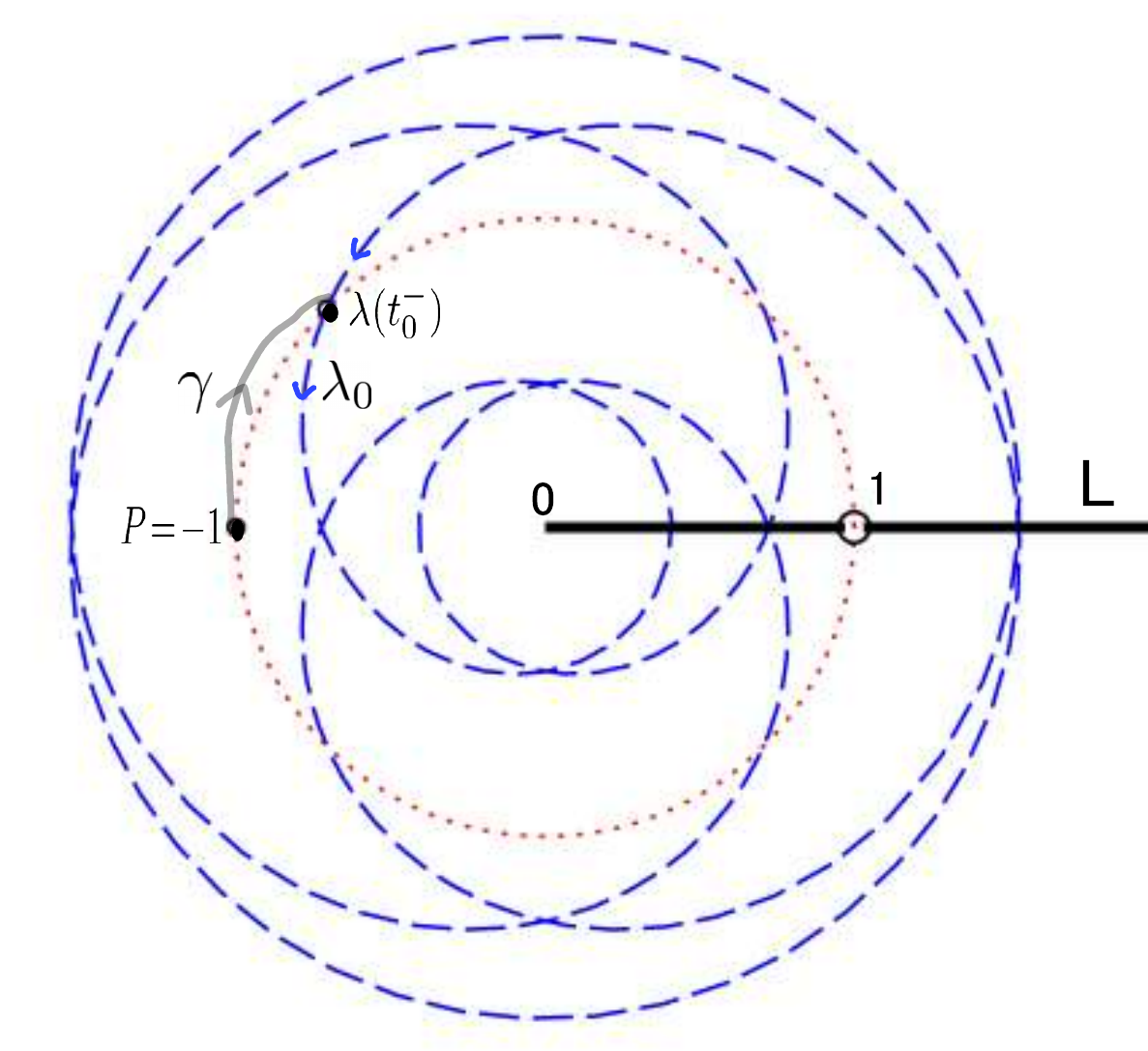}
\end{tabular}
\end{center}
\caption{Shape curve $\lambda_0:=
\{\lambda(t)=\psi^3(\Delta_{-5,7,\phi}(t))\mid
t_0\le t\le t_0+\frac13\}$
with $\bphi=\frac{11}{10}\pi$, $t_0=-\frac{1}{240}$ 
which runs twice along the dashed circuit.
}
\label{shape33}
\end{figure}

\begin{Definition}[{\bf The loop $\sW_{m,n,\bphi}(t_0)$ and its conjugacy class $C_{m,n,\bphi}$}]
\label{loopOnP33}
On the orbifold $ \mathbf{P}^1_{\infty 33} $, consider
the line segment $L=\{\psi^3\in \R_{\ge 0}\cup \{\infty\}\}$.
The complement $F=\mathbf{P}^1_{\infty 33}\setminus L $
is simply-connected region on $ \mathbf{P}^1_{\infty 33} $
containing a point $P$ corresponding to $\psi^3=-1$.
We may consider $P$ playing a role of the base point
for the above orbifold fundamental group: 
$\bar\Gamma^2=\pi_1(\mathbf{P}^1_{\infty 33},P)$.
Let $\Delta_{m,n,\bphi}(t)=(a(t),b(t),c(t))$ be the motion of 3 points 
on the Lissajous curve $L_{m,n,\bphi}$ as in (\ref{LissajousAB})-(\ref{abcOnLt})
that arises from
a collision-free Lissajous datum $(m,n,\bphi)$.
Write
\begin{equation}
\lambda(t):=\psi^3(\Delta_{m,n,\bphi}(t))
\ 
\Bigl(
\in \mathbf{P}^1_{\infty 33}
\Bigr).
\end{equation}
Given any $t_0\in \R$, 
the shape curve $\{
\lambda(t)\}_{t_0\le t\le t_0+\frac13}$
forms an oriented closed curve 
$\lambda_0$ with
its specific point $\lambda(t_0)$
on  $\mathbf{P}^1_{\infty 33}$.
Pick a path $\gamma$ on  $ \mathbf{P}^1_{\infty 33} $ from $P$ to
$\lambda(t_0^-))$ in the region $F$ (where $t_0^-$ means a number smaller than 
but infinitesimally close to $t_0$). 
This induces a well-defined element 
$\gamma \lambda_0 \gamma^{-1}\in \pi_1(\mathbf{P}^1_{\infty 33},P)$,
which we will denote by 
\begin{equation}
\label{braidword}
\sW_{m,n,\bphi}(t_0):=\gamma \lambda_0 \gamma^{-1}
\in \bar\Gamma^2(\subset \mathcal{B}_3).
\end{equation}
For any fixed triple $(m,n,\bphi)$,
a choice of $t_0\in\R$ changes 
$\sW_{m,n,\bphi}(t_0)$ only up to conjugation:
Define 
$C_{m,n,\bphi}$ to be the conjugacy class
of $\bar\Gamma^2$
that contains $\sW_{m,n,\bphi}(t_0)$,
which is determined 
independently of the choice of $t_0$.
\end{Definition}

In Theorem \ref{braidformula-thm} below, we shall express 
$\sW_{m,n,\bphi}(t_0)$ in terms of generators $\bb,\dd,\pp,\qq$
of $\bar\Gamma^2$ assuming that $A\gg B$ in (\ref{LissajousAB}).
Let us introduce the following family of braids.

\begin{Definition}
\label{braidword-def}
Suppose that a pair of coprime integers $(m,n)$ with $m\equiv n\equiv 1\pmod 3$
together with a real number $\bphi\in \R$ forms a collision-free Lissajous datum $(m,n,\bphi)$.
Let $\ell:=(m-n)/3$. 
Given $\kappa\in\Z/2m\Z$, define two sequences $(\eps_1',\dots, \eps_{2|m|}')\in\{0,1\}^{2|m|}$ 
and $(\eps_1,\dots, \eps_{2|m|})\in\{\pm 1\}^{2|m|}$ 
by
\begin{equation*}
\begin{cases}
&\eps_k'\equiv\left\lfloor
\frac{\ell}{|m|}(k+\tilde{\kappa})-\frac{\ell}{2|m|}-\frac{\bphi}{\pi}
\right\rfloor
\mod 2, \\
&\eps_k=\sgn(m)(2\eps_k'-1)
\end{cases}
\end{equation*}
for $(k=1,...,2|m|)$, where $\tilde{\kappa}\in\Z$ is any lift of the  
residue class  $\kappa$ (mod $2m$).
Note that the value $\eps_k' \mod 2$ is well defined independently 
of the choice of $\tilde{\kappa}$.
Define then
$$
\sW_{m,n,\bphi,\kappa}:=\prod_{k=1}^{2|m|}
\sA^{1-\eps_k'}\sB^{\eps_k}\sA^{1-\eps_k'}.
$$
\end{Definition}

\begin{Remark}
\label{oldW}
It is not difficult to see that, 
in the case of $\bphi=0$ and $\kappa=0$,
the above $\sW_{m,n,0,0}$ is equal to
$\sW_{m,n}$ of \cite[Proposition 2.5 (ii)]{KNO}.
Note that in this case 
the collision-free condition of
Proposition \ref{CollisionFreeProp} implies 
$m\not\equiv n$ mod $6$, hence $\ell$ is odd.
\end{Remark}

\begin{Remark}
\label{rem-table1}
As seen in Table \ref{table1},
each factor $\sA^{1-\eps_k'}\sB^{\eps_k}\sA^{1-\eps_k'}$ in the 
above formula
can be expressed as one of $\bb,\dd,\pp,\qq\in \bar\Gamma^2$.
More explicitly, if we consider the sequence $(\eps_k')_{k=1}^{2|m|}$ as an element of
the monoid $\{0,1\}^\ast$, then $\sW_{m,n,\bphi,\kappa}$ 
is its image under the monoid homomorphism $\{0,1\}^\ast\to \bar\Gamma^2$
defined by 
$0\mapsto \dd$, $1\mapsto \pp$ when $m>0$
(resp. $0\mapsto \qq$, $1\mapsto \bb$ when $m<0$).
After applying $\bb^3=\dd^3=\pp^3=\qq^3=1$,
$\bb\bb=\pp$, $\dd\dd=\qq$, $\pp\pp=\bb$ and 
$\qq\qq=\dd$ to any $\bb\dd\pp\qq$-word,
one obtains a reduced form in the sense that 
every adjacent pair in the word is formed by
distinct letters from $\{\bb,\dd,\pp,\qq\}$. 
\end{Remark}

\begin{Remark}
In \cite[Remark 2.3]{KNO}, the braid generators 
$\sA=\bar\sigma_1\bar\sigma_2\bar\sigma_1$,
$\sB=\bar\sigma_1\bar\sigma_2$ of $\mathcal{B}_3$
are interpreted as labels attached to paths between
six basepoints on 
the regions $\{[\rmI^\pm],[\rmI\rmI^\pm],[\rmI\rmI\rmI^\pm]\}$ 
in $\mathbf{P}^1_\psi-\{1,\omega,\omega^2\}$.
Each of these six regions forms a 
fundamental domain of $\mathbf{P}^1_{\infty 23} $,
and the three unions $[\rmI]=[\rmI^+]\cup[\rmI^-]$,
$[\rmI\rmI]=[\rmI\rmI^+]\cup[\rmI\rmI^-]$ and
$[\rmI\rmI\rmI]=[\rmI\rmI\rmI^+]\cup[\rmI\rmI\rmI^-]$ are fundamental domains
of $\mathbf{P}^1_{\infty 33}$.
The identification of paths $\bb,\dd,\pp,\qq$ 
in terms of $\sA,\sB$ listed in Table \ref{table1}
is derived after the basepoints of $[\rmI],[\rmI\rmI],[\rmI\rmI\rmI]$ 
are taken from $[\rmI^-],[\rmI\rmI^-],[\rmI\rmI\rmI^-]$.
In view of this convention, 
the base point $P$ on $\mathbf{P}^1_{\infty 33} $ given in 
Definition \ref{loopOnP33} should be regarded as a point 
infinitesimally close to the point $\psi^3=-1$ 
but lying outside of the unit circle.
\end{Remark}

\begin{figure}[h]%[htbp]
\begin{center}
\begin{tabular}{cc}
\includegraphics[width=0.5\textwidth]{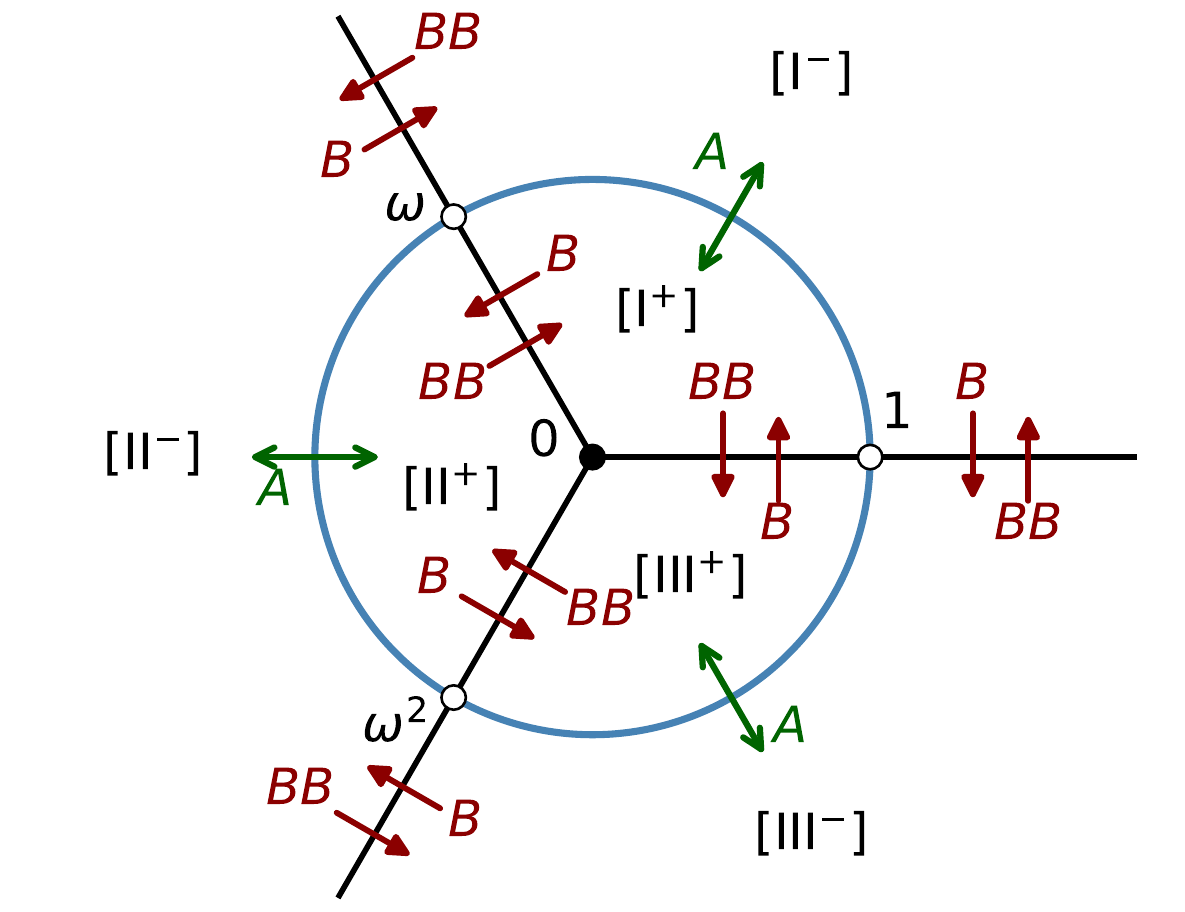}
\end{tabular}
\end{center}
\caption{The six regions and actions of the braid generators}
\label{complex_regions}
\end{figure}

\begin{Remark}
\label{type1type2form}
Define $\sV_{m,n,\bphi,\kappa}:=\prod_{k=1}^{|m|}
\sA^{1-\eps_k'}\sB^{\eps_k}\sA^{1-\eps_k'}\in\bar\Gamma^2$.
If $m$ and $n$ have different parity, i.e., $\ell=(m-n)/3$ is odd, 
then $(\eps_1',\dots, \eps_{|m|}')$ and $(\eps_{|m|+1}',\dots, \eps_{2|m|}')$
appearing in the above Defintion \ref{braidword-def}
mutually differ from each other by the substitution $0\leftrightarrow 1$.
It follows then that 
\begin{equation*}
\sW_{m,n,\bphi,\kappa}=\sV_{m,n,\bphi,\kappa} \cdot
\iota(\sV_{m,n,\bphi,\kappa} ).
\tag{type 1}
\end{equation*}
If $m,n$ are odd, then the sequence $(\eps_1',\dots, \eps_{2|m|}')\in\{0,1\}^{2|m|}$
is a double of the first half $(\eps_1',\dots, \eps_{|m|}')\in\{0,1\}^{|m|}$,
since $\ell=(m-n)/3$ is even.
It follows then that 
the Lissajous 3-braid word $\sW_{m,n,\bphi,\kappa}$
can be expressed as  
\begin{equation*}
\sW_{m,n,\bphi,\kappa}=\sV_{m,n,\bphi,\kappa}\cdot\sV_{m,n,\bphi,\kappa}
\tag{type 2}
\end{equation*}

\end{Remark}

\begin{Theorem}
\label{braidformula-thm}
Notations being as above, for a given $t_0\in\R$, 
let $\kappa_0:=\left\lceil \frac{12t_0|m|-1}{2} \right\rceil\in\Z$.
Then, under the assumption $A\gg B$ in (\ref{LissajousAB}),
the element $\sW_{m,n,\bphi}(t_0)$ 
of (\ref{braidword}) is given by the formula
$$
\sW_{m,n,\bphi}(t_0)=\sW_{m,n,\bphi,\kappa_0}\qquad(A\gg B).
$$
\end{Theorem}

\begin{proof}
Given a collision-free datum $(m,n,\bphi)$ and a departure time
$t_0\in\R$, we shall observe how that
the shape curve $\psi(\Delta_{m,n\bphi}(t))$ 
travels on the shape sphere $\mathbf{P}^1_\psi(\C)$ during the time $t_0^-<t<t_0^-+\frac13$.
Let $[\RN{1}],[\RN{2}],[\RN{3}]$ be the open region of 
$\mathbf{P}^1_\psi(\C)-\{0,1,\omega,\omega^2,\infty\}$  
defined by `$0<\text{arg}(\psi)<\frac23 \pi$', `$\frac23 \pi<\text{arg}(\psi)<\frac43 \pi$',
and `$\frac43 \pi<\text{arg}(\psi)<2 \pi$' respectively, and 
call the segments $\text{arg}(\psi)=0,\frac23,\frac43$ the vertical borders between 
the regions.
(Since $1,\omega,\omega^2$ are omitted, the vertical borders consist of 6 segments --
3 positive borders and 3 negative borders.
We also refer the reader to \cite[\S 2.2]{KNO} for our general terminologies on 
parts of the shape sphere.)
It is easy to see that the shape curve 
\begin{equation}
\label{crossing-longitude}
\psi(\Delta_{m,n,\bphi}(t))=
e^{-4\pi\bI mt+\frac{\pi}{3}\bI}\left(
\frac{1+\frac{B\bI}{A}e^{2\pi\bI(m-n)t-\bphi\bI}}{1+\frac{B\bI}{A}e^{-2\pi\bI(m-n)t+\bphi\bI}}
\right)
\end{equation}
passes those vertical borders on the shape sphere 
$\mathbf{P}^1_\psi(\C)$
nearly at the times $t=\frac{2k+1}{12|m|}$ $(k\in\Z)$
when $A\gg B>0$.
The first time when this occurs after the departure at $t_0^-$
is at the time $t=t_0^\sim:=\frac{2\kappa_0+1}{12|m|}$ with
$\kappa_0=\lceil(12|m|t_0-1)/2\rceil$, and subsequently
at $t=\frac{2k+1}{12|m|}$ ($k=\kappa_0+1,\dots$).
Consequently, the sequence $(\eps_k')_{k=1}^{2|m|}$ represents the pattern of 
how the shape curve 
$\psi(\Delta_{m,n,\bphi}(t))$ crosses 6 borders on the shape sphere 
in such a way that  $\eps'_k=0 $ (resp. $=1$)
if and only if $ \psi(\Delta_{m,n,\bphi}(t))$
passes across the positive (resp. negative) border at $ t=\frac{2k+1}{12|m|}$.
We see that
\begin{align}
\label{EpsPrimeTime}
\eps_k'&=
\left\lfloor 
2(m-n)\left(t_0^\sim+\frac{1}{6|m|}(k-1)
\right)
 -\frac{\bphi}{\pi} 
\right\rfloor \pmod 2
\\
&=\left\lfloor 
\frac{\ell}{|m|} (k-1)+6\ell t_0^\sim -\frac{\bphi}{\pi} 
\right\rfloor \pmod 2
\notag
\end{align}
In due of the primary factor
$e^{-4\pi\bI mt+\frac{\pi}{3}\bI}$ of $\psi(\Delta_{m,n,\bphi}(t))$,
the shape curve runs the three regions cyclically in order
$[\RN{1}]\to[\RN{3}]\to[\RN{2}]\to [\RN{1}]$ when $m>0$,
and in order
$[\RN{1}]\to[\RN{2}]\to[\RN{3}]\to [\RN{1}]$
when $m<0$.
We identify $\bar\Gamma^2$ with 
$\pi_1(\mathbb{P}^1_{33\infty},P)$
that is the orbifold fundamental group of $\mathbb{P}^1_{33\infty}$, the
quotient space of $\mathbf{P}^1_\psi(\C)-\{1,\omega,\omega^2\}$
modulo the cyclic group $C_3$-action by the multiplications
of the 3rd roots of unity.
It remains to translate the itinerary of the shape curve encoded in 
$(\eps'_k)$ into a $\bb\dd\pp\qq$-word as an element 
of $\bar\Gamma^2$. This is done by tracing the shape curve
on the fundamental groupoid of $\mathbf{P}^1_\psi(\C)-\{1,\omega,\omega^2\}$
with base points taken at $\psi\in\{\rho^\pm, -1\}$ as central points of 
simply connected regions $[\RN{1}],[\RN{2}],[\RN{3}]$ on
the following road map (cf. \cite[(3.6)]{KNO}):
\begin{equation}
\label{friezeDiagram}
\begin{tikzcd}
{\boxed{[\RN{3}]}}
\arrow[r, "\leftarrow (\pp)-"', no head, bend right=60] 
\arrow[rr, "\leftarrow (\bb) -", no head, bend right=100] 
\arrow[r, "\leftarrow (\dd)- ", no head, bend left=60] 
\arrow[rr, "-(\dd) \to", no head, bend left=100] 
&{\boxed{[\RN{1}]}}
\arrow[r, "\leftarrow (\dd)- ", no head, bend left=60] 
\arrow[l, "-(\qq) \to ", no head, bend right=60] 
\arrow[l, "-(\bb) \to"', no head, bend left=60] 
&{\boxed{[\RN{2}]}}
\arrow[l, "-(\qq) \to ", no head, bend right=60] 
\arrow[l, "\leftarrow(\pp) - ", no head, bend left=60] 
\arrow[l, "-(\bb) \to"', no head, bend left=60] 
\arrow[ll, "- (\pp)\to", no head, bend left=100] 
\arrow[ll, "\leftarrow (\qq)-", no head, bend right=100] 
.
\end{tikzcd}
\end{equation}
Rephrasing $\bb,\dd,\pp,\qq$ in terms of $\sA,\sB$
according to Table \ref{table1}, one obtains
$\sW_{m,n,\bphi,\kappa_0}$ of Definition \ref{braidword-def}
from the itinerary along $\sW_{m,n,\bphi}(t_0)$.
\end{proof}

\begin{Definition}
\label{Def3brdWd}
Notations being as above, we call $\sW_{m,n,\bphi,\kappa_0}$ determined by
Theorem \ref{braidformula-thm}
the {\it Lissajous 3-braid word}
associated to the 3-body motion 
$\{\Delta_{m,n,\bphi}(t)\}_{t_0\le t\le t_0+\frac13}$.
The conjgacy class $C_{m,n,\bphi}$ containing it will be called the
{\it Lissajous class} associated to the collision-free Lissajous datum $(m,n,\bphi)$. 
\end{Definition}

\section{Reduction of Lissajous types}

Let us be back to our main theme to classify
the conjugacy classes $C_{m,n,\bphi}\subset\mathcal{B}_3$,
those images of 
$C(m,n,\bphi)\subset B_3$ %3-braids $W_{m,n,\bphi,t_0}$
for all collision-free Lissajous data $(m,n,\bphi)$
in the sense of Definition \ref{collision-free-datum}.
We first show that the collection of all $C_{m,n,\bphi}$
arise only from those $(m,n)$ restricted to 
$$
\mathscr{P}:=\left\{
(m,n)\in\Z^2
\left|
\begin{matrix}
 \gcd(m,n)=1,m\equiv n\equiv 1\textrm{ mod }3 \\
 mn<0, \ |m|<|n|\le 2|m|
\end{matrix}
\right.
\right\}.
$$
Recall that the the mirror reflection involution $\iota:B_3\to B_3$
($\sigma_i\mapsto\sigma_i^{-1}(i=1,2))$ induces an involution
$\iota:\mathcal{B}_3\to \mathcal{B}_3$ (written by the same symbol)
which coincides with $\iota:\PSL_2(\Z)\to \PSL_2(\Z)$
mentioned in Introduction as the
conjugate action by $\bmatx{-1}{0}{0}{1}$ in $\PGL_2(\Z)$.
Write $\wtilC_{m,n,\bphi}$ for the extended class
$$
\wtilC_{m,n,\bphi}=C_{m,n,\bphi}\cup \iota(C_{m,n,\bphi}).
$$

\begin{Proposition} 
\label{reduction1}
Given an arbitrary collision-free datum $(m,n,\bphi)$, 
there exists
a collision-free datum $(m_0,n_0,\bphi_0)$ such that 
$(m_0,n_0)\in \mathscr{P}$ and $\bphi_0\in\R$
with 
$\wtilC_{m,n,\bphi}=\wtilC_{m_0,n_0,\bphi_0}$.
\end{Proposition}

\begin{proof} %[Proof of Proposition \ref{reduction1}]
Induction by 
Proposition \ref{SymmetricReduction} (ii) and
Lemma \ref{MNreduction-lemma}
below.
\end{proof}

\begin{Notation}
\label{EpsPrimeSeq}
Let $m,\ell \in\Z$ satisfy $m\equiv 1$ mod $3$ and $(m,\ell)=1$
and let $\bphi\in\R$ and $\kappa\in\Z/2m\Z$.
For convenience of discussions, we denote the sequence
$(\eps_1,\dots, \eps_{2|m|})\in\{\pm 1\}^{2|m|}$
introduced in Defnition \ref{braidword-def}
by
$$
\eps'[m,\ell,\bphi,\kappa]=(\eps_1^{\prime[m,\ell,\bphi,\kappa]},\dots,\eps_{2|m|}^{\prime[m,\ell,\bphi,\kappa]})\in
\{0,1\}^{2|m|}.
$$
Recall that its entries are given by
\begin{equation}
\label{epsilondash}
\eps_k^{\prime[m,\ell,\bphi,\kappa]}
\equiv
\left\lfloor 
\frac{\ell}{|m|} (k+\tilde{\kappa}) -\frac{\ell}{2|m|}-\frac{\bphi}{\pi} \right\rfloor \pmod 2
\qquad (k=1,\dots,2|m|),
\end{equation}
where $\tilde{\kappa}\in\Z$ is any lift of the residue class
$\kappa\in\Z/2m\Z$.
We shall also write 
$\overline{\eps'[m,\ell,\bphi,\kappa]}$
for the sequence whose entries are opposite to those of $\eps'[m,\ell,\bphi,\kappa]$.
In other words, if $\eps'[m,\ell,\bphi,\kappa]=(\eps_1',\dots,\eps_{2|m|}')$
then $\overline{\eps'[m,\ell,\bphi,\kappa]}=(1-\eps_1',\dots,1-\eps_{2|m|}')$.
\end{Notation}

\begin{Lemma}[Reduction]
\label{MNreduction-lemma}
Notations being as above, we have
\begin{roster}
\item[(i)]
$\eps'[m,\ell,\bphi,\kappa]=\overline{\eps'[m,-\ell,-\bphi,\kappa]}$.
\item[(ii)]
$\eps'[m,\ell\pm 2m,\bphi,\kappa]=\overline{\eps'[m,\ell,\bphi,\kappa]}.$
\end{roster}
\end{Lemma}

\begin{proof}
These alternations of 
$\eps'$ under (i), (ii)
immediately follow from
(\ref{epsilondash}).
\end{proof}

The next lemma is crucial to examine the variation of $C_{m,n,\bphi}$
with respect to $\bphi$.

\begin{Lemma}[Collision-Jump Lemma]
\label{phi-jump-k}
Let $(m,n)\in \mathscr{P}$ and 
suppose that
the motion $\{\Delta_{m,n,\bphi}(t)\}_{t\in\R}$ has collision
for a phase difference $\bphi\in\R$.
Then, 
$$
C_{m,n,\bphi+\delta}=\iota(C_{m,n,\bphi-\delta})
$$
for any sufficiently small $\delta>0$.
\end{Lemma}

The proof of the above lemma will be given at the end of this section, 
The following is an immediate consequence of the above lemma.

\begin{Corollary}[Elimination of the continuous parameter $\bphi$]
\label{independencePhi}
For collision-free Lissajous datum $(m,n,\bphi)$, 
the extended class $C_{m,n,\bphi}\cup\iota(C_{m,n,\bphi}) $ is
independent of the choice of $\bphi$ 
\end{Corollary}

\begin{proof}
Recall that the conjugacy class $C_{m,n,\bphi}$ for collision-free phase parameter
$\bphi$ is determined by 
the closed loop  $\{\psi^3(\Delta_{m,n,\bphi}(t))\}_{t_0\le t\le t_0+\frac13}$
on $\mathbf{P}^1_{\infty 33}$. Moving $\bphi$ without collision only deforms the
loop continuously on $\mathbf{P}^1_{\infty 33}$, which keeps the class 
invariant in $\bar\Gamma^2$. 
when $\bphi$ moves beyond a collision-occurring phase, Lemma \ref{phi-jump-k}
asserts that the conjugacy class changes only to the image by the
mirror reflection $\iota$. This proves the assertion.
\end{proof}

The above corollary verifies the following

\begin{Definition}
Suppose that $(m,n)\in\Z^2$ satisifies $m\equiv n\equiv 1\pmod 3$ and $(m,n)=1$.
Define the extended class 
$$
\wtilC_{m,n}:=C_{m,n,\bphi}\cup\iota(C_{m,n,\bphi}) 
$$
which is determined independently of $\bphi$ such as forming a collision-free datum $(m,n,\bphi)$.
\end{Definition}

A geometric source reason for the proof of Lemma \ref{phi-jump-k}
is the following observation on the shape curves:

\begin{Lemma}
\label{phi-jump}
Notations being as in Proposition \ref{CollisionFreeProp}, suppose that
the motion $\{\Delta_{m,n,\bphi}(t)\}_{t\in\R}$ has collision at $t=t_c$.
Then, for any $\delta\in\R$, the parameters 
$\eta_0(\bphi-\delta,t)$, $\eta_1(\bphi+\delta,t)$ 
of (\ref{eta_pairs}) satisfy
$$
\eta_0(\bphi-\delta,t_c-t)^3=-\eta_1(\bphi+\delta,t_c+t)^3
$$
for all $t\in\R$.
In particular, it holds that
$$
\psi^{-3}_{m,n,\bphi-\delta}\left(t_c-t\right)=\psi^3_{m,n,\bphi+\delta}(t_c+t)
\qquad (t\in \R).
$$
\end{Lemma}

\begin{proof}
Suppose $k_0,k_1\in \Z$ satisfy the condition (ii) of Proposition \ref{CollisionFreeProp}.
Write 
$$
\eta_0(\bphi-\delta,t)^3=A^3e^{-6\pi\bI m(2t_c-t)}
\left(
1+\frac{B\bI}{A}e^{-6\pi\bI \ell(2t_c-t)-\bphi}
\right)^3
$$
and compute the indices of exponential functions in RHS: 
\begin{align*}
-6\pi\bI m(2t_c-t)
&= 6\pi\bI mt +12\pi\bI m\left(\frac{1}{12m}+\frac{k_1}{6m}\right) \\ 
& \equiv 6\pi\bI mt  +\pi\bI
\quad (\text{mod } 2\pi\bI\Z), \\
-6\pi\bI \ell(2t_c-t)-\bphi
&=6\pi\bI\ell t-12\pi\bI \ell \left(\frac{\bphi}{6\pi\ell}
+\frac{k_0}{6\ell}\right) +\bI(\bphi-\delta) \\
&=6\pi\bI\ell t -\bI \bphi -\bI \delta -2\pi\bI k_0 \\
&\equiv 6\pi\bI\ell t -\bI (\bphi+\delta)
\quad (\text{mod } 2\pi\bI\Z).
\end{align*}
Then, it is easy to see that the above RHS 
turns out to be equal to $\eta_1(\bphi+\delta,t)^3$.
Replacing $t$ by $t_c+t$, we obtain the first assertion.
The second assertion follows from this and (\ref{shapefn}).
\end{proof}

Before moving on to further discussions, let us take a brief 
interlude to summarize Christoffel words from \cite[2.2]{Reu19}.
Given a positive rational number $q/p$ ($p$ and $q$ are coprime), the lower (resp. upper)
Christoffel word $\cww_{q/p}$ (resp. $\Cww_{q/p}$) 
of slope $q/p$ is defined 
to be
the word of symbols $0$ and $1$ of length $p+q$
defined by
\begin{equation}
\label{def:Christoffel}
\begin{cases*}
\cww_{q/p}=x_1x_2\cdots x_{p+q} , \quad
x_i=\left\lfloor \frac{iq}{p+q} \right\rfloor -\left\lfloor \frac{(i-1)q}{p+q} \right\rfloor
\quad (i=1,\dots,p+q),
\\
\Cww_{q/p}=X_1X_2\cdots X_{p+q}, \quad
X_i=\left\lceil \frac{iq}{p+q} \right\rceil -\left\lceil \frac{(i-1)q}{p+q} \right\rceil
\quad (i=1,\dots,p+q).
\end{cases*}
\end{equation}
We also set $\cww_0=\Cww_0=0$.

\begin{proof}[Proof of Collision-Jump Lemma \ref{phi-jump-k}]
The homotopy class of the closed curve $\psi^3(\Delta_{m,n,\bphi})$ on
$\mathbf{P}^1_{\infty 33}$ is invariant if $\bphi$ is moved continuously without
passing any phase difference with collision. 
Suppose that $\{\Delta_{m,n,\bphi}(t)\}_{t\in\R}$ has collision, and 
$(m,n,\bphi+\delta)$ and $(m,n,\bphi-\delta)$ are collision-free Lissajous data
with small $\delta>0$, and let $\lambda$, $\lambda'$ be the oriented loops 
$\lambda$, $\lambda'$ arising from 
$\psi^3(\Delta_{m,n,\bphi+\delta}(t))$, $\psi^3(\Delta_{m,n,\bphi-\delta}(t))$
respectively.
Then, the last statement of Lemma \ref{phi-jump} implies that
the support of $\lambda$ and $\lambda'$ are interchanged by the
automorphism $\sA$ ($180^\circ$)-rotation around the point at 
$\psi^3=1$,
while the orientation of time-progression is reversed. 
More precisely, one sees that 
\begin{equation}
\label{geo-source}
\sW_{m,n,\bphi+\delta}(t_c)=\sA\,\sW_{m,n,\bphi-\delta}(t_c)^{-1}\sA.
\end{equation}
It remains to show that $\sA\,\sW_{m,n,\bphi-\delta}(t_c)^{-1}\sA$
is conjugate to the mirror reflection $\iota(\sW_{m,n,\bphi+\delta}(t_c))$.
Pick $(k_0,k_1)\in\Z^2$ such as in Proposition \ref{CollisionFreeProp} (ii)
and set $\kappa_c:=\lceil{(12|m|t_c-1)/2}\rceil$ which is equals to $k_1$ (resp. $-k_1-1$)
if $m>0$ (resp. $m<0$).
Below we shall use the symbol $\pm$ to denote either $+$ or $-$.
Then, by Theorem \ref{braidformula-thm},
$\sW_{m,n,\bphi\pm\delta}(t_c)=\sW_{m,n,\bphi\pm\delta,\kappa_c}$
as long as $\delta>0$ is sufficiently small. 
Let
$\bar\kappa_c=(\kappa_c\text{ mod }2m)\in\Z/2m\Z$.
Consider now the two sequences 
$\eps^+=(\eps^+_k)_{k=1}^{2|m|}$ and 
$\eps^-=(\eps^-_k)_{k=1}^{2|m|}$
($\eps^\pm_k\in\{0,1\}$) of Definition \ref{braidword-def}
for $(m,n,\bphi\pm\delta,\bar\kappa_c)$
which are equal to  
$\eps'[m,\ell,\bphi\pm\delta,\bar\kappa_c]$
of Notation \ref{EpsPrimeSeq} respectively.
One finds:
\begin{align}
\eps^+_k=&\eps_k^{\prime[m,\ell,\bphi+\delta,\kappa_c]}
\equiv
\left\lfloor 
\frac{\ell}{|m|} (k-1)-\frac{\delta}{\pi}+k_0
\right\rfloor
\pmod 2\qquad (k=1,\dots,2|m|), 
\label{eps-plus}\\
\eps^-_k=&\eps_k^{\prime[m,\ell,\bphi-\delta,\kappa_c]}
\equiv
\left\lfloor 
\frac{\ell}{|m|} (k-1)+\frac{\delta}{\pi}+k_0
\right\rfloor
\pmod 2\qquad (k=1,\dots,2|m|).
\label{eps-minus} 
\end{align}
As noted in Remark \ref{rem-table1},
the `$\bb\dd\pp\qq$-words' $\sW_{m,n,\bphi\pm\delta,\kappa_c}$
are obtained from the `$01$-words' $\eps^\pm$ by replacing letters
$0,1$ by $\qq,\bb$ when $m<0$ (resp. $\dd,\pp$ when $m>0$).
If $|m|=1$, then $m=\ell=1$ so that $\sW_{m,n,\bphi\pm\delta,\kappa_c}$
are in $\{\pp\dd,\dd\pp,\bb\qq,\qq\bb\}$ which forms a single 
extended class; hence the assertion of Lemma \ref{phi-jump-k} holds
for $m=1$.

In the following part of the proof, let us 
assume $|m|>1$ so that $0<|\ell|<|m|$ for $(m,n)\in\mathscr{P}$.
We shall compare the lower Christoffel word
$\cww_{\frac{|\ell|}{|m|-|\ell|}}\in \{0,1\}^{|m|}$ with the circular difference sequence
$\Delta\eps^{\pm}=(\Delta\eps^\pm_k)_{k=1}^{2|m|}\in(\Z/2\Z)^{2|m|}$ 
defined by 
$$
\Delta\eps^\pm_k=\eps^\pm_{k+1}-\eps^\pm_k
\qquad(k=1,\dots,2|m|),
$$
where we interpret $\pm$ respectively as $+$ or $-$, and
$\eps^\pm_{2|m|+1}$ as $\eps^\pm_{1}$.
In fact, by general theory of mechanical words (cf. \cite{BS02} \S 2.1.2.),
we know that $ \Delta\eps^{\pm}$ are circular conjugate to 
the doubled Chistoffel word:
$\cww_{\frac{|\ell|}{|m|-|\ell|}}\cww_{\frac{|\ell|}{|m|-|\ell|}}$
in $(\Z/2\Z)^{2|m|}$, from which we can guess shapes of 
the sequences $\eps^\pm$ as follows.

\begin{Claim}
\label{palindromic-claim}
Notations being as above, 
let $\sim$ denote the circular equivalence of words in $(\Z/2\Z)^{2|m|}$,
and the bar convention denote the letter interchange $0\leftrightarrow 1$ in
$ (\Z/2\Z)$, i.e., $\overline{0}=1$, $\overline{1}=0$.
Let $\eps^\pm$ be either $\eps^+$ or $\eps^-$.
\begin{roster}
\item[(i)]
If $\ell$ is odd, then 
$\eps^\pm
\sim M\overline{M}
$
for some palindromic word $M$ of length $|m|$.
\item[(ii)]
If $\ell$ is even, then
$
\eps^\pm\sim MNMN$
for some palindromic words $M, N$ whose length sum equals $|m|$. 
\end{roster}
\end{Claim}

\begin{proof}[Proof of the claim]
Note first that $0<\frac{|\ell|}{|m|-|\ell|}<2$
by assumption.
Let $\frac{|\ell|}{|m|-|\ell|}=\frac{q}{p}\oplus\frac{q'}{p'}$ be the
standard Faray decomposition of fractional numbers and 
let $\cww_{q/p}=0\mu 1$, $\cww_{{q'}/{p'}}=0\nu 1$ where 
$\mu,\nu$ are the central palindromic words of them respectively. 
Then, 
$
\cww_{\frac{|\ell|}{|m|-|\ell|}}=0\mu 10\nu 1=0\nu 01\mu 1
$
(cf. \cite{BR06}, Proposition 6.1, \cite{Reu19}).
\newline
(i) Suppose $\ell$ is odd, then exactly one of $q$ or $q'$ is even.
Assume first $q$ is even. Then $q'$ is odd, and $p$ is also odd 
as $\gcd(p,q)=1$. Note that $|m|\equiv p'$ mod 2.
Since $|\mu|_0=p-1$ is even and $|\mu|_1=q-1$ is odd, 
the palindromic word $\mu$ has central letter $1$ and is of the form
 $\mu=\ivec{\mu}1\ovec{\mu}$.
If $m$ (and hence $p'$) is even, 
then $|\nu|_0=p'-1$ is odd and $|\nu|_1=q'-1$ is even
so that the palindromic word $\nu$ 
has central letter $0$ and is of the form $\nu=\ivec{\nu}0\ovec{\nu}$.
Hence, in this case of $m\equiv 0$, $\ell\equiv 1 \pmod 2$:
\begin{equation}
\label{DeltaEpsEvenOdd}
\cww_{\frac{|\ell|}{|m|-|\ell|}}\cww_{\frac{|\ell|}{|m|-|\ell|}}
\sim( 0\ivec{\nu}0\ovec{\nu}01\ivec{\mu}1\ovec{\mu}1)^2
\sim ( \ovec{\mu} 10\ivec{\nu}0\ovec{\nu}01\ivec{\mu})1
 ( \ovec{\mu} 10\ivec{\nu}0\ovec{\nu}01\ivec{\mu})1.
\end{equation}
The central letter $0$ of  $ ( \ovec{\mu} 10\ivec{\nu}0\ovec{\nu}01\ivec{\mu})$
in $\Delta\eps^{\pm}$ 
gives a consecutive term $\mathtt{xx}\in\{00,11\}$ in $\eps^\pm$.
To recover the sequence $\eps^\pm$ from $\Delta\eps^{\pm}$,
we shall apply finite difference calculus:
By applying summation of
$\ovec{\mu} 10\ivec{\nu}$ (resp. $\ovec{\nu}01\ivec{\mu}$)
toward left (resp. right) directions from $\mathtt{xx}$,
we obtain a palindromic (circular) subword $M$ of length $m$ 
(even) in $\eps^\pm$.
This, together with the fact 
$\eps^\pm(k)=\overline{\eps^{\pm}(k+m)}$ for every $k$ 
that follows from (\ref{eps-plus})-(\ref{eps-minus}) when $\ell$ is odd,
derives $\eps^{\pm}\sim M\overline{M}$.
If $m$ (hence $p'$) is odd, then the palindromic word $\nu$ has no central letter 
and is decomposed into the form $\nu=\ivec{\nu}\ovec{\nu}$.
Therefore, in this case of $m\equiv\ell\equiv 1 \pmod 2$: 
\begin{equation}
\cww_{\frac{|\ell|}{|m|-|\ell|}}\cww_{\frac{|\ell|}{|m|-|\ell|}}
\sim( 0\ivec{\nu}\ovec{\nu}01\ivec{\mu}1\ovec{\mu}1)^2
\sim ( \ovec{\mu}10\ivec{\nu}\ovec{\nu}01\ivec{\mu})1
 (\ovec{\mu}10\ivec{\nu}\ovec{\nu}01\ivec{\mu})1
.
\end{equation}
The palindromic word $ \ovec{\mu}10\ivec{\nu}\ovec{\nu}01\ivec{\mu}$ 
in $\Delta\eps^\pm$ produces a palindromic word $M$ centered at a
letter $\mathtt{x}\in\{0,1\}$ with length $m$ (odd). 
It follows similarly from finite difference calculus
that $\eps^{\pm}\sim M\overline{M}$.
In the case $q'$ is even, we may argue in the same way after
interchanging the roles of $\mu$ and $\nu$.
\newline
(ii) Suppose $\ell$ is even, then $|m|-|\ell|$ is odd so that exactly one of 
$p$ and $p'$ is odd. Assume first $p$ is even. Then $p'$ and $q$ are odd,
and $q'=|\ell|-q$ is also odd. This occurs only when $|m|$ is odd.
Since $|\mu|_0=p-1$ is odd, and $|\mu|_1=q-1$ is even, the palindromic
word $\mu$ has central letter 0 so as to be 
in the form $\mu=\ivec{\mu}0\ovec{\mu}$.
Since $|\nu|_0=p'-1$ is even and $|\nu|_1=q'-1$ is even,
the palindromic word $\nu$ is of the form
$\nu=\ivec{\nu}\ovec{\nu}$ with no central letter.
Thus, in the case $m\equiv 1$, $\ell\equiv 0 \pmod 2$: 
\begin{equation}
\cww_{\frac{|\ell|}{|m|-|\ell|}}\cww_{\frac{|\ell|}{|m|-|\ell|}}
\sim(1\ivec{\mu}0\ovec{\mu}1)
 0(\ivec{\nu}\ovec{\nu})0(1\ivec{\mu}0\ovec{\mu}1)
 0(\ivec{\nu}\ovec{\nu})0.
\end{equation}
The palindromic word $1\ivec{\mu}0\ovec{\mu}1$ (resp.
$\ivec{\nu}\ovec{\nu}$) in $\Delta\eps^\pm$ gives rise to
a palindromic word $M$ (resp. $N$) of odd (resp. even) length.
The sum of lengths of $M$ and $N$ is $|m|$ (odd).
It follows that $\eps^{\pm}\sim MNMN$.
This is also compatible with the fact after 
(\ref{eps-plus})-(\ref{eps-minus}) that
$\eps^\pm(k)=\eps^{\pm}(k+m)$ if $\ell$ is even.
In the case $p'$ is even, we may argue in the same way after
interchanging the roles of $\mu$ and $\nu$.
\end{proof}

\begin{Remark}[A flaw in \cite{KNO}]
The above Claim \ref{palindromic-claim} (i) generalizes 
the part of existence of the palindromic word $\sH_{m,n}$ in
\cite[Proposition 4.11]{KNO}.
In fact, an argument in \cite[p.219, line -$3$]{KNO} 
detecting $\sH_{m,n}$ had a flaw in that
$\cww_{|\ell/(m-\ell)|}$
has no palindromic conjugate
in the case of even $m$ and odd $\ell$.
The flaw is corrected in the above proof
of Claim \ref{palindromic-claim} based on (\ref{DeltaEpsEvenOdd})
where is shown that $\eps^\pm$ has palindromic conjugate 
even though $\Delta\eps^\pm$ has none.
\end{Remark}

Now, let us return to the proof of Collision-Jump Lemma \ref{phi-jump-k}.
We first consider the case $m<0$. 
Suppose that $\ell$ is odd. Then, according to Claim \ref{palindromic-claim} (i),
there exists a palindromic word $M\in\{0,1\}^{2|m|}$
such that
$\sW_{m,n,\bphi-\delta,\kappa_c}$ is obtained as the image of 
$M\overline{M}$ by the monoid homomorphism
$\{0,1\}^\ast\to\bar\Gamma^{2}$
($0\mapsto \qq, 1\mapsto \bb$).
Noting that the bar convention interchanges $0\leftrightarrow 1$
and that the mirror reflection $\iota$ interchanges $\bb\leftrightarrow \qq$,
we may write 
$$
\sW_{m,n,\bphi-\delta,\kappa_c}\approx M(\bb,\qq)\cdot M(\qq,\bb) 
=M(\bb,\qq)\cdot \iota(M(\bb,\qq)),
$$
where $\approx$ represents conjugacy in $\bar\Gamma^2$.
Now we shall use the geometric symmetry 
(\ref{geo-source}) to compute the $\bar\Gamma^2$-conjugacy 
class of $\sW_{m,n,\bphi+\delta,\kappa_c}$.
Noting that $M(\mathtt{x},\mathtt{y})^{-1}=
M(\mathtt{x}^{-1},\mathtt{y}^{-1})$
by palindromicity of $M$, we find
\begin{align*}
\sW_{m,n,\bphi+\delta,\kappa_c}
&\approx\sA\,\sW_{m,n,\bphi-\delta,\kappa_c}^{-1}\sA 
=\sA\Bigl(M(\bb,\qq)\cdot M(\qq,\bb)\Bigr)^{-1}\sA \\
&=M(\sA\qq\sA,\sA\bb\sA)^{-1}\cdot M(\sA\bb\sA,\sA\qq\sA)^{-1} 
=M(\bb,\qq)\cdot M(\qq,\bb) \\
&=
\sW_{m,n,\bphi-\delta,\kappa_c}.
\end{align*}
Since $\iota(M(\bb,\qq)\cdot M(\qq,\bb))=M(\qq,\bb)\cdot M(\qq,\bb)
\approx 
M(\bb,\qq)\cdot M(\qq,\bb)$, we conclude 
$
C_{m,n,\bphi+\delta}=\iota(C_{m,n,\bphi-\delta}).
$
Suppose that $\ell$ is even. 
Then, according to Claim \ref{palindromic-claim} (ii),
there exist palindromic words $M,N\in\{0,1\}^{2|m|}$
such that
$\sW_{m,n,\bphi-\delta,\kappa_c}$ is obtained as the image of 
$MNMN$ by the monoid homomorphism
$\{0,1\}^\ast\to\bar\Gamma^{2}$
($0\mapsto \qq, 1\mapsto \bb$).
Write $\sW_{m,n,\bphi-\delta,\kappa_c}\approx
M(\bb,\qq)\cdot N(\bb,\qq)\cdot M(\bb,\qq)\cdot N(\bb,\qq)$.
By the geometric symmetry 
(\ref{geo-source}),
we compute the $\bar\Gamma^2$-conjugacy class of 
$\sW_{m,n,\bphi+\delta,\kappa_c}$ as follows: 
\begin{align*}
\sW_{m,n,\bphi+\delta,\kappa_c}
&\approx\sA\,\sW_{m,n,\bphi-\delta,\kappa_c}^{-1}\sA 
=\sA\Bigl(M(\bb,\qq)\cdot N(\bb,\qq)\cdot
M(\bb,\qq)\cdot N(\bb,\qq)\Bigr)^{-1}\sA \\
&=N(\sA\bb\sA,\sA\qq\sA)^{-1}\cdot M(\sA\bb\sA,\sA\qq\sA)^{-1} \cdot
N(\sA\bb\sA,\sA\qq\sA)^{-1}\cdot M(\sA\bb\sA,\sA\qq\sA)^{-1} \\
&=N(\qq,\bb)\cdot M(\qq,\bb)\cdot N(\qq,\bb)\cdot M(\qq,\bb) \\
&=\iota\Bigl(N(\bb,\qq)\cdot M(\bb,\qq)\cdot
N(\bb,\qq)\cdot M(\bb,\qq)\Bigr)
\approx
\iota\bigl(\sW_{m,n,\bphi-\delta,\kappa_c}\bigr).
\end{align*}
This implies $
C_{m,n,\bphi+\delta}=\iota(C_{m,n,\bphi-\delta}).
$
The case $m>0$ can be proven exactly in the same way as above after
replacing the role of $\qq,\bb$ by $\dd,\pp$ respectively
(cf. Remark \ref{rem-table1}).
\end{proof}

\begin{Definition}[Lissajous 3-braid extended class of first and second kinds]
Decompose the set $\mathscr{P}$ into the following two subsets:
\begin{align*}
\mathscr{P}_1&:=\left\{
(m,n)\in\Z^2
\left|
\begin{matrix}
 \gcd(m,n)=1,m\equiv n\equiv 1\textrm{ mod }3 \\
 \ m\not\equiv n \ \mathrm{ mod }\  6,\ 
 mn<0, \ |m|<|n|\le 2|m|
\end{matrix}
\right.
\right\}; \\
\mathscr{P}_2&:=\left\{
(m,n)\in\Z^2
\left|
\begin{matrix}
 \gcd(m,n)=1,m\equiv n\equiv 1\textrm{ mod }3 \\
\ m\equiv n \ \mathrm{ mod }\  6,\  mn<0, \ |m|<|n|\le 2|m|
\end{matrix}
\right.
\right\}.
\end{align*}
For $(m,n)\in \mathscr{P}_1$
(resp. for $(m,n)\in \mathscr{P}_2$),
we call $\wtilC_{m,n}$ the 
{\it Lissajous (3-braid) extended class} of the first kind (resp. the second kind). Moreover we call {\it any} conjugacy class 
of $\mathcal{B}_3$ lying in $\wtilC_{m,n}$ 
{\it a Lissajous 3-braid class} 
of the first kind (resp. the second kind)
respectively.

\end{Definition}

\begin{Proposition}[Properties of Lissajous 3-braid parameter set
$\mathscr{P}=\mathscr{P}_1\cup\mathscr{P}_2$]
\label{mirror-split}
\begin{roster}
\item[]
\item[(i)]
For each collision-free Lissajous datum $(m,n,\bphi)$,
there exists 
$(m,n)\in \mathscr{P}=
\mathscr{P}_1\cup\mathscr{P}_2$
such that the conjugacy class $C_{m,n,\bphi}$
is contained in the extended class
$\wtilC_{m,n}$.
\item[(ii)]
If $(m,n)\in \mathscr{P}_1$, then
the extended class $\wtilC_{m,n}$ consists of 
a single conjugacy class
$$
\wtilC_{m,n}=C_{m,n,\bphi} 
$$ 
for every phase difference $\bphi$
with which $(m,n,\bphi)$ being a collision-free datum.
\item[(iii)]
If $(m,n)\in \mathscr{P}_2$, then
the extended class $\wtilC_{m,n}$ splits into two distinct
conjugacy classes :
$$
\wtilC_{m,n}=C_{m,n,\bphi} \sqcup C_{m,n,\bphi'}
$$ 
for two phase differences $\bphi\ne\bphi'$
with which $(m,n,\bphi)$, $(m,n,\bphi')$ being 
collision-free data. 
\end{roster}

\end{Proposition}

\begin{proof}
(i) is nothing but Proposition \ref{reduction1}.
(ii): If $(m,n)\in \mathscr{P}_1$, then $\ell:=\frac{m-n}{3}$ is odd.
By Proposition \ref{CollisionFreeProp}, $\bphi=0$ satisfies collision-free
condtion, and $\wtilC_{m,n}= C_{m,n,0}\cup \iota(C_{m,n,0})$
by Corollary \ref{independencePhi}. 
The class $C_{m,n,0}$ is studied in \cite{KNO} which is invariant
under the mirror involution $\iota$.
So it follows that $\wtilC_{m,n}= C_{m,n,0}=C_{m,n,\bphi}$
for any collision-free datum $(m,n,\bphi)$.  
(iii): If $(m,n)\in \mathscr{P}_2$, then $\ell:=\frac{m-n}{3}$ is even.
By Proposition \ref{CollisionFreeProp}, $\bphi=0$ does give a collision,
hence Lemma \ref{phi-jump-k} and
Corollary \ref{independencePhi} imply that
$$
\wtilC_{m,n}= C_{m,n,\eps}\cup C_{m,n,-\eps}
=C_{m,n,\eps}\cup \iota(C_{m,n,-\eps})
$$ 
for a sufficiently small $\eps>0$.
To conclude the assertion, it suffices to show that 
$\wtilC_{m,n}$ has any element $\sR_{m,n}$ which is
not conjugate to $\iota(\sR_{m,n})$ in $\mathcal{B}_3$.
We shall postpone seeing it till 
Lemma \ref{explicit-representative} (c)
for a specifically chosen representative
$\sR_{m,n}\in \wtilC_{m,n}$ given later in 
Definition \ref{RmnVmn}.
\end{proof}

\section{Level and slope}

Let $\{0,1\}^\ast$ be the free monoid generated by the two symbols $0,1$.
In \cite[Definition  4.6]{KNO}, we introduced a Sturrmian morphism
(called the ``level lifting morphism'') 
$\phi_N:   \{0,1\}^\ast\to \{0,1\}^\ast$
for each positive integer $N$ defined by 
$$
\phi_N:
\begin{cases}
0 & \mapsto (101)^{N-1}\cdot1 , \\
1 & \mapsto (101)^{N}\cdot 1.
\end{cases}
$$
Two bi-infinite sequences $(\delta_k), (\delta'_k)\in
\prod^{\infty}_{-\infty}\{0,1\}$
are called {\it shift-equivalent} if they are equal sequences
regardless of suffixes, in other words, there exists $r\in\Z$ 
such that $\delta_{k+r}=\delta_k'$ for all $k \in\Z$.
Let $\prod^{\infty}_{-\infty}\{0,1\}/ \sim$ denote 
the set of shift-equivalence classes of bi-infinite sequences.
For a finite word $w\in\{0,1\}^\ast$, 
we write $[{}^\infty w^\infty]$ for the shift-equivalence
class defined by repeating $w$ infinitely many times
to the left and right directions.

\begin{Proposition} \label{finding_ch}
Given $(m,n)\in \mathscr{P}$ with $\ell:=(m-n)/3$, there exists
a unique pair $(N,\xi)\in \N \times \Q_{\ge 0}$
such that
$\xi=\frac{q}{p}$ $(\gcd(p,q)=\mathrm{gcd}(p+q,3)=1)$ 
and 
$[{}^\infty\phi_N(\cww_{q/p})^\infty]$ is the shift-equivalence class of 
$\Delta\eps'\la m,\ell \ra$.
The integer $N\ge 1$ is determined by
$\frac{2N+1}{3N+1}<\frac{|\ell|}{|m|}\le \frac{2N-1}{3N-2}$. 
\end{Proposition}

\begin{proof}[Sketch Proof]
This proposition is only a slight modification of \cite[Proposition 4.8]{KNO}.
where dealt the case of Lissajous classes of the first kind.
We only need to modify the argument in loc.cit. by relaxing the 
condition ``$\gcd(p+q,6)=1$ and $\ell:$ odd''
to ``$\gcd(p+q,3)=1$ and $\ell$ arbitrary'', which
allows us to include the Lissajous classes of the second kind.
\end{proof}

\begin{Corollary}
\label{EvaluationEll}
For $(m,n)\in \mathscr{P}$ with $\ell:=(m-n)/3$, we have
\begin{roster}
\item[(i)] $\ell$ and $m$ are coprime and $m\ell>0$;
\item[(ii)] If $|m|=1$ then $m=\ell=1$;
\item[(iii)] $\displaystyle \frac23<\left|\frac{\ell}{m}\right|\le 1$;
\end{roster}
\end{Corollary}

\begin{proof}
Properties (i), (ii) for $\ell$ follow immediately from the 
definition of $\mathscr{P}$. 
(iii) is a direct consequence of Proposition \ref{finding_ch}
\end{proof}

\begin{Definition}[Level and Slope]  
\label{level-slope}
Define a monotonically decreasing sequence 
$\left(u_N:=\frac{3N-1}{3N-2}\right)_{N\ge 1}$ 
so that the interval $(1,2]$ is decomposed as 
$(1,2]=\bigcup_{N\ge 1} (u_{N+1},u_N]$.
For $(m,n)\in\mathscr{P}$, we call $N\in\N$ with 
\begin{equation}
-\frac{n}{m}
=\left|\frac{n}{m}\right|\in  (u_{N+1},u_N]
\quad
\left( \Leftrightarrow 
\frac{3N+2}{3N+1}<-\frac{n}{m}\le \frac{3N-1}{3N-2}
\right).
\end{equation}
the {\it level} associated to $(m,n)\in\mathscr{P}$
(for which $mn<0$ 
and $|m| < |n| \le 2|m|$ by definition).
Let $p>0,q\ge 0$ be integers satisfying 
\begin{equation}
\label{ml-vs-pq}
\begin{cases}
|m| = p(3N-2)+q(3N+1) , \\
|\ell| = p(2N-1)+q(2N+1).
\end{cases}
\left(
\Leftrightarrow
\begin{cases}
p = (3N+1)|\ell|-(2N+1)|m| , \\
q = -(3N-2)|\ell|+(2N-1)|m|.
\end{cases}
\right)
\end{equation}
with 
$\ell:=(m-n)/3$ and the level $N$.
We call the nonnegative rational $\xi=\frac{q}{p}$ the {\it (Christoffel) slope}
associated to  $(m,n)\in\mathscr{P}$.
\end{Definition}

\begin{Proposition}
\label{bijectionPL}
The correspondence $(m,n)\mapsto  (N,\xi)$
in Definition \ref{level-slope} %L(m,n)$ 
gives a bijection from $\mathscr{P}$ onto
$$
\mathcal{L}:=\left\{
(N,\xi)\in \N\times \Q_{\ge 0}
\left|\,
\xi=\frac{q}{p},\,\gcd(p,q)=\mathrm{gcd}(p+q,3)=1
\right.
\right\}.
$$
\end{Proposition}

\begin{proof}
This is an easy extension of the bijection stated in 
\cite[Theorem 1.1 (iv)]{KNO}. The proof follows 
by observing the two equivalences 
\begin{equation}
\begin{cases}
|m| = p(3N-2)+q(3N+1) ; \\
|\ell| = p(2N-1)+q(2N+1)
\end{cases}
\Longleftrightarrow 
\begin{cases}
p = (3N+1)|\ell|-(2N+1)|m|; \\
q = -(3N-2)|\ell|+(2N-1)|m|
\end{cases}
\end{equation}
and
\begin{equation}
\label{mn-levelN}
\frac{2N+1}{3N+1}<\frac{|\ell|}{|m|}\le \frac{2N-1}{3N-2}
\Longleftrightarrow 
\frac{3N+2}{3N+1}<-\frac{n}{m}\le \frac{3N-1}{3N-2}
\end{equation}
(cf.~\cite[(4.4)]{KNO} and its subsequent discussions).
\end{proof}

\begin{proof}[Proof of Theorem \ref{maintheorem}]
(i) The collision-free condition is established in Proposition \ref{CollisionFreeProp}
in the case $m\equiv n\equiv 1\pmod 3$.
This, together with symmetric properties under
$m\mapsto \pm m$, $n\mapsto \pm n$ in
Proposition \ref{SymmetricReduction} (i), proves the assertion.
(ii)
The independence of the extended class of $C_{m,n,\bphi}$ w.r.t. $\bphi$ 
is shown in Corollary \ref{independencePhi}.
(iii) The case $(m,n)=(1,1)$ needs exceptional treatment, where three points
$a(t),b(t),c(t)$ run on a simple closed curve tracing cyclically one another.
The associated braid is evidently periodic of order 3.
Before going to prove (iv), we proceed on (v) and (vi).
(v) Proposition \ref{finding_ch} shows the existence of label $(N,q/p)\in \mathcal{L}$
for each $(m,n)\in\mathscr{P}$. The fundamental sequence $(\eps_k')_{k\in\Z}$ for
representatives $\sW_{m,n,\bphi,t_0}\in \bar{C}_{m,n}$ can be recovered
from $(N,q/p)$ by computing `$\pmod 2$-indefinite sums' from 
the bi-infinite sequence ${}^\infty \phi_N(\cww_{q/p})^\infty$.
In the next section, we will discuss a specific choice of $(\bphi_0,t_0)$ for 
every $(m,n)\in\mathscr{P}$ by which 
the assignment $\mathscr{P}\ni (m,n)\mapsto \sW_{m,n,\bphi_0,t_0}\in \bar{C}_{m,n}$
gives a good representative from a combinatorial viewpoint of Christoffel words.
(vi) The bijectivity is proved in Proposition \ref{bijectionPL}.
Finally we discuss the proof of (iv):
(iv) The surjectivity of $\mathscr{P}\ni(m,n)\mapsto \bar{C}_{m,n}$ follows 
directly from the definition. For the injectivity, it suffices to know how
$(N,q/p)$ can be read off from the elements of $\bar{C}_{m,n}$.
Noting that $\bar\Gamma^2$ is the free product 
$\{1,\bb,,\pp\}\ast \{1,\dd,\qq\}$, pick an element $w\in \bar{C}_{m,n}$
so that the reduced expression of $w$ as a $\bb\dd\pp\qq$-word
is also reduced as a circular word. Then, $N$ is determined by the lengths
of the left and right clusters in ${}^\infty w^\infty$.
Then, since  ${}^\infty w^\infty={}^\infty\phi_N(\cww_{q/p})^\infty$,
we can read off the circular word of $\cww_{q/p}$.
Then $\cww_{q/p}$ is determined as the lexicographical minimal 
among its cyclic conjugates. This settles the proof of the assertion.

\end{proof}

\section{A normalization of Lissajous words}
 
In this section, we will define a good representative element 
of the Lissajous extended class $\wtilC_{m,n}$ for every 
$(m,n)\in\mathscr{P}$.
For $(m,n)\in\mathscr{P}_1$, we already have a good
representative $\sW_{m,n}:=\sW_{m,n,0,0}$ in $\wtilC_{m,n}$
(same as introduced in \cite{KNO}, see Remark \ref{oldW}).
In fact, $\sW_{m,n}$ has a distinguished 
``double-palindromic decomposition'' $\sW_{m,n}=\sH_{m,n}\sH_{n,m}$
where $\sH_{m,n}, \sH_{n,m}$ are represented by palindromic 
$\bb\dd\pp\qq$-words and satisfy $\sH_{m,n}=\iota(\sH_{n,m})$.
However, for $(m,n)\in\mathscr{P}_2$, one cannot find such
double-palindromic representatives in $\wtilC_{m,n}$.

In this section, for every $(m,n)\in \mathscr{P}$,
we shall take another way to choose a representative
$\sR_{m,n} \in \wtilC_{m,n}$ by defining 
$\sR_{m,n}:=\sW_{m,n,\bphi,t_0}$
after selecting suitable real parameters 
$\bphi_0$ (phase difference) and $t_0$ (initial time).
As will be seen below, $\sR_{m,n}$ has a nice interpretation 
as a $\bb\dd\pp\qq$-word
in regards of level-lifted Christoffel word $\phi_N(\cww_{q/p}\cdot\cww_{q/p})$.

Let us recall a detailed procedure for assigning a $\bb\dd\pp\qq$-word
$\sW_{m,n,\bphi}(t_0)$ 
to any given collision-free datum $(m,n,\bphi)$ and and a departure time
$t_0\in\R$ according to Theorem \ref{braidformula-thm}.
The shape curve $\psi(\Delta_{m,n,\bphi}(t))$ passes vertical borders
at the times $t=\frac{2k+1}{12|m|}$ $(k\in\Z)$, and the 
the sequence $(\eps_k')_{k=1}^{2|m|}$ encodes its itinerary during the time
$[t_0,t_0+\frac13)$
in such a way that $\eps'_k=0 $ (resp. $=1$)
if and only if  $\psi(\Delta_{m,n\bphi}(t))$
passes across the positive (resp. negative) 
border at $ t=\frac{2k+1}{12|m|}$ ($k\in [\kappa_0,\kappa_0+2|m|]\cap\Z$).
We see that
the sequence $(\eps'_k)$ in (\ref{EpsPrimeTime})
equals to 
$$
\eps_k^{\prime[m,\ell,\bphi,\kappa_0]}
\equiv
\left\lfloor 
\frac{\ell}{|m|} (k+\kappa_0) -\frac{\ell}{2|m|}-\frac{\bphi}{\pi} \right\rfloor \pmod 2
$$
of Notation \ref{EpsPrimeSeq} for $k=1,\dots,2|m|$.
In the sequel, we extend the sequence $(\eps_k')$ bi-infinitely 
for all $k\in\Z$ by the above congruence property. 

Now, suppose $(m,n)\in\mathscr{P}$ so that $\ell:=(m-n)/3$ has
the same sign with $m$. Assume also that $(m,n)\ne (1,-2)$ so that
$\frac23<\frac{\ell}{m}<1$.
Then the bi-infinite difference sequence $(\Delta\eps_k')_{k\in\Z}$ defined by
$$
\Delta\eps_k':=\eps_{k+1}'-\eps_k'
$$
is shift-equivalent (in the sense of \S 5)
with the bi-infinitely extended Christoffel word ${}^\infty(\cww_{\frac{\ell}{m-\ell}}){}^\infty$,
and to ${}^\infty \phi_N(\cww_{q/p}){}^\infty$ if $(m,n)\in\mathscr{P}$ 
has label $(N,q/p)\in\mathcal{L}$. This, in turn, implies that 
$(\eps_k')_{k\in\Z}$ is composed of words obtained as indefinite sums
$(100)^{r-1}1$, $(011)^{r-1}0$ $(r=N,N+1)$ 
of $\phi_N(0)= (101)^{N-1}\cdot1$ and $\phi_N(1)= (101)^{N}\cdot 1$,
which are mapped to 
{\it right (odd) clusters} $(\pp\qq)^{r-1}\pp$, $(\qq\pp)^{r-1}\qq$
or {\it left (odd) clusters}
$(\bb\dd)^{r-1}\bb$, $(\dd\bb)^{r-1}\dd$ in $\bar\Gamma^2$.

\begin{Remark}[Misprints of \cite{KNO}]
In \cite[p.218, line $-2$]{KNO}, the exponent of $\delta$ in
$(\delta_k^{\prime[n,\ell]})_{k=k_0,\dots,k_1}$ should read
$(\delta_k^{\prime[m,\ell]})_{k=k_0,\dots,k_1}$.
Accordingly, in \cite[p.219, (4.6)]{KNO}, there appeared a couple of 
typo: The corrected 
formula reads as follows.
\begin{equation}
\label{recoverEps}
 (\eps_k^{\prime[{m},\ell]})_{k=k_0,\dots,k_1}
 =
\begin{cases}
(100)^{r-1}1 &(\eps'_{k_0}=\underline{\mathbf 1}), \\
(011)^{r-1}0 &(\eps'_{k_0}=\underline{\mathbf 0}).
\end{cases}
\end{equation}
In \cite[p.219, line 8-9]{KNO}, `left' and `right' should be permuted:
We call a block of the form $(\pp\qq)^{r-1}\pp$ or $(\qq\pp)^{r-1}\qq$
($r\in\N$) a {\it \underline{\bf right} (odd) cluster}, and call a block of the form 
$(\bb\dd)^{r-1}\bb$ or $(\dd\bb)^{r-1}\dd$ ($r\in\N$) a 
{\it \underline{\bf left} (odd) cluster}.
\end{Remark}

We are going to cut off a best period of length $2|m|$ from
the bi-infinite sequence $(\eps_k')_{k\in\Z}$
that produces a $\bb\dd\pp\qq$-word obtained by arranging 
alternatively left/right clusters of lengths $3r-2$ ($r\in\{N,N+1\}$)
according to the 01-sequence encoded in $\cww_{q/p}$.

\begin{Definition}
\label{def_normalized-bdpq-word}
Let $\cww_{q/p}=x_1\cdots x_{p+q}\in\{0,1\}^{p+q}$ be the lower Christoffel word of slope $q/p$ (\ref{def:Christoffel}).
A {\it normalized $\bb\dd\pp\qq$-word} for $(N,q/p)\in \mathcal{L}$ is 
a word in the set of letters $\{\bb,\dd,\pp,\qq\}$ of the form
$w_1w_2\cdots w_{p+q}$ such that
\begin{enumerate}
\item If $x_i=0$ then $w_i\in \{(\pp\qq)^{N-1}\pp$, $(\qq\pp)^{N-1}\qq,(\bb\dd)^{N-1}\bb,
(\dd\bb)^{N-1}\dd\}$ for $i=1,\dots, p+q$.

\item If $x_i=1$ then $w_i\in \{(\pp\qq)^{N}\pp$, $(\qq\pp)^{N}\qq,(\bb\dd)^{N}\bb,
(\dd\bb)^{N}\dd\}$ for $i=1,\dots, p+q$.

\item
If $w_1\in \{(\pp\qq)^{N-1}\pp, 
(\dd\bb)^{N-1}\dd \}$, 
then,
for $i=1,\dots, p+q-1$, the adjacent words
$w_i$ and $w_{i+1}$ respectively
belong to different subsets of
$\{(\pp\qq)^{N-1}\pp, (\pp\qq)^{N}\pp\}$
or 
$ \{(\dd\bb)^{N-1}\dd, (\dd\bb)^{N}\dd\}$.
\\
If $w_1\in \{(\qq\pp)^{N-1}\qq, (\bb\dd)^{N-1}\bb\}$, 
then,
for $i=1,\dots, p+q-1$, the adjacent words
$w_i$ and $w_{i+1}$ respectively
belong to different subsets of
$\{(\qq\pp)^{N-1}\qq, (\qq\pp)^{N}\qq\}$
or 
$\{(\bb\dd)^{N-1}\bb, (\bb\dd)^{N}\bb\}$.

\end{enumerate} 
\end{Definition}

It is not difficult to see that for every $(N,q/p)\in \mathcal{L}$
there are exactly four normalized $\bb\dd\pp\qq$-words,
each of which is determined by the initial letter from 
$\{\bb,\dd,\pp,\qq\}$.

\begin{Lemma}
\label{normalized-companion}
The four normalized $\bb\dd\pp\qq$-words for $(N,q/p)\in \mathcal{L}$
lie in the same extended class.
\end{Lemma}

\begin{proof}
We easily see from Table \ref{table1} that the conjugation by 
$\sA$ switches $\bb\leftrightarrow \dd$, 
$\pp\leftrightarrow \qq$ and that
the mirror involution $\iota$ switches 
$\pp\leftrightarrow \dd$, 
$\qq\leftrightarrow \bb$.
The assertion follows from this observation.
\end{proof}

Now, recall that any element of $\bar\Gamma^2$ 
is represented uniquely by 
a reduced word in $\{\bb,\dd,\pp,\qq\}$.
Here is a sufficient condition to have 
$\sW_{m,n,\bphi,\kappa_0}$
as a product of two normalized 
$\bb\dd\pp\qq$-words in $\wtilC_{m,n}$ for 
$(m,n)\in\mathscr{P}$:

\begin{Proposition}
\label{prop-normalizedBDPQ}
Given $(m,n)\in\mathscr{P}$ and $t_0\in\R$, set
$\ell:=(m-n)/3$ and 
$\kappa_0:=\lceil (12|m|t_0-1)/2\rceil$. 
Let $(N,q/p)\in \mathcal{L}$ be the label corresponding to $(m,n)$.
If $\bphi\in\R$ satisfies
$$
0<\left|\frac{\ell}{m}\right|
\left(
\frac32-\kappa_0
\right)
+\frac{\bphi}{\pi}\sgn(\ell)<\frac{1}{|m|},
$$
then $(m,n,\bphi)$ is a collision-free datum and 
$\sW_{m,n,\bphi,\kappa_0}$ gives a product of two
normalized $\bb\dd\pp\qq$-word
for $(N,q/p)$.
\end{Proposition}

\begin {proof} We first note that $m\ell>0$ 
for every parameter $(m,n)\in\mathscr{P}$.
Set $\epsilon:=\frac{\ell}{m}\left(
\frac32-\kappa_0
\right)
+\frac{\bphi}{\pi}\sgn(\ell)$
so that $0<\epsilon<\frac{1}{|m|}$.
One has then
$$
 6\ell t_0^\sim-\frac{\bphi}{\pi}
=\frac{2\ell}{|m|}-\sgn(\ell)\epsilon,
$$
where $t_0^\sim=\frac{2\kappa_0+1}{12|m|}$
with the same notation as (\ref{EpsPrimeTime}).
It follows that
$$
\eps_k^{\prime[m,\ell,\bphi,\kappa_0]}
\equiv
\left\lfloor 
\frac{\ell}{|m|} (k+1) -\sgn(\ell)\epsilon
\right\rfloor
=
\left\lfloor \left|
\frac{\ell}{m}
\right| (k+1) -\epsilon
\right\rfloor
+\frac{1-\mathrm{sgn}(\ell)}{2}
\quad
(\mathrm{mod}\ 2)
$$
for $k=1,\dots,2|m|$.
Since the insides of $\lfloor\ast\rfloor$ are never integers, 
it turns out that $(m,n,\bphi)$ is a collision-free datum
(cf. Proposition \ref{CollisionFreeProp}).
To figure out the corresponding $\bb\dd\pp\qq$-word,
extend $\eps_k':=\eps_k^{\prime[m,\ell,\bphi,\kappa_0]}
\in (\Z/2\Z)$
for all $k\in \Z$ by the same above formula.
Noting that $\lfloor x\rfloor +\lfloor -x\rfloor \equiv 1 \pmod 2$ for 
$x\in \R\setminus \Z$, we find the $k$-th entry of the difference sequence
$(\Delta\eps_k'):=(\eps'_{k+1}-\eps'_k)$ to be expressed as:
\begin{equation}
\Delta\eps_k':=\eps'_{k+1}-\eps'_k
\equiv
\left\lfloor\left| 
\frac{\ell}{m}\right| (k+2) -\epsilon
\right\rfloor
-\left\lfloor \left|
\frac{\ell}{m}\right| (k+1) -\epsilon
\right\rfloor
\pmod 2
\end{equation}
for $k\in\Z$.
This is indeed the bi-infinite extension of the {\it upper} Christofflel word
for $0<\epsilon<\frac{1}{|m|}$
(cf. \cite[Theorem 2.3.1]{BS02}).
Let us compare $(\Delta\eps_k')_{k\in\Z}$ and 
${}^\infty \phi_N(\cww_{q/p}){}^\infty$; these two are known to be
equivalent as bi-infinite sequences.
Recall that $\phi_N(\cww_{q/p})$ is the word obtained from 
the Christoffel word $\cww_{q/p}$ by replacing 
$0$ (resp. $1$) by  
 $\phi_N(0)= (101)^{N-1}\cdot1$ (resp. $\phi_N(1)= (101)^{N}\cdot 1$).
We now claim 
\begin{equation}
\label{claimCWN}
(\Delta\eps_k')_{1\le k\le |m|}=\phi_N(\cww_{q/p}), 
\end{equation}
which,
by the above construction of  $\phi_N(\cww_{q/p})$, implies that 
the given $(\eps'_k)_{1\le k\le |m|}$ affords a normalized $\bb\dd\pp\qq$-word for $(N,q/p)$. 
By the same reasoning, we see that
$(\eps'_k)_{1\le k\le 2|m|}$ affords a product
of two normalized $\bb\dd\pp\qq$-words
for $(N,q/p)$ in such a way
extending
the rule of Definition \ref{def_normalized-bdpq-word}
to the concatenation $\cww_{q/p}\cww_{q/p}$.
This determines the shape of $\sW_{m,n,\bphi,\kappa_0}$
according to Definition \ref{loopOnP33}
and settles the proof of Proposition \ref{prop-normalizedBDPQ}.
\medskip
\newline
{\it Proof of (\ref{claimCWN})}:
Consider the lexicographical order $>$ in the monoid $\{0,1\}^\ast$,
with which we have $\phi_N(0)=(101)^{N-1}1<(101)^N1=\phi_N(1)$.
Let $\Cww_{\xi}$ be the upper Christoffel word of slope $\xi\in \Q_{\ge 0}$ (\ref{def:Christoffel}). 
It is known that $\overline{\cww_{q/p}}=\Cww_{p/q}$, where the bar convention
is employed for the interchange of letters $0$ and $1$.
Write $\Cww_{p/q} =x_1x_2\cdots x_{p+q}$ ($x_i\in\{0,1\}$) which is 
lexicographically maximal among its conjugates.
Observe that 
$$
\phi_N(\cww_{q/p})=\phi_N(\bar x_1)\cdots \phi_N(\bar x_{p+q})
$$
which is a word composed of $(|m|-|\ell|)$ $0$'s and $|\ell|$ $1$'s. 
By the maximal property of $\Cww_{p/q}$, we know 
$$
\phi_N(\cww_{q/p})> \phi_N(\bar x_i)\cdots \phi_N(\bar x_{p+q+i-1})
$$
for any cyclic conjugate $x_i\cdots x_{p+q+i-1}$ of $\Cww_{p/q}$
($i=1,\dots, p+q$, $i\ne 1$), where the indices of $x_\ast$ are to be
considered in $\Z/(p+q)\Z$.
Since $\phi_N(\bar x_{p+q})=\phi_N(0)=(101)^N1=
\underline{(101)^{N-1}10}\,\underline{11}$, 
we have
\begin{equation}
\label{Rotate2}
\text{Rotate}^{-2}(\phi_N(\cww_{q/p}))
=\underline{11}
\cdot \phi_N(\bar x_1)\cdots \phi_N(\bar x_{p+q-1})\cdot 
\underline{(101)^{N-1}10}
\end{equation}
where $\text{Rotate}$ is the cyclic conjugate operator removing the first letter
and adding it at the end.
The assertion (\ref{claimCWN}) is reduced to showing 
\begin{equation}
\text{Rotate}^{-2}(\phi_N(\cww_{q/p}))=\Cww_{\frac{|\ell|}{|m|-|\ell|}},
\end{equation}
in other words, to showing the lexicographical maximality of  the RHS of
(\ref{Rotate2})
among its cyclic conjugates.
If $N\ge 2$, then this is immediate to see, because `$111$' can occur only at
places connecting the components $\phi_N(\bar x_i)=\cdots 011$ 
and $\phi_N(\bar x_{i+1})=10 \cdots$
between consecutive terms of $\phi_N(\bar x_{\ast})$.
So the issued maximality reduces to the maximality of $\Cww_{p/q}$.
Suppose $N=1$. 
Then $\phi_2(\bar 1)=1$ and $\phi_2(\bar 0)=1011$.
Noting that $\Cww_{p/q}=x_1\cdots x_{p+q}$ is maximal among its conjugates,
where $x_1=1$, $x_{p+q}=0$, the letter $0$ is isolated, and the clusters of 
consecutive $1$'s (`1-clusters') are balanced in lengths, i.e, there exists an
$r\in\N$ such that the lengths of 1-clusters are $r$ or $r+1$. 
Then, the lexicographical maximalty of  $\text{Rotate}^{-2}(\phi_N(\cww_{q/p}))$ 
among its conjugates follows from the observation that 
the longer 1-clusters $1^{r+3}$ in it could occur only with initial two $1$'s
coming from the last part of $\phi_2(\bar 0)=1011$ so that the issued maximality
is reduced to that of $\Cww_{p/q}$.
\end{proof}
 
In Proposition \ref{prop-normalizedBDPQ}, set $t_0=0$ so that $\kappa_0=0$. 
We obtain a standard choice of $\bphi$
satisfying the condition 
as $\bphi=\sgn(\ell)\pi\left(
\frac{1}{2|m|}-\frac{3\ell}{2m}
\right)$
by solving the equation
$\frac{\ell}{m}\left(
\frac32-\kappa_0
\right)
+\frac{\bphi}{\pi}\sgn(\ell)
=\epsilon=\frac{1}{2|m|}$.
Thus, Remark \ref{type1type2form} 
and Corollary \ref{independencePhi}
allow us to 
introduce special $\bb\dd\pp\qq$-words 
$\sR_{m,n}$ and $\sV_{m,n}$ for $(m,n)\in\mathscr{P}$
as follows.

\begin{Definition}[Standard representative]
\label{RmnVmn}
Let $(m,n)\in\mathscr{P}=\mathscr{P}_1\cup \mathscr{P}_2$
with $\ell:=(m-n)/3$ and set
$\bphi_0=\sgn(\ell)\pi\left(
\frac{1}{2|m|}-\frac{3\ell}{2m}
\right)$.
Define 
$$
\sR_{m,n}:=\sW_{m,n,\bphi_0,0}
\in \wtilC_{m,n}
$$ 
and its first half $\sV_{m,n}$ so as to satisfy 
\begin{equation*}
\sR_{m,n}=
\begin{cases}
\sV_{m,n} \cdot\iota(\sV_{m,n}) &\text{for }(m,n)\in\mathscr{P}_1; \\
\sV_{m,n}\cdot\sV_{m,n} &\text{for }(m,n)\in\mathscr{P}_2.
\end{cases}
\end{equation*}
We call $\sR_{m,n}$ the {\it standard representative} of $(m,n)\in\mathscr{P}$. 
\end{Definition}

The following proposition provides us with a 
{\it standard geometric realization}
of $\sR_{m,n}\in \bar\Gamma^2=\pi_1(\mathbf{P}^1_{\infty 33},P)$  
as the loop $\sW_{m,n,\bphi}(t_0)$ introduced in Definition
\ref{loopOnP33}.

\begin{Proposition}[Standard geometric realization of $\sR_{m,n}$]
\label{standard-bphi-t0}
Given $(m,n)\in\mathscr{P}$, set
$$
\bphi_0:=\sgn(\ell)\pi\left(
\frac{1}{2|m|}-\frac{3\ell}{2m}
\right)
\quad{and}\quad
t_0:=\frac{1-3|\ell|+2|m|}{12m\ell}.
$$
Then, 
\begin{roster}
\item[(i)]
The curve $\psi(\Delta_{m,n,\bphi_0}(t))$ 
$(t_0\le t\le t_0+\frac13)$ on the shape sphere $\mathbf{P}^1_\psi$
starts at a point on the border between the regions
$[\rmI^-]$ and $[\rmI^+]$ and ends at a point on the border 
between $[\rmI\rmI^-]$ and $[\rmI\rmI^+]$.
\item[(ii)]
The $\bb\dd\pp\qq$-word $\sR_{m,n}$ is 
given as $\sW_{m,n,\bphi_0}(t_0)\in\bar\Gamma^2$
represented by
the loop $\lambda(t)=\psi^3(\Delta_{m,n,\bphi_0}(t))$
$(t_0^-<t<t_0^-+\frac13)$ on $\mathbf{P}^1_{\infty 33}$
together with the shorter arc $\gamma$ from $P$ to $\lambda(t_0^-)$ 
on the unit circle $|\psi^3|=1$.

\item[(iii)]
Given  $(m,n)\in\mathscr{P}$ and
$\bphi_0=\sgn(\ell)\pi\left(
\frac{1}{2|m|}-\frac{3\ell}{2m}
\right)$, the starting time 
$t_0=\frac{1-3|\ell|+2|m|}{12m\ell}$
is a unique choice to satisfy (i) and (ii).
\end{roster}
\end{Proposition} 

\begin{proof}
Consider the shape curve $\psi(\Delta_{m,n,\bphi_0}(t))$ on 
$\mathbf{P}^1_\psi$. 
For (i), let us calculate the starting and ending point of the shape curve
$\psi(\Delta_{m,n,\bphi_0}(t))$ 
$(t_0\le t\le t_0+\frac13)$.
It is immediate to see
that the expression (\ref{shapefn}) gives
$$
\psi(\Delta_{m,n,\bphi_0}(t_0))=
e^{-4\pi\bI mt_0+\frac{\pi}{3}\bI}
=e^{\bI(\frac{\pi}{3}-\frac{1-3|\ell|+2|m|}{3\ell})}
=e^{\bI(\frac{\pi}{3}-\frac{\theta}{3}\pi)}
$$
with $-1<\theta<1$, hence it lies on the border between $[\rmI^+]$ and $[\rmI^-]$.
Accordingly,
$$
\psi(\Delta_{m,n,\bphi_0}(t_0+\frac13))=
e^{-4\pi\bI m/3}
\psi(\Delta_{m,n,\bphi_0}(t_0))
=e^{-4\pi\bI /3}
e^{\bI(\frac{\pi}{3}-\frac{\theta}{3}\pi)}
=e^{\bI({-\pi}-\frac{\theta}{3}\pi)}
$$
where $m\equiv 1$ mod $3$ is used for the second equality.
Thus $\psi(\Delta_{m,n,\bphi_0}(t_0+\frac13))$ lies on the border 
between $[\rmI\rmI^+]$ and $[\rmI\rmI^-]$ and the assertion (i) is settled. 

For (ii), without loss of generality, we may assume $A\gg B$.
From the argument around (\ref{crossing-longitude}), 
we know that the point $\psi (\Delta_{m,n,\bphi_0}(t_0))$
remains in the same region of [I],[II],[III] as $\psi (\Delta_{m,n,\bphi_0}(0))$
when 
\begin{equation}
-\frac{1}{12|m|}<t_0<\frac{1}{12|m|}.
\label{conditionRegion}
\end{equation}
This is equivalent to saying
that the parameter $\kappa$ for Definition \ref{braidword-def}
is commonly shared by $t=0$ and $t=t_0$ so that 
$\sW_{m,n,\bphi}(t_0)=\sW_{m,n,\bphi}(0)=\sR_{m,n}$
(cf. Theorem \ref{braidformula-thm}).
Assuming $\bphi_0=\sgn(\ell)\pi(\frac{1}{2|m|}-\frac{3\ell}{2m})$,
let us determine $t_0$ so that the shape curve starts at
a point on the equator $|\psi|=1$, i.e., 
$|\psi(\Delta_{m,n,\bphi_0}(t_0))|=1$. 
It follows from (\ref{crossing-longitude}), this happens if and only if
$2\pi \bI(m-n)t_0-\bphi_0\in \pi\bI\Z$, which 
is equivalent to that $t_0$ has the form 
\begin{equation}
t_0=\frac{1-3|\ell|+2|m|k}{12m\ell}
\qquad (k\in\Z).
\label{conditionEquator}
\end{equation}
Since $m\ell>0$, the above two conditions 
(\ref{conditionRegion}), (\ref{conditionEquator})
hold 
if and only if 
\begin{equation}
-|\ell|<1-3|\ell|+2|m|k\le |\ell|.
\label{ConditionBoth}
\end{equation}
By Corollary \ref{EvaluationEll} (iii)
we have 
$\frac23<|\frac{\ell}{m}|\le 1$ for $(m,n)\in\mathscr{P}$, hence
$1-|\ell|<1-3|\ell|+2|m|<1$.
We thus find that $k=1$ is an only integer satisfying
(\ref{ConditionBoth}), which settles the assertion (ii).

The assertion (iii) is just a simple consequence of 
the uniqueness of $k\in \Z$ to satisfy
(\ref{conditionRegion}), (\ref{conditionEquator}),
which is already discussed in the 
above proof of (ii).
\end{proof}

\section{Dilatations of Lissajous extended classes}
\label{section_dilataions}

The $3$-braids in
the extended class $\wtilC_{m,n}$ are pseudo-Anosov 
for all $(m,n)\in \mathscr{P}$, as will be seen in
Proposition \ref{prop_pA-property}.
Noting that the dilatation $\lambda(b)$ of $b\in\wtilC_{m,n}$ 
does not depend on the choices of $b$, we are interested
in distributions of dilatations of Lissajous 3-braids.

Let us introduce special elements that suit to our purposes
to compare dilatations of braids:
Set $R:= \sA \sB \sB (= \bsigma_2)$ 
and $L:= \sA \sB (= \bsigma_1^{-1})$. 
We call $R$ and $L$ {\it letters}. 
We may think of a braid 
$\omega= \omega_1 \omega_2 \cdots \omega_k \in \mathcal{B}_3$ 
for each $\omega_i \in \{R, L\}$ 
as a word in  letters $R$ and $L$. 

Let 
$M_R:= \bmatx{1}{1}{0}{1}$ and $M_L:= \bmatx{1}{0}{1}{1}$ in $\mathrm{SL}_2(\Z)$. 
Consider the matrix $M_{\omega}$ corresponding to the word $\omega$ of the form: 
\begin{equation}
\label{equation_Momega}
M_{\omega}= M_{\omega_1} M_{\omega_2} \cdots M_{\omega_k}
\end{equation}
which is an element of the monoid  $\mathrm{SL}_2(\Z_{\ge 0})$. 
If $\omega$ contains both letters $R$ and $L$ 
(i.e., there exist $i, j$ such that $\omega_i = R$ and $\omega_j= L$), then 
$M_{\omega}$ is positive (in particular, $M_{\omega}$ is primitive) and 
the trace of $M_{\omega}$ satisfies $\mathrm{trace}(M_{\omega})>2$. 
Hence the $3$-braid $\omega$ is pseudo-Anosov 
(i.e., $\omega$ corresponds to a hyperbolic element of $\PSL_2(\Z)$), 
and we call the word $\omega$   {\em pseudo-Anosov}.  
In this case, 
the dilatation $\lambda(\omega) >1$ of  $\omega \in \mathcal{B}_3$ 
coincides with the spectral radius $\lambda(M_{\omega})$ 
which is the larger eigenvalue of $M_{\omega}$.

\begin{Notation}
\label{notation_widehat}
Set $\widehat{R}:= L$ and $\widehat{L}:= R$. 
Given a word $\omega=  \omega_1 \omega_2 \cdots \omega_k$ in $R$ and $L$, 
let $\widehat{\omega}$ be a word of the form 
$\widehat{\omega}= \widehat{\omega}_1 \widehat{\omega}_2 \cdots \widehat{\omega}_k$. 
\end{Notation}

\begin{Definition} %[$h_{(N, \frac{q}{p})}$ and $W_{N,\frac{q}{p}}$]
\label{h-and-W}
We shall define $RL$-words
$h_{(N, \frac{q}{p})}$ and $W_{(N,\frac{q}{p})}$
for {\em all} pairs $(N, \frac{q}{p}) \in \N\times \Q_{\ge 0}$ 
with $\gcd(p,q)=1$.
(We do not consider $h_{(N, \frac{1}{0})}$ and $\sW_{(N, \frac{1}{0})}$ for $(N, \frac{1}{0})$.)
Let $\cww_{\frac{q}{p}}=x_1\cdots x_{p+q}\in\{0,1\}^{p+q}$ be the lower Christoffel word
of slope $\frac{q}{p} \in  \Q_{\ge 0}$,
and let $\varphi_N: \{0,1\}^\ast \rightarrow \{N, N+1\}^\ast$ be the  morphism 
which replaces letters by the rule $0 \mapsto N$, $1 \mapsto N+1$. 
Set the image of $\cww_{q/p}$ under  $\varphi_N$
as
$\varphi_N(\cww_{\frac{q}{p}}) = (s_1, \dots, s_{p+q}) $.
Define then
\begin{equation}
\label{equation_h}
 h_{(N, \frac{q}{p})}
 :=
\begin{cases}
R^{2s_1-1} L^{2s_2-1} \cdots R^{2s_{p+q}-1}   &\mbox{if}\ p+q\ \mbox{is odd}, \\
R^{2s_1-1} L^{2s_2-1} \cdots R^{2s_{p+q-1}-1} L^{2s_{p+q}-1} &\mbox{if}\ p+q\ \mbox{is even}, 
\end{cases}
\end{equation}
and 
\begin{equation}
\label{equation_sW}
 \sW_{(N, \frac{q}{p})}
 :=
\begin{cases}
 h_{(N, \frac{q}{p})} \cdot \widehat{h}_{(N, \frac{q}{p})} &\mbox{if}\ p+q\ \mbox{is odd}, \\
h_{(N, \frac{q}{p})}  \cdot h_{(N, \frac{q}{p})} &\mbox{if}\ p+q\ \mbox{is even}. 
\end{cases}
\end{equation}
We call $h_{(N, \frac{q}{p})}$ the `first half' of $\sW_{(N, \frac{q}{p})}$. 
\end{Definition}

\begin{Proposition}
\label{prop_pA-property}
For each $(N, \frac{q}{p}) \in \N\times \Q_{\ge 0}$ with $\gcd(p,q)=1$, 
the $3$-braid  $\sW_{(N, \frac{q}{p})} $ is pseudo-Anosov. 
\end{Proposition}

\begin{proof}
This immediately follows from the fact that each
$\sW_{(N, \frac{q}{p})}$ is expressed as an $RL$-word 
containing both letters $R$ and $L$ at least once.
\end{proof}

Now, let us restrict ourselves to consider Lissajous extended classes 
$\wtilC_{m,n}$ for $(m,n) \in \mathscr{P}$. 
We show that, for $(N, \frac{q}{p})\in\mathscr{L}$
corresponding $(m,n)\in\mathscr{P}$,
$\sW_{(N, \frac{q}{p})} \in \mathcal{B}_3$ 
is a representative of $\wtilC_{m,n}$:
 
\begin{Proposition}
Let $(m,n) \in \mathscr{P}$ correspond to the
level-slope pair $(N, \frac{q}{p})\in\mathscr{L}$.
\begin{roster}
\item[(i)]
If $(N,\frac{q}{p}) \in \mathcal{L}_1$ (in particular, $p+q$ is odd), then 
\begin{align}
\label{gather_w-odd}
\sW_{(N, \frac{q}{p})} 
&= (R^{2s_1-1} L^{2s_2-1} \cdots R^{2s_{p+q}-1} ) 
(L^{2s_1-1} R^{2s_2-1} \cdots L^{2s_{p+q}-1})
\\
&=
(\dd\bb)^{s_1-1}\dd \  (\pp\qq)^{s_2-1}\pp \cdots (\dd\bb)^{s_{p+q}-1}\dd 
\cdot (\pp\qq)^{s_1-1}\pp \  (\dd\bb)^{s_2-1}\dd \cdots (\pp\qq)^{s_{p+q}-1}\pp. 
\notag
\end{align} 
If $(N,\frac{q}{p}) \in \mathcal{L}_2 = \mathcal{L} \setminus \mathcal{L}_1$ (in particular, $p+q$ is even), then
\begin{align}
\label{gather_w-even}
\sW_{(N, \frac{q}{p})} 
&= (R^{2s_1-1} L^{2s_2-1} \cdots R^{2s_{p+q-1}-1} L^{2s_{p+q}-1})^2
\\
&= 
(\dd\bb)^{s_1-1}\dd \  (\pp\qq)^{s_2-1}\pp \cdots (\pp\qq)^{s_{p+q}-1}\pp
\cdot (\dd\bb)^{s_1-1}\dd \  (\pp\qq)^{s_2-1}\pp \cdots (\pp\qq)^{s_{p+q}-1}\pp.
\notag
\end{align}
\item[(ii)]
$\sW_{(N, \frac{q}{p})} $ belongs to the extended class
$\wtilC_{m,n}$.
In particular, the 3-braids in the Lissajous extended class $\wtilC_{m,n}$ is pseudo-Anosov for each $(m,n) \in \mathscr{P}$. 
\end{roster}
\end{Proposition}

\begin{proof}
(i)
Since $\cww_{\frac{q}{p}}$ is the lower Christoffel word, we have $x_1=0$ for each $\frac{q}{p} \in  \Q_{\ge 0}$ 
(and $x_{p+q}= 1$ if $\frac{q}{p} \ne \frac{0}{1}$.) 
Hence any  normalized $\bb\dd\pp\qq$-word 
$w_1 w_2\cdots w_{p+q}$ for $(N,\frac{q}{p})$ 
starts with 
$w_1\in \{(\pp\qq)^{N-1}\pp$, $(\qq\pp)^{N-1}\qq,$
$(\bb\dd)^{N-1}\bb$, $(\dd\bb)^{N-1}\dd\}$ 
by  Definition \ref{def_normalized-bdpq-word} (i). 
Moreover, the first coordinate $s_1$ of the image 
$\varphi_N(\cww_{\frac{q}{p}}) = (s_1, \dots, s_{p+q}) $ of $\cww_{q/p}$ 
under  $\varphi_N$ satisfies $s_1= N$. 
The asserted identities follow from 
the formula 
\begin{equation}
(\dd\bb)^{r_1-1}\dd \  (\pp\qq)^{r_2-1}\pp = \bsigma_2^{2r_1-1} \sA \cdot \sA  \bsigma_1^{1-2r_2} 
= \bsigma_2^{2r_1-1}   \bsigma_1^{1-2r_2} 
= R^{2r_1-1} L^{2r_2-1}.
\end{equation}
(In particular, it turns out that 
$w_1: = (\dd\bb)^{N-1}\dd$.)
For (ii), note from the identities in (i) 
that $\sW_{(N, \frac{q}{p})} $ or $\iota(\sW_{(N, \frac{q}{p})})$
is conjugate to $\sR_{m,n}$ 
which belongs to $\wtilC_{m,n}$ 
by Proposition \ref{standard-bphi-t0} (ii).
This, in turn, implies that 
the $\iota$-invariant set $\wtilC_{m,n}$ contains
$\sW_{(N, \frac{q}{p})}$. 
Finally, any element of $\wtilC_{m,n}$ have the same absolute
value of trace as $\sW_{(N, \frac{q}{p})}$
that is known as pseudo-Anosov by 
Proposition \ref{prop_pA-property}.
\end{proof}

\begin{Remark}
Our above notation $\sW_{(N, \frac{q}{p})} $ for 
$(N,\frac{q}{p}) \in \mathcal{L}_1$ coincides with 
$\sW_{(N, \frac{q}{p})} $ introduced in \cite[p.226]{KNO}.
On the other hand,
for $(m,n)\in\mathscr{P}_1$ corresponding to
$(N, \frac{q}{p})\in\mathscr{L}_1$, the notation
$\sW_{m,n}$ of loc.~cit. means the same object as 
$\sW_{m,n,\phi,\kappa}=\sW_{m,n,\phi}(t_0)$ 
with $\phi=0$, $\kappa=0$ and $t_0=0$
of the present paper.
These $\sW_{(N, \frac{q}{p})} $ and
$\sW_{m,n}$ are different words in the same conjugacy
class of $\mathcal{B}_3$ which forms 
a single extended class (\ref{iota-invariance-1stkind}). 
As elements of 
$\bar\Gamma^2=\la\bb,\dd,\pp,\qq\ra
\cong (\Z/3\Z)\ast(\Z/3\Z)$, one can say that
$\sW_{(N, \frac{q}{p})} $ and 
$\sW_{m,n}$ are conjugate in $\bar\Gamma^2$
if $m>0$ and are non-conjugate if $m<0$.
We omit details of the last observation which follow 
from \cite[Proposition 4.11 (b)]{KNO}
and Lemma \ref{explicit-representative} (i).
\end{Remark}

Here follows our main theorem of this section.
It illustrates distribution
of dilatations of the elements $\lambda(\sW_{(N, q/p)})$ for all 
$(N,  \frac{q}{p}) \in \N\times \Q_{\ge 0}$.
Restricting to those $(N,  \frac{q}{p})$ in $\mathscr{L}
\subset \N\times \Q_{\ge 0}$
implies distribution of dilatations of Lissajous extended classes.

\begin{Theorem} 
\label{thm_dilataions}
We have the following inequalities: 
\begin{roster}
\item[(i)] 
 $\lambda(\sW_{(N, q/p)})< \lambda(\sW_{(N+1, q/p)})$ 
 for $(N,  \frac{q}{p}) \in \N\times \Q_{\ge 0}$;
 \item[(ii)] 
 $\lambda(\sW_{(N, q/p)}) < \lambda(\sW_{(N, b/a)})$  
 for $  (N,  \frac{q}{p}), (N, \frac{b}{a})  \in \N\times \Q_{\ge 0}$
 such  that 
 $\frac{b}{a}$ is a descendant of $\frac{q}{p}$ in the Stern-Brocot tree. 
\end{roster}
\end{Theorem}

\noindent
It is proved in \cite[Theorem 1.2]{KNO} that 
the statement of Theorem \ref{thm_dilataions} 
restricted to the subset $\mathcal{L}_1 \subset \mathcal{L}$ holds. 
See also Remark \ref{remark_change-of-notations}.

\begin{center}
\begin{figure}[htbp]%[htbp]
\begin{center}
\includegraphics[height=5.5cm]{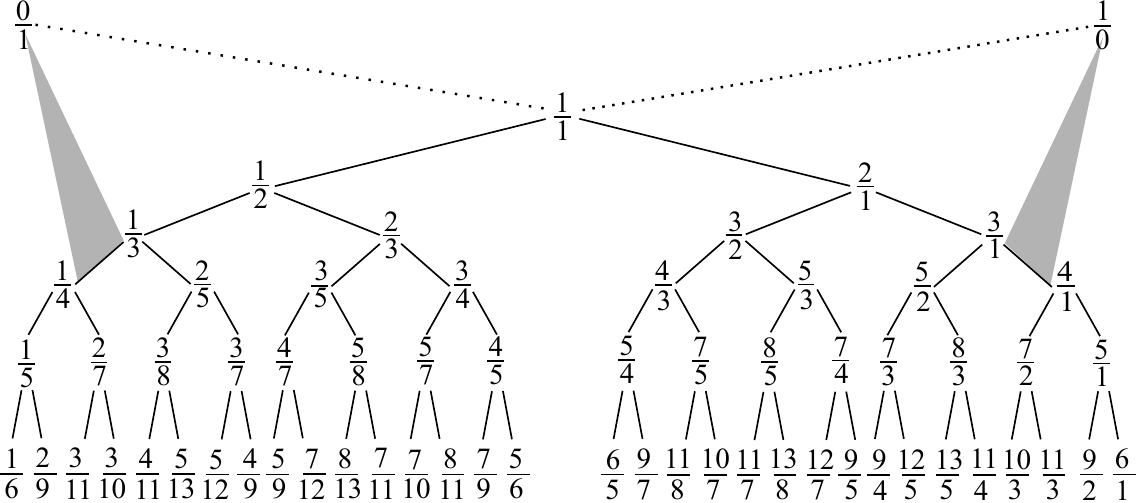}
\end{center}
\caption{
The Stern-Brocot tree. 
($\frac{4}{1}$ has the right parent $\frac{1}{0}$, 
and $\frac{1}{4}$ has the left parent $\frac{0}{1}$.)}
\label{fig_tree}
\end{figure}
\end{center}

The {\it Stern-Brocot tree} (Figure \ref{fig_tree})  is an infinite complete binary tree 
whose vertices  correspond  to positive rational numbers, 
and every positive rational number appears in the tree exactly once. 
We define the {\it median} of rational numbers $\frac{q}{p}$ and $\frac{s}{r}$ by $\frac{q+s}{p+r}$, 
and write 
$\frac{q}{p} \oplus \frac{s}{r}:= \frac{q+s}{p+r}$. 
The Stern-Brocot tree has the root $\frac{1}{1} = \frac{0}{1} \oplus \frac{1}{0}$. 
Each vertex of the  tree is of the median $\frac{q}{p} \oplus \frac{s}{r}$ 
of some rational numbers $\frac{q}{p}$ and $\frac{s}{r}$, 
where $\frac{q}{p}$  is the nearest ancestor (i.e. vertex) above and to the left in the tree, and 
$\frac{s}{r}$ is the  the nearest ancestor above and to the right in the tree. 
If there is no  ancestor above and to the left (resp. ancestor above to the right), 
we set $\frac{q}{p}= \frac{0}{1}$ (resp. $\frac{s}{r}= \frac{1}{0}$). 
We call $\frac{q}{p}$ and   $\frac{s}{r}$ 
the {\em left parent} and {\em right parent}, respectively, 
and call $\frac{q}{p} \oplus \frac{s}{r} $ 
the {\em Farey decomposition} of $\frac{q+s}{p+r}$. 
In this case, the equality $ps-qr=1$ holds. 
Then the lower Christoffel word of the median $\frac{q}{p} \oplus \frac{s}{r}$ 
is written as the concatenation of those of the left and right parents: 
$$\cww_{\frac{q}{p} \oplus \frac{s}{r}}=   \cww_{\frac{q}{p}} \cww_{\frac{s}{r}}.$$
We let  
$I(\frac{q}{p} \oplus \frac{s}{r}):= [\frac{q}{p}, \frac{s}{r}]$ 
which is the closed interval between the left and right parents $\frac{q}{p}$ and $\frac{s}{r}$. 
In the case  $\frac{1}{0}$ is the right parent, 
we understand $I(\frac{q}{1}) = I (\frac{q-1}{1} \oplus \frac{1}{0}) = [\frac{q-1}{1}, \frac{1}{0}]$ 
as a half-closed interval $[\frac{q-1}{1}, \infty)$. 
We observe that 
$I(\frac{b}{a}) \subset I(\frac{q}{p})$ if and only if 
$\frac{b}{a}$ is a descendant of $\frac{q}{p}$ in the Stern-Brocot tree.

For the proof of Theorem \ref{thm_dilataions}, 
we use some consequences of the Perron-Frobenius theorem, which we recall now. 
Let $M=(m_{i,j}) $ and $N=(n_{i,j})$ be matrices with the same size. 
We  write  $M \ge N$ (resp. $M >N$) whenever  $m_{i,j} \ge n_{i,j}$ (resp. $m_{i,j} > n_{i,j}$) for each $i,j$ entry. 
Then $M$ is {\it positive} (resp. {\it non-negative}) if $M >{\bf 0}$ (resp. $M \ge {\bf 0}$), where ${\bf 0}$ is the zero matrix.  
For a square and non-negative matrix $T$,  let $\lambda(T)$ be its spectral radius, 
i.e.,  the maximal absolute value of all eigenvalues of $T$.  
The matrix  $T$ is {\it primitive} if there exists an integer $k >0$ such that  $T^k $ is positive.

\begin{Theorem}[Perron-Frobenius, cf.~Theorem 1.1 in  \cite{Sen81}]
\label{thm_PF}
A non-negative primitive matrix $T$ satisfies the following. 
\begin{roster}
\item[(i)] 
There exists an eigenvalue $\lambda>0$ of $T$ such that 
$|\lambda'| < \lambda$ for any eigenvalue $\lambda' \ne \lambda$ of $T$. 
In particular, $\lambda$ equals the spectral radius $\lambda(T)$. 

\item[(ii)]
Suppose that 
${\bf 0} \le S \le T$ for some matrix $S$. 
If $s$ is an eigenvalue of $S$, 
then $|s| \le \lambda$. 
Moreover,  $|s|= \lambda$ implies that $S=T$. 
\end{roster}
\end{Theorem}

\begin{Lemma}
\label{lem_subword-dilatation}
Let $\omega$ and $\omega'$ be pseudo-Anosov words in $R$ and $L$. 
Suppose that 
$\omega'$ is obtained from $\omega$ by removing some letters $R$'s and $L$'s. 
Then $M_{\omega'} \le M_{\omega}$ and $M_{\omega'} \ne M_{\omega}$
In particular, the inequality 
$\lambda(\omega') < \lambda(\omega)$ holds. 
\end{Lemma}

\begin{proof}
This is a consequence of Theorem \ref{thm_PF}.
See \cite[Lemma 5.1]{KNO} for details.
\end{proof}

For example, 
a pseudo-Anosov word 
$\omega' \in \{ RL, RLL, LRL, RLRL\}$ is  obtained from $\omega= RLRRL$ by removing letters $R$'s and $L$'s. 
Hence the dilatation of $\omega'$ is smaller than that of $\omega$. 

To state the next lemma, we introduce the following

\begin{Example}
\label{ex_LRLL}
If $\omega= LRLL$, 
then $\widehat{\omega}= RLRR$. 
See Notation \ref{notation_widehat}. 
In this case, 
$M_{\omega} = M_L M_R M_L M_L = \bmatx{3}{1}{5}{2}$ 
and 
$M_{\widehat{\omega}} = M_R M_L M_R M_R =  \bmatx{2}{5}{1}{3}$. 
\end{Example}

\begin{Lemma}
\label{lem_matrix}
Let $\omega$, $\omega'$ and $\omega''$  be non-empty words in $R$ and $L$. 
Suppose that   $\omega'$ and $\omega''$ are pseudo-Anosov words. 
Then we have 
$$M_{\omega}  \le M_{\omega'} M_{\widehat{\omega}} M_{\omega''} 
\hspace{2mm}  \mbox{and}\hspace{2mm} M_{\omega} \ne M_{\omega'} M_{\widehat{\omega}} M_{\omega''} .$$
\end{Lemma}

\begin{proof}
A calculation shows that 
 $M_R M_L= 
  \bmatx{2}{1}{1}{1} \ge \bmatx{1}{1}{1}{1}$ and 
 $M_L M_R= \bmatx{1}{1}{1}{2} \ge \bmatx{1}{1}{1}{1}$. 
Moreover, any pseudo-Anosov word contains either  $RL$ or $LR$ as a subword. 
These imply that  $M_{\omega'} \ge \bmatx{1}{1}{1}{1}$ and $M_{\omega''} \ge \bmatx{1}{1}{1}{1}$. 
Let us set $M_{\omega} = \bmatx{a}{b}{c}{d}$. 
Then, observe that 
$M_{\widehat{\omega}}$ is of the form $ \bmatx{d}{c}{b}{a} $. 
(c.f. Example \ref{ex_LRLL}.)
Putting them together, we have 
$$M_{\omega'} M_{\widehat{\omega}} M_{\omega''} \ge  \bmatx{1}{1}{1}{1} \bmatx{d}{c}{b}{a}  \bmatx{1}{1}{1}{1} 
= (a+b+c+d) \bmatx{1}{1}{1}{1} \ge  \bmatx{a}{b}{c}{d} = M_{\omega}.$$
Since $M_{\omega}$ is an element of $\mathrm{SL}_2(\Z_{\ge 0})$,  
 some entry of 
$(a+b+c+d) \bmatx{1}{1}{1}{1}$ is strictly larger than the corresponding entry of $M_{\omega} = \bmatx{a}{b}{c}{d}$. 
Thus we conclude that $M_{\omega} \ne M_{\omega'} M_{\widehat{\omega}} M_{\omega''}  $. 
\end{proof}

We give two examples related to the inequality (ii) in Theorem \ref{thm_dilataions}. 

\begin{Example}[A rational number with the right parent $\frac{1}{0}$]
\label{ex_right-parent}
We take two pairs $(1, \frac{4}{1}) \in \mathcal{L}_1$ and $(1, \frac{3}{1}) \in \mathcal{L}_2$. 
Then $\frac{4}{1} (= \frac{3}{1} \oplus \frac{1}{0})$ has the left and right parents 
$\frac{3}{1}$ and $\frac{1}{0}$, respectively (Figure \ref{fig_tree}). 
Since $\cww_{\frac{4}{1}}= \cww_{\frac{3}{1}}  \cww_{\frac{1}{0}}= 0111 \cdot1$, 
we have 
\begin{eqnarray*}
\sW_{(1, \frac{4}{1})} &=& 
h_{(1, \frac{4}{1})} \widehat{h}_{(1, \frac{4}{1})} 
=(RL^3R^3L^3R^3) (LR^3L^3R^3L^3) = (RL^3R^3L^3) (R^3LR^2) (RL^3R^3L^3), 
\\
\sW_{(1, \frac{3}{1})} &=& 
(h_{(1, \frac{3}{1})})^2
=(RL^3R^3L^3)^2 = (RL^3R^3L^3)(RL^3R^3L^3). 
\end{eqnarray*}
Removing the central subword $R^3LR^2$ from $\sW_{(1, \frac{4}{1})}$, 
we obtain $(RL^3R^3L^3)(RL^3R^3L^3)= \sW_{(1, \frac{3}{1})} $. 
Then $\lambda(\sW_{(1, \frac{3}{1})}) < \lambda(\sW_{(1, \frac{4}{1})})$ holds 
by Lemma \ref{lem_subword-dilatation}. 
Indeed, one has numerical evaluations:
\begin{align*}
\lambda(\sW_{(1, \frac{3}{1})})
&=\frac12(2807 +53\sqrt{2805})=2806.999 \cdots,\\
\lambda(\sW_{(1, \frac{4}{1})})
&=\frac12(30627 + 175\sqrt{30629})=30626.999\cdots. 
\end{align*}
\end{Example}

\begin{Example}[A rational number with the left parent $\frac{0}{1}$]
\label{ex_left-parent}
We take two pairs  $(1, \frac{1}{4}) \in \mathcal{L}_1$ and $(1, \frac{1}{3}) \in \mathcal{L}_2$. 
Then $\frac{1}{4} (= \frac{0}{1} \oplus \frac{1}{3})$ has the left and right parents 
$\frac{0}{1}$ and $\frac{1}{3}$, respectively (Figure \ref{fig_tree}). 
We now demonstrate 
$\lambda(\sW_{(1, \frac{q}{p})}) < \lambda(\sW_{(1, \frac{1}{4})})$ 
for $\frac{q}{p} \in \{\frac{0}{1}, \frac{1}{3}\}$. 
Since $\cww_{\frac{1}{4}}= \cww_{\frac{0}{1}}  \cww_{\frac{1}{3}}= 0 \cdot 0001 $, 
we have 
\begin{eqnarray*}
\sW_{(1, \frac{1}{4})} &=&  
h_{(1, \frac{1}{4})} \widehat{h}_{(1, \frac{1}{4})} 
=(RLRLR^3)  (LRLRL^3) = (RLR)(LR^3 L)(RLRL^3), 
\\
\sW_{(1, \frac{1}{3})} &=& 
(h_{(1, \frac{1}{3})})^2
=(RLRL^3)^2 = (RLR)(L^3) (RLRL^3),\   \mbox{and} 
\\
\sW_{(1, \frac{0}{1})}&=& 
h_{(1, \frac{0}{1})} \widehat{h}_{(1, \frac{0}{1})} 
= R L.
\end{eqnarray*}
Since  the word $ RL= \sW_{(1, \frac{0}{1})}$  is obtained from $\sW_{(1, \frac{1}{4})}$ by removing some letters $R$'s and $L$'s, 
it holds 
$\lambda(\sW_{(1, \frac{0}{1})}) < \lambda(\sW_{(1, \frac{1}{4})})$ by Lemma \ref{lem_subword-dilatation}. 

To see $\lambda(\sW_{(1, \frac{1}{3})}) < \lambda(\sW_{(1, \frac{1}{4})}) $, 
we notice that $\sW_{(1, \frac{1}{4})}$ and $\sW_{(1, \frac{1}{3})}$ have the common subwords 
starting with $RLR$ and ending with $RLRL^3$. 
See the above expressions of $\sW_{(1, \frac{1}{4})}$ and $\sW_{(1, \frac{1}{3})}$. 
We focus on the central subwords 
$LR^3L$ of $\sW_{(1, \frac{1}{4})}$ and $L^3$ of $\sW_{(1, \frac{1}{3})}$. 
The matrices corresponding to the subwords $LR^3L$ and $L^3$ satisfy 
$$M_{L^3} =(M_L)^3=   
\bmatx{1}{0}{3}{1}  \le M_{LR^3L} =M_L (M_R)^3 M_L=   \bmatx{4}{3}{5}{4}.$$
We write $M_{(N, \frac{q}{p})}:= M_{\sW_{N, q/p}}$ which is the matrix corresponding to $\sW_{N, \frac{q}{p}}$. 
See (\ref{equation_Momega}). 
Multiplying the both sides by $M_{RLR} $ from the left and by $M_{RLRL^3}$ from the right, 
one sees that 
$$M_{(1, \frac{1}{3})} (= M_{RLR} M_{L^3} M_{RLRL^3}) 
\le M_{(1, \frac{1}{4})} (= M_{RLR} M_{LR^3L} M_{RLRL^3})$$ 
and  $M_{(1, \frac{1}{3})} \ne M_{(1, \frac{1}{4})}$. 
By Theorem \ref{thm_PF}(ii),  we obtain  $\lambda(\sW_{(1, \frac{1}{3})}) < \lambda(\sW_{(1, \frac{1}{4})})$. 
Indeed, one has numerical evaluations:
\begin{align*}
\lambda(\sW_{(1, \frac{0}{1})})
&=\frac12(3 + \sqrt{5})=2.618\cdots,
\\
\lambda(\sW_{(1, \frac{1}{3})})
&=\frac12(167 + 13\sqrt{165})=166.994 \cdots,\\
\lambda(\sW_{(1, \frac{1}{4})})
&=\frac12(443 +21\sqrt{445})=442.997 \cdots. 
\end{align*}
\end{Example}

\begin{proof}[Proof of Theorem \ref{thm_dilataions}]
To prove (i),  we set $\varphi_N(\cww_{\frac{q}{p}}) = (s_1, \dots, s_{p+q})$ for each $(N,  \frac{q}{p}) \in \mathcal{L}$. 
Then $\varphi_{N+1}(\cww_{q/p})$ is written as $(s_1+1, \dots, s_{p+q}+1) $. 
Using (\ref{gather_w-odd}) and (\ref{gather_w-even}), 
we compare the expression of $\sW_ {(N, \frac{q}{p})}$ 
with that of $\sW_{(N+1, \frac{q}{p})}$. 
Then we notice that 
$\sW_{(N, \frac{q}{p})}$ is obtained from $\sW_{(N+1, \frac{q}{p})}$ by removing letters  $R$'s and $L$'s. 
By Lemma \ref{lem_subword-dilatation}, we conclude that 
$\lambda(\sW_{(N, \frac{q}{p})})< \lambda(\sW_{(N+1, \frac{q}{p})})$. 

We turn to the proof of  (ii). 
Take any rational number $\frac{b}{a}>0 $ with $\gcd(a,b)=1$. 
Let $\frac{b}{a}=\frac{q}{p} \oplus \frac{s}{r}$ be the Farey decomposition. 
For the proof of (ii), it suffices to prove the following (\ref{gather_left-parent}) and (\ref{gather_right-parent}). 
\begin{gather}
\label{gather_left-parent}
\hspace{-2cm}
\lambda(\sW_{(N, \frac{q}{p})}) < \lambda(\sW_{(N, \frac{b}{a})}), 
\\
\label{gather_right-parent}
\lambda(\sW_{(N, \frac{s}{r})}) < \lambda(\sW_{(N, \frac{b}{a})}) 
\hspace{2mm} \mbox{where} \ \tfrac{s}{r} \ne \tfrac{1}{0}.
\end{gather}
(Recall that we do not consider $\sW_{(N, \frac{1}{0})}$ for $(N, \frac{1}{0})$. 
See Definition \ref{h-and-W}.)
Then the two cases occur. 
\begin{itemize}
\item 
$\{\frac{q}{p}, \frac{s}{r}\} \cap \{\frac{0}{1}, \frac{1}{0}\} \ne \emptyset$. (i.e.,  $\frac{q}{p} = \frac{0}{1}$ or $\frac{s}{r}= \frac{1}{0}$.)  

\item 
$\{\frac{q}{p}, \frac{s}{r}\} \cap \{\frac{0}{1}, \frac{1}{0}\} = \emptyset$. 
\end{itemize}
In the former case, we can prove  inequalities  (\ref{gather_left-parent}) and (\ref{gather_right-parent}) 
in the same manner as in Examples \ref{ex_right-parent} and \ref{ex_left-parent}, 
and we leave the proofs of  (\ref{gather_left-parent}) and (\ref{gather_right-parent}) to the readers. 

We assume that the latter case occurs, that is, 
$\{\frac{q}{p}, \frac{s}{r}\} \cap \{\frac{0}{1}, \frac{1}{0}\} = \emptyset$. 
We divide the proofs of  (\ref{gather_left-parent}) and (\ref{gather_right-parent}) 
into the two cases. 

\begin{enumerate}
\item[Case 1.] 
$a+b$ is odd. 

\item[Case 2.] 
$a+b$ is even. 
\end{enumerate}

We first consider Case 1. 
Then $p+q$ and $r+s$ have the different parity, since $a+b= (p+q)+(r+s)$ is odd. 
We may suppose that 
$p+q$ is odd and $r+s$ is even. 
(The proofs of  (\ref{gather_left-parent}) and (\ref{gather_right-parent}) 
in the other case (i.e., $p+q$ is even and $r+s$ is odd) is similar.)

We first prove  (\ref{gather_right-parent}). 
Noting the parties of $p+q$ (odd) and $r+s$ (even), we have 
\begin{eqnarray*}
\sW_{(N, \frac{q}{p})} &=& h_{(N, \frac{q}{p})}  \widehat{h}_{(N, \frac{q}{p})}, 
\\
\sW_{(N, \frac{s}{r})} &=&   h_{(N, \frac{s}{r})} h_{(N, \frac{s}{r})}. 
\end{eqnarray*}
The Farey decomposition 
$\frac{b}{a}=\frac{q}{p} \oplus \frac{s}{r}$ tells us that 
$\cww_{\frac{b}{a}} = \cww_{\frac{q}{p}} \cww_{\frac{s}{r}}$. 
Hence $\sW_{(N, \frac{b}{a})}$ is of the form 
\begin{equation}
\label{equation_WNba}
\sW_{(N, \frac{b}{a})} = h_{(N, \frac{b}{a})} \cdot  \widehat{h}_{(N, \frac{b}{a})} = 
 h_{(N, \frac{q}{p})}  \widehat{h}_{(N, \frac{s}{r})}  \cdot \widehat{h}_{(N, \frac{q}{p})} h_{(N, \frac{s}{r})}.
 \end{equation}
We set $\omega'= h_{(N, \frac{q}{p})}$, $\omega''= \widehat{h}_{(N, \frac{q}{p})}$ and 
$\omega= h_{(N, \frac{s}{r})}$. 
Then $\sW_{(N, \frac{s}{r})} = \omega \omega$ and 
$\sW_{(N, \frac{b}{a})} = \omega' \widehat{\omega} \omega'' \omega$. 
By the assumption $\{\frac{q}{p}, \frac{s}{r}\} \cap \{\frac{0}{1}, \frac{1}{0}\} = \emptyset$, 
clearly we have  $\frac{q}{p} \ne \frac{0}{1}$. 
Hence the lower Christoffel word $\cww_{\frac{q}{p}} = x_1 \cdots x_{p+q} \in \{0,1\}^{p+q}$ 
starts with $x_1=0$ and ends with $x_{p+q}=1$. 
This implies that 
the word $\omega'= h_{(N, \frac{q}{p})}$ contain both letters $R$ and $L$ (see (\ref{equation_h})). 
Hence, $\omega'$ and $\omega''(= \widehat{\omega'})$ are pseudo-Anosov words. 
Applying Lemma \ref{lem_matrix} for the above words $\omega$, $\omega'$ and $\omega''$, 
one obtains 
$$M_{\omega}  \le M_{\omega'  \widehat{\omega} \omega'' } (=M_{\omega'} M_{\widehat{\omega}} M_{\omega''}).$$
Multiplying the both sides by the matrix $M_{\omega}$ from the right, we have 
$$M_{(N, \frac{s}{r})} = M_{\omega}  M_{\omega}  \le 
M_{(N, \frac{b}{a})} = (M_{\omega'} M_{\widehat{\omega}} M_{\omega''}) M_{\omega} \hspace{2mm} \mbox{with}\hspace{2mm}
M_{(N, \frac{s}{r})} \ne M_{(N, \frac{b}{a})}. $$
This together with Theorem \ref{thm_PF} (ii) implies the desired inequality (\ref{gather_right-parent}). 

We turn to the proof of  (\ref{gather_left-parent}). 
By (\ref{equation_WNba}), we notice that 
$\sW_{(N, \frac{q}{p})} = h_{(N, \frac{q}{p})}  \widehat{h}_{(N, \frac{q}{p})}$ is obtained from 
$\sW_{(N, \frac{a}{b})}$ by removing letters $R$'s or $L$'s, that is, 
removing $ \widehat{h}_{(N, \frac{s}{r})}$ and $h_{(N, \frac{s}{r})}$. 
Hence, we obtain the inequality (\ref{gather_left-parent}) by Lemma \ref{lem_subword-dilatation}, 
and the proof of the statement (ii)  in Case 1 is done,

We next consider Case 2, i.e., $a+b=  (p+q)+(r+s)$ is even. 
The construction of the Stern-Brocot tree tells us that 
both $p+q$ and $r+s$ should be  odd. 
(It cannot happen  both $p+q$ and $r+s$ are even.)
Hence we have 
\begin{eqnarray*}
\sW_{(N, \frac{q}{p})} &=& h_{(N, \frac{q}{p})} \widehat{h}_{(N, \frac{q}{p})}, 
\\
 \sW_{(N, \frac{s}{r})} &=& h_{(N, \frac{s}{r})} \widehat{h}_{(N, \frac{s}{r})}, \ \mbox{and}
\\
 \sW_{(N, \frac{b}{a})} &=& (h_{(N, \frac{b}{a})})^2 
 =
 (h_{(N, \frac{q}{p})} \widehat{h}_{(N, \frac{s}{r})})^2= 
 h_{(N, \frac{q}{p})} \widehat{h}_{(N, \frac{s}{r})} h_{(N, \frac{q}{p})} \widehat{h}_{(N, \frac{s}{r})}. 
\end{eqnarray*}
Then, by using Lemma \ref{lem_matrix}, 
one can prove  inequalities (\ref{gather_left-parent}) and (\ref{gather_right-parent}) in the same manner as in Case 1. 
This completes the proof of (ii). 
\end{proof}

\section{Examples}

In this section, we shall provide several examples of Lissajous 3-braids with small levels and slopes.
Given a pair of level and slope $(N,\xi)\in\mathcal{L}$, there corresponds
a Lissajous type $(m,n)\in\mathscr{P}$ (Proposition \ref{bijectionPL}).
For such a pair $(m,n)$, take a standard choice of phase difference $\bphi_0$ and of starting time $t_0$ according as 
Definition \ref{RmnVmn} and
Proposition \ref{standard-bphi-t0}.
Note that, by construction, $t_0$ is chosen so that 
$\kappa_0=\lceil (12|m|t_0-1)/2 \rceil=\lceil -1/2 \rceil=0$ holds
in the notations of Proposition \ref{prop-normalizedBDPQ}.
Then, the standard representative
$\sR_{m,n}=\sW_{m,n,\bphi,0}=\sW_{m,n,\bphi,t_0}=\sW_{m,n,\bphi}(t_0)$ 
with $\bphi=\bphi_0=
\sgn(\ell)\pi\left(\frac{1}{2|m|}-\frac{3\ell}{2m}\right)
$
can be computed 
from the sequence 
$$
\boldsymbol{\epsilon}'=(\eps_1',\dots, \eps_{2|m|}')\in\{0,1\}^{2|m|}
$$ 
of Definition \ref{braidword-def},
which yields a $\bb\dd\pp\qq$-word by the translation rule
as illustrated in Remark \ref{rem-table1}.
Since $\kappa=0$, the entries of $\boldsymbol{\epsilon}'$ 
are given by
\begin{equation*}
\eps_k^{\prime}
\equiv
\left\lfloor 
\frac{\ell}{|m|} k -\frac{\ell}{2|m|}-
\sgn(\ell)\left(\frac{1}{2|m|}-\frac{3\ell}{2m}\right)
\right\rfloor \pmod 2
\qquad (k=1,\dots,2|m|).
\end{equation*}
See also Notation \ref{epsilondash}.
Before going to examples, we show a simple lemma that determines 
the normalized $\bb\dd\pp\qq$-word
$\sV_{m,n}$ (Definition \ref{RmnVmn})
as one of the four possible forms of Definition 
\ref{def_normalized-bdpq-word}.

\begin{Lemma}
\label{explicit-representative}
Let $(m,n)\in \mathscr{P}$ and $(N,\xi)\in \mathscr{L}$
the associated pair of level and slope. 
Then we have:
\begin{roster}
\item[(i)] 
The normalized $\bb\dd\pp\qq$-word
$\sV_{m,n}$ is the one starting from the letter
$\pp$ if $m>0$ and is another one starting from the letter $\qq$ if $m<0$.

\item[(ii)] 
The representative $\sW_{(N,\xi)}$ and its
first half $h_{(N,\xi)}$ introduced in 
(\ref{gather_w-odd})-(\ref{equation_h})
can be written as
\begin{equation*}
\sW_{(N,\xi)}=
\begin{cases}
\iota(\sR_{m,n}) & (m>0); \\
\sA\iota(\sR_{m,n})\sA & (m<0),
\end{cases}
\quad
h_{(N,\xi)}=
\begin{cases}
\iota(\sV_{m,n}) & (m>0); \\
\sA\iota(\sV_{m,n})\sA & (m<0).
\end{cases}
\end{equation*}

\item[(iii)]
For $(m,n)\in\mathscr{P}_2$ and its associate 
$(N,\xi)\in \mathscr{L}_2$, the element
$\sR_{m,n}\in \wtilC_{m,n}$ and its mirror
$\iota(\sR_{m,n}) \in \wtilC_{m,n}$
are non-conjugate to each other in
$\mathcal{B}_3$.
\end{roster}
\end{Lemma}

\begin{proof}
(i) is a consequence of Definition \ref{RmnVmn} 
after
recalling the translation of the sequence
$\boldsymbol{\epsilon}'$ into $\sR_{m,n}$ by  
Remark \ref{rem-table1}.
In fact, the first letter is determined by 
$\eps_1'=\left\lfloor \frac{4\ell-\mathrm{sgn}(\ell)}{2|m|}\right\rfloor$ 
mod $2$.
Noting that $m\ell>0$, by Corollary \ref{EvaluationEll}, we evaluate 
$$
\eps_1'\equiv
\left\lfloor \frac{4\ell-\mathrm{sgn}(\ell)}{2|m|}\right\rfloor
=\left\lfloor \mathrm{sgn}(\ell)
\left(\left|\frac{2\ell}{m}\right|-\frac{1}{2|m|}
\right)
\right\rfloor=
\begin{cases}
1 &(m>0);\\
-2 &(m<0).
\end{cases}
$$
mod $2$, 
hence $\eps_1'=1,0$ according to whether
$m>0$ or $<0$.
The subsequent terms $\eps_k'$ ($k=2,3,\dots$) can easily
seen from the combinatorial formula (\ref{claimCWN}) for the 
difference sequence $\Delta\eps_k'$.
It turns out that no cancellation occurs at the first translation
$0\mapsto \qq$, $1\mapsto \pp$ which concludes the 
assertion.

(ii) follows immediately after comparing (i) with Table \ref{table1},
in particular with the facts 
that the mirror involution $\iota$ switches
$\bb\leftrightarrow\qq$ and $\dd\leftrightarrow\pp$
and that $\sA$-conjugation switches $\pp\leftrightarrow \qq$
and $\bb\leftrightarrow \dd$ 
(cf.~also proof of Lemma \ref{normalized-companion}).

(iii) Let $(N,\frac{q}{p})\in\mathscr{L}_2$ be the pair of level and slope 
corresponding to $(m,n)\in\mathscr{P}_2$. Note then that 
$p+q$ is even.
Let $\cww_{\frac{q}{p}}=x_1x_2\cdots x_{p+q}$ 
be the lower Christoffel word of slope $\frac{q}{p}$
with $x_i\in\{0,1\}$
$(i=1,\dots,p+q)$, and set $s_i:=N+x_i$ $(i=1,\dots,p+q)$.
Write $\sim$ for the conjugation in $\mathcal{B}_3$.
Then, the above 
(i), (ii) imply 
\begin{align*}
\sR_{m,n}=\sV_{m,n}^2
&\sim
\Bigl(
(\pp\qq)^{s_1-1}\pp\cdot
(\dd\bb)^{s_2-1}\dd
\cdots
(\pp\qq)^{s_{p+q-1}-1}\pp\cdot
(\dd\bb)^{s_{p+q}-1}\qq
\Bigr)^2,
\\
\iota(\sR_{m,n})
&\sim
\Bigl(
(\dd\bb)^{s_1-1}\dd\cdot
(\pp\qq)^{s_2-1}\pp\cdot
\cdots
(\dd\bb)^{s_{p+q-1}-1}\dd\cdot
(\pp\qq)^{s_{p+q}-1}\pp
\Bigr)^2.
\end{align*}
Noting that $\mathcal{B}_3$ is the free product
$\la \sA \ra \ast \la \sB \ra
\cong(\Z/2\Z)\ast(\Z/3\Z)$, 
by \cite[Theorem 4.2]{MKS}, let us observe
$\sR_{m,n}$ and $\iota(\sR_{m,n})$ as  
cyclically reduced expressions by $\sA$ and $\sB$.
In fact, since 
\begin{equation}
(\pp\qq)^{r-1}\pp=\sA\sigma_1^{1-2r}
=\sA R^{2r-1}=\sA(\sA\sB)^{2r-1},
\quad
(\dd\bb)^{r-1}\dd=\sigma_2^{2r-1}\sA
=L^{2r-1}\sA=(\sA\sB\sB)^{2r-1}\sA
\end{equation}
(cf.~\cite[Table 2]{KNO}), 
we obtain
\begin{align*}
\sR_{m,n}
&\sim
\Bigl(
(\sA\sB)^{2s_1-1}
\cdot(\sA\sB\sB)^{2s_2-1}
\cdot(\sA\sB)^{2s_3-1}
\cdots
(\sA\sB)^{2s_{p+q-1}-1}
\cdot(\sA\sB\sB)^{2s_{p+q}-1}
\Bigr)^2,
\\
\iota(\sR_{m,n})
&\sim
\Bigl(
(\sA\sB\sB)^{2s_1-1}\cdot
(\sA\sB)^{2s_2-1}\cdot(\sA\sB\sB)^{2s_3-1}
\cdots
(\sA\sB\sB)^{2s_{p+q-1}-1}(\sA\sB)^{2s_{p+q}-1}
\Bigr)^2.
\end{align*}
If $\xi\ne 1$, then simply because $p\ne q$, we find that
the above two right hand sides have different numbers of 
$\sA\sB$ and $\sA\sB\sB$.
This implies that $\sR_{m,n}$ and $\iota(\sR_{m,n})$
are not equivalent as cyclic words of 
$\sA\sB$ and $\sA\sB\sB$,
hence also not as those of $\sA$ and $\sB$.
On the other hand, if $\xi=1$, then $p=q=1$ 
and $\cww_{\frac11}=01$ so that
$s_1=N$, $s_2=N+1$.
Hence, again, 
$\sR_{m,n}$ and $\iota(\sR_{m,n})$ cannot
be cyclically equivalent, for they have
different numbers of $\sA\sB$ and $\sA\sB\sB$.
\end{proof}

Now we shall illustrate several examples of 
$\sR_{m,n}$ and related 3-braids introduced in our
above discussions.
Let us begin by the first kind: 

\begin{Example}[the first kind, level 1, slope $0$]  
The standard representative (Definition \ref{RmnVmn})
is given by the set of parameters 
$[m,n,\ell,\bphi,t_0]= [1,-2, 1, -\pi,0]$.
We have $\eps_k'=\lfloor -\frac{9}{11}k-\frac{17}{22}\rfloor$ so that
the sequence $\boldsymbol{\epsilon}'$ of length $2|m|=22$ is
given by $\boldsymbol{\epsilon}'=
[1, 0].
$
Consequently, it follows that
\begin{align*}
\sR_{1,-2}&= \sW_{1,-2, -\pi,0}=
\pp\text{-}{\dd}
= \bmatx{2}{-1}{-1}{1} \\
\sV_{1,-2}&=\pp
=\bmatx{1}{1}{-1}{0}
\end{align*}
The double-palindromic representative
$\sW_{1,-2}=\sH_{1,-2}\sH_{-2,1}$
(for the first kind) introduced in \cite{KNO} is
given with $\bphi=0$, $t_0=0$:
\begin{align*}
\sW_{1,-2}&=\sW_{1.-2,0,0}=\dd
\text{-} \pp
=\bmatx{2}{1}{1}{1}
\\
\sH_{1,-2}&=\dd
=\bmatx{1}{-1}{1}{0}
\end{align*}
It turns out that $\sW_{(1,0)}=R\cdot L=\dd\text{-}\pp=\sW_{1,-2}$
and that $\lambda(\sW_{(1,0)})=\frac{3+\sqrt{5}}{2}=2.618\cdots$.

\begin{figure}[h]%[htbp]
\begin{center}
\begin{tabular}{cc}
\includegraphics[width=0.3\textwidth]{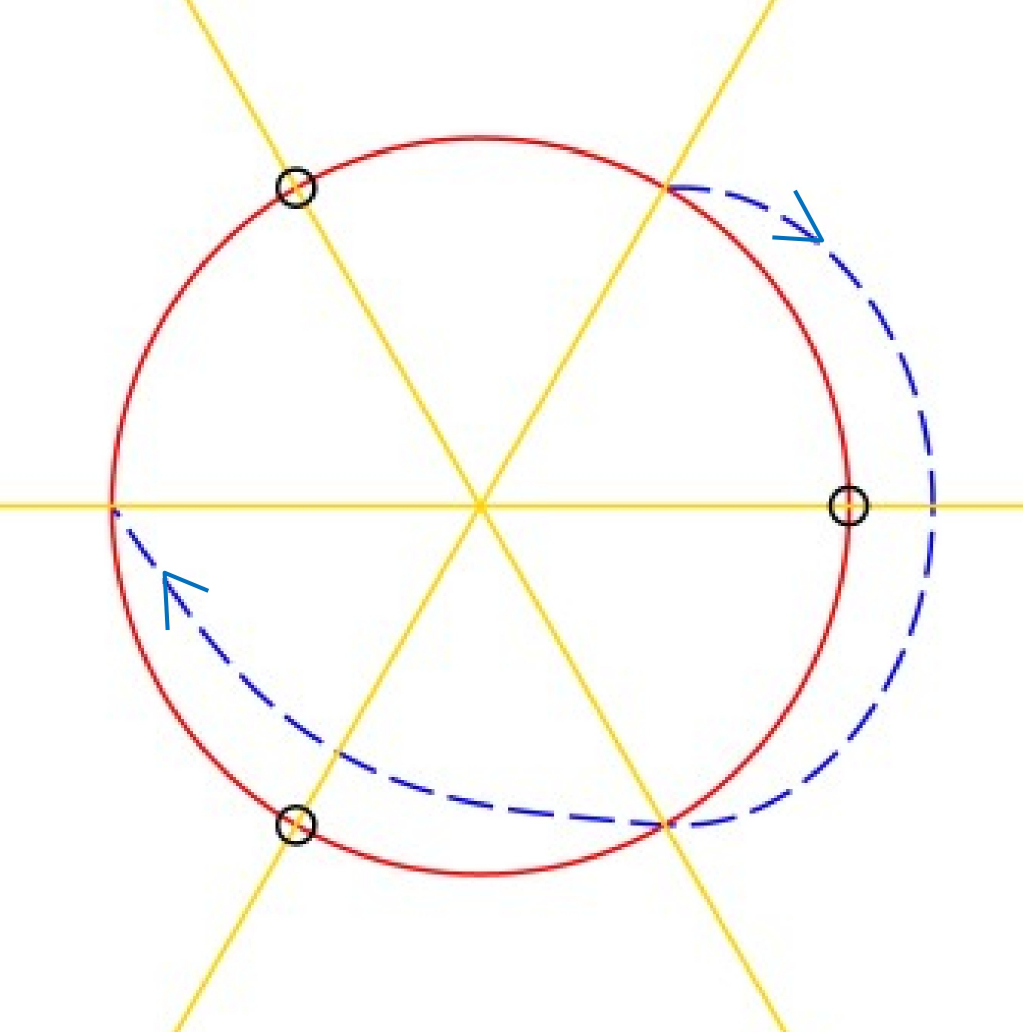}\quad
\includegraphics[width=0.3\textwidth]{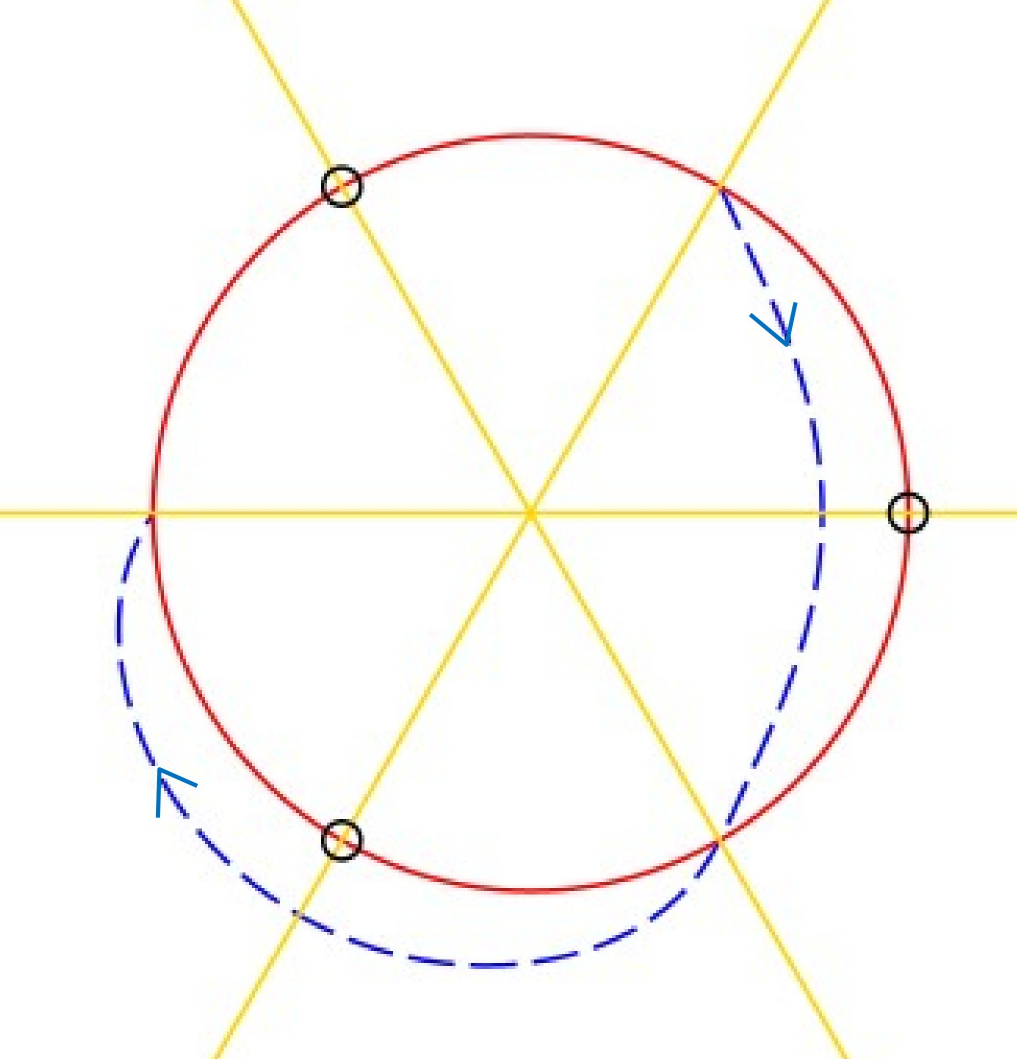}
\end{tabular}
\end{center}
\caption{Shape curves 
$\psi(\Delta_{1,-2,-\pi}(t))$ (left)
and $\psi(\Delta_{1,-2,0}(t)))$ (right)
on $\mathbf{P}^1_\psi$ for
$0\le t\le \frac13$.
}
\label{shape33}
\end{figure}

\end{Example}

\begin{Example}[the first kind, level 1, slope $\frac23$]  
In this case, the standard representative is given by the set of 
parameters
$[m,n,\ell,\bphi,t_0]= [-11, 16, -9, \frac{13\pi}{11},-\frac{1}{297}]$.
We have $\eps_k'=\lfloor -\frac{9}{11}k-\frac{17}{22}\rfloor$ so that
the sequence $\boldsymbol{\epsilon}'$ of length $2|m|=22$ is
given by
$$
\boldsymbol{\epsilon}'=                        
 [0, 1, 0, 1, 1, 0, 1, 0, 1, 1, 0, 1, 0, 1, 0, 0, 1, 0, 1, 0, 0, 1].
$$
Consequently, it follows that
\begin{align*}
\sR_{-11,16}&= \sW_{-11,16,-\frac{13}{11}\pi, -\frac{1}{297}}=
{\qq}{\bb}{\qq}{\pp}{\qq}{\bb}{\qq}{\pp}{\qq}\text{-}{\bb}{\qq}{\bb}{\dd}{\bb}{\qq}{\bb}{\dd}{\bb}
= \bmatx{196}{741}{351}{1327} \\
\sV_{-11,16}&=
{\qq}{\bb}{\qq}{\pp}{\qq}{\bb}{\qq}{\pp}{\qq}
=\bmatx{5}{-19}{9}{-34}
\end{align*}
This is of the first kind and has
the double-palindromic representative
$\sW_{m,n}=\sH_{m,n}\sH_{n,m}$ with $\bphi=0$, $t_0=0$.
It follows from the formula in \cite{KNO} that
\begin{align*}
\sW_{-11,16}&=\sW_{-11,16,0,0}=
{\bb}{\qq}{\pp}{\qq}{\bb}{\qq}{\pp}{\qq}{\bb}\text{-}{\qq}{\bb}{\dd}{\bb}{\qq}{\bb}{\dd}{\bb}{\qq}=\bmatx{586}{-741}{-741}{937}
\\
\sH_{-11,16}&={\bb}{\qq}{\pp}{\qq}{\bb}{\qq}{\pp}{\qq}{\bb}
=\bmatx{5}{19}{-19}{-24}
\end{align*}
Observe that $\sV_{-11,16}$ is not conjugate to $\sH_{-11,16}$ 
for their corresponding matrices have different traces, whereas
$\sR_{-11,16}$ and $\sW_{-11,16}$ are conjugate to each other
as they are represented by cyclically equivalent words. 
In this case, we have
$\sW_{(1,\frac23)}={\dd}{\pp}{\dd}{\bb}{\dd}{\pp}{\dd}{\bb}{\dd}\text{-}
{\pp}{\dd}{\pp}{\qq}{\pp}{\dd}{\pp}{\qq}{\pp}=RLRRRLRRR\cdot LRLLLRLLL=
\bmatx{1327}{351}{741}{196}$.
\end{Example}

\begin{Example}[the second kind, slope $1$, level $1,2,3$]

In the case of level 1, the standard parameters are given by
$[m,n,\ell,\bphi,t_0]= [-5, 7, -4, \frac{11\pi}{10},-\frac{1}{240}]$ 
which gives
$\eps_k'=\lfloor -\frac{4}{5}k-\frac{7}{10}\rfloor$                         
and the sequence 
$\boldsymbol{\epsilon}' =[0, 1, 0, 0, 1, 0, 1, 0, 0, 1]$
of length $2|m|=10$.
From this follows that
$$
\sR_{-5,7}={\qq}{\bb}{\dd}{\bb}\text{-}{\qq}{\bb}{\dd}{\bb}
=\bmatx{4}{15}{5}{19},
\quad
\sV_{-5,7}={\qq}{\bb}{\dd}{\bb}=\bmatx{1}{3}{1}{4}
$$
We also see that
$$
\sW_{(1,1)}=
{\dd}{\pp}{\qq}{\pp}\text{-}{\dd}{\pp}{\qq}{\pp}
=(RLLL)^2=
\bmatx{19}{5}{15}{4}
$$
and that $\lambda(\sW_{(1,1)})=\frac12(23+5\sqrt{21})=22.856\cdots$.

\begin{figure}[h]%[htbp]
\begin{center}
\begin{tabular}{cc}
\includegraphics[width=0.3\textwidth]{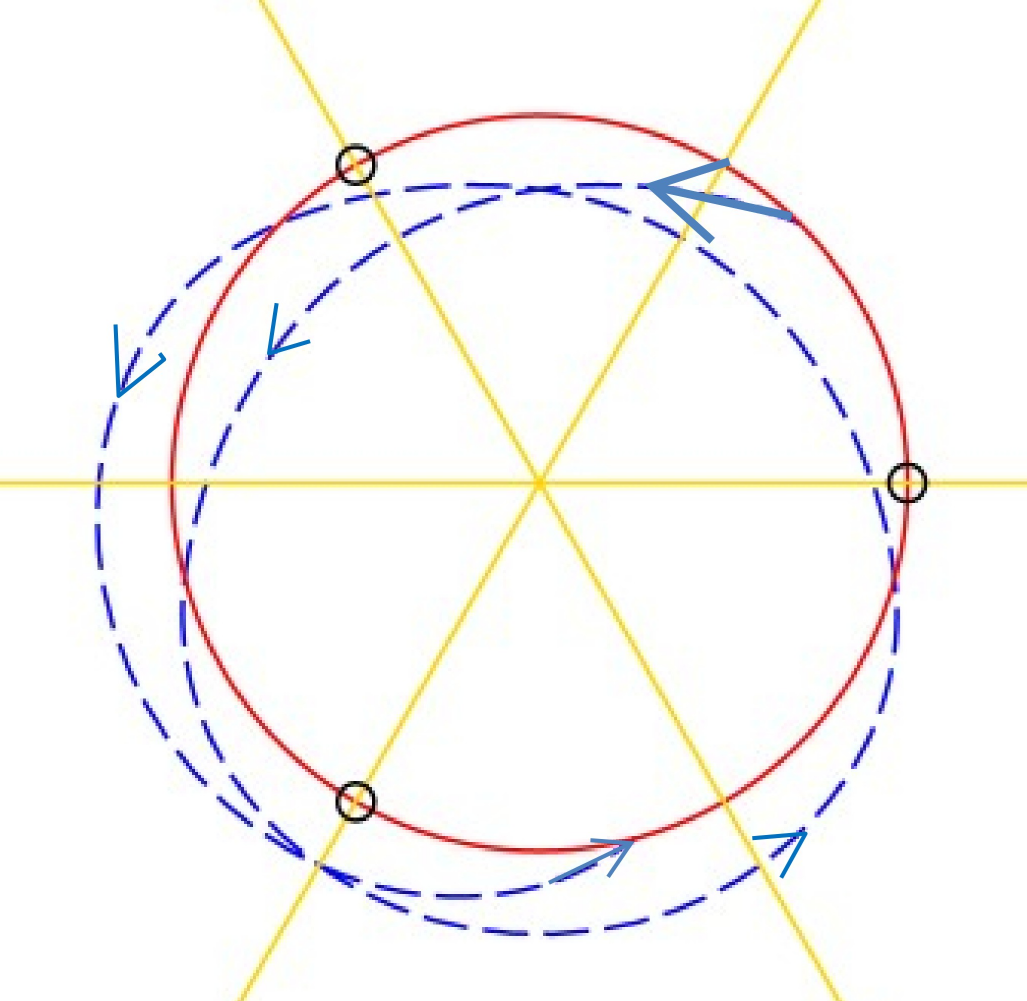}\quad
\includegraphics[width=0.3\textwidth]{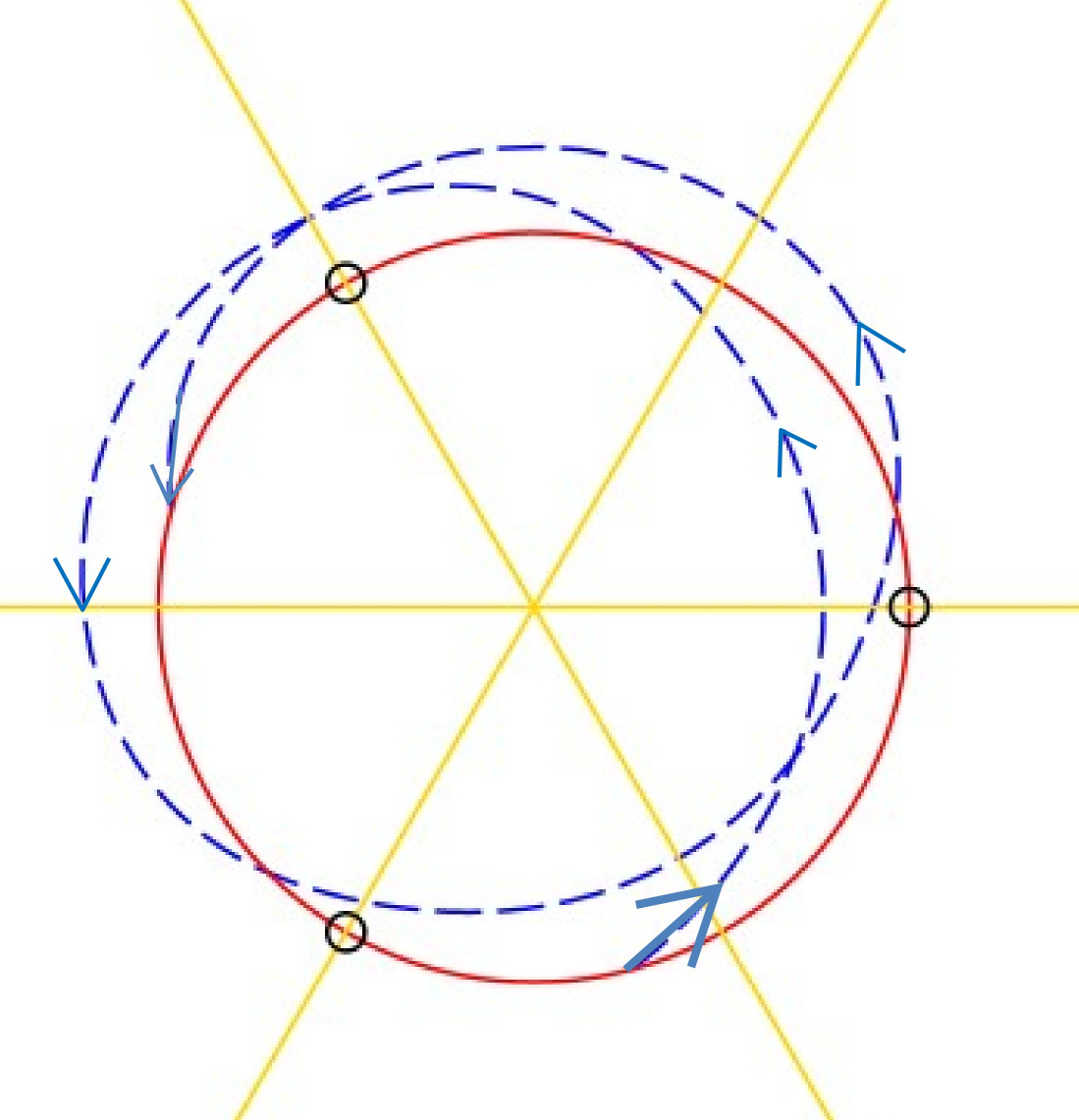}
\end{tabular}
\end{center}
\caption{Shape curve
$\psi(\Delta_{-5,7,\frac{11\pi}{10}}(t))$ on $\mathbf{P}^1_\psi$
for $-\frac{1}{240}<t<-\frac{1}{240}+\frac16$ (left)\\
and for $-\frac{1}{240}+\frac16<t< -\frac{1}{240}+\frac13$
(right).
}
\label{shape33}
\end{figure}

In the case of level 2, the standard parameters are given by
$[m,n,\ell,\bphi,t_0]= [-11, 13, -8, \frac{23\pi}{22},-\frac{1}{1056}]$ which gives
$\eps_k'=\lfloor -\frac{8}{11}k-\frac{15}{22}\rfloor$                         
and the sequence 
$\boldsymbol{\epsilon}' =[0, 1, 1, 0, 1, 0, 0, 1, 0, 0, 1, 0, 1, 1, 0, 1, 0, 0, 1, 0, 0, 1]$
of length $2|m|=22$.
From this follows that
$$
\sR_{-11,13}={\qq}{\pp}{\qq}{\bb}{\dd}{\bb}{\dd}{\bb}\text{-}{\qq}{\pp}{\qq}{\bb}{\dd}{\bb}{\dd}{\bb}
=\bmatx{16}{85}{51}{271},
\quad
\sV_{-11,13}={\qq}{\pp}{\qq}{\bb}{\dd}{\bb}{\dd}{\bb}=\bmatx{1}{5}{3}{16}.
$$
We also have
$$
\sW_{(2,1)}=
{\dd}{\bb}{\dd}{\pp}{\qq}{\pp}{\qq}{\pp}\text{-}{\dd}{\bb}{\dd}{\pp}{\qq}{\pp}{\qq}{\pp}
=(RRRLLLLL)^2=
\bmatx{271}{51}{85}{16}
$$
and $\lambda(\sW_{(2,1)})=\frac12({287+17\sqrt{285}})=286.9965\cdots$.

In the case of level 3,
the standard parameters are given by
$[m,n,\ell,\bphi,t_0]= [-17, 19, -12, \frac{35\pi}{34},-\frac{1}{2448}]$ 
which gives
$\eps_k'=\lfloor -\frac{12}{17}k-\frac{23}{34}\rfloor$                         
and the sequence 
$$\boldsymbol{\epsilon}' =[0, 1, 1, 0, 1, 1, 0, 1, 0, 0, 1, 0, 0, 1, 0, 0, 1, 0, 1, 1, 0, 1, 1, 0, 1, 0, 0, 1, 0, 0, 1, 0, 0, 1]
$$
of length $2|m|=34$.
From this follows that
$$
\sR_{-17,19}={\qq}{\pp}{\qq}{\pp}{\qq}{\bb}{\dd}{\bb}{\dd}{\bb}{\dd}{\bb}
\text{-}{\qq}{\pp}{\qq}{\pp}{\qq}{\bb}{\dd}{\bb}{\dd}{\bb}{\dd}{\bb}
=\bmatx{36}{259}{185}{1331},
\quad
\sV_{-17,19}={\qq}{\pp}{\qq}{\pp}{\qq}{\bb}{\dd}{\bb}{\dd}{\bb}{\dd}{\bb}
=\bmatx{1}{7}{5}{36}.
$$
We also have
$$
\sW_{(3,1)}=({\dd}{\bb}{\dd}{\bb}{\dd}{\pp}{\qq}{\pp}{\qq}{\pp}{\qq}{\pp})^2
=(RRRRRLLLLLLL)^2=
\bmatx{1331}{185}{259}{36}
$$
and $\lambda(\sW_{(3,1)})=\frac12({1367+37\sqrt{1365}})
=1366.999\cdots$.
\end{Example}

\begin{Example}[the second kind, level 1, slope $\frac13$]
In this case,
the standard parameters are given by
$[m,n,\ell,\bphi,t_0]= [7, -11, 6, -\frac{17\pi}{14},-\frac{1}{168}]$ which gives
$\eps_k'=\lfloor \frac{6}{7}k+\frac{11}{14}\rfloor$                         
and the sequence 
$\boldsymbol{\epsilon}' =[1, 0, 1, 0, 1, 1, 0, 1, 0, 1, 0, 1, 1, 0]$
of length $2|m|=14$.
From this follows that
$$
\sR_{7,-11}=
{\pp}{\dd}{\pp}{\dd}{\bb}{\dd}\text{-}{\pp}{\dd}{\pp}{\dd}{\bb}{\dd}
=\bmatx{142}{-39}{-91}{25}
,
\quad
\sV_{7,-11}={\pp}{\dd}{\pp}{\dd}{\bb}{\dd}=\bmatx{11}{-3}{-7}{2}.
$$
We also see that
$$
\sW_{(1,\frac13)}=
{\dd}{\pp}{\dd}{\pp}{\qq}{\pp}\text{-}{\dd}{\pp}{\dd}{\pp}{\qq}{\pp}
=(RLRLLL)^2=
\bmatx{142}{39}{91}{25}.
$$
and $\lambda(\sW_{(1,\frac13)})=\frac12({167+13\sqrt{165}})
=166.994\cdots$.
Observe that $\sW_{(1,\frac13)}$ is represented by a positive matrix
(for which the Perron-Frobenius theorem is applicable), 
whereas $\sR_{7,-11}$ is not.

\begin{figure}[h]%[htbp]
\begin{center}
\begin{tabular}{cc}
\includegraphics[width=0.3\textwidth]{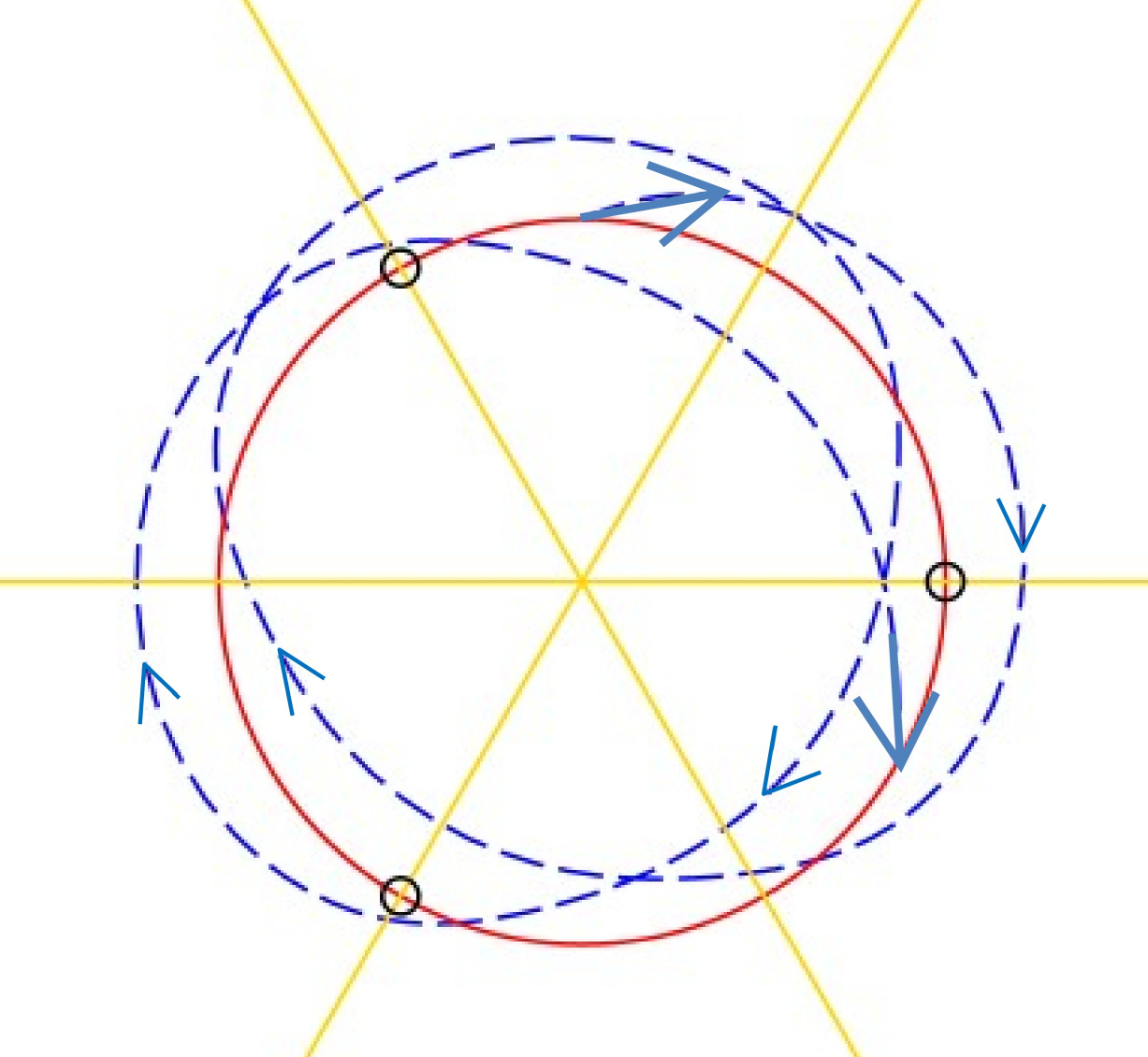}\quad
\includegraphics[width=0.3\textwidth]{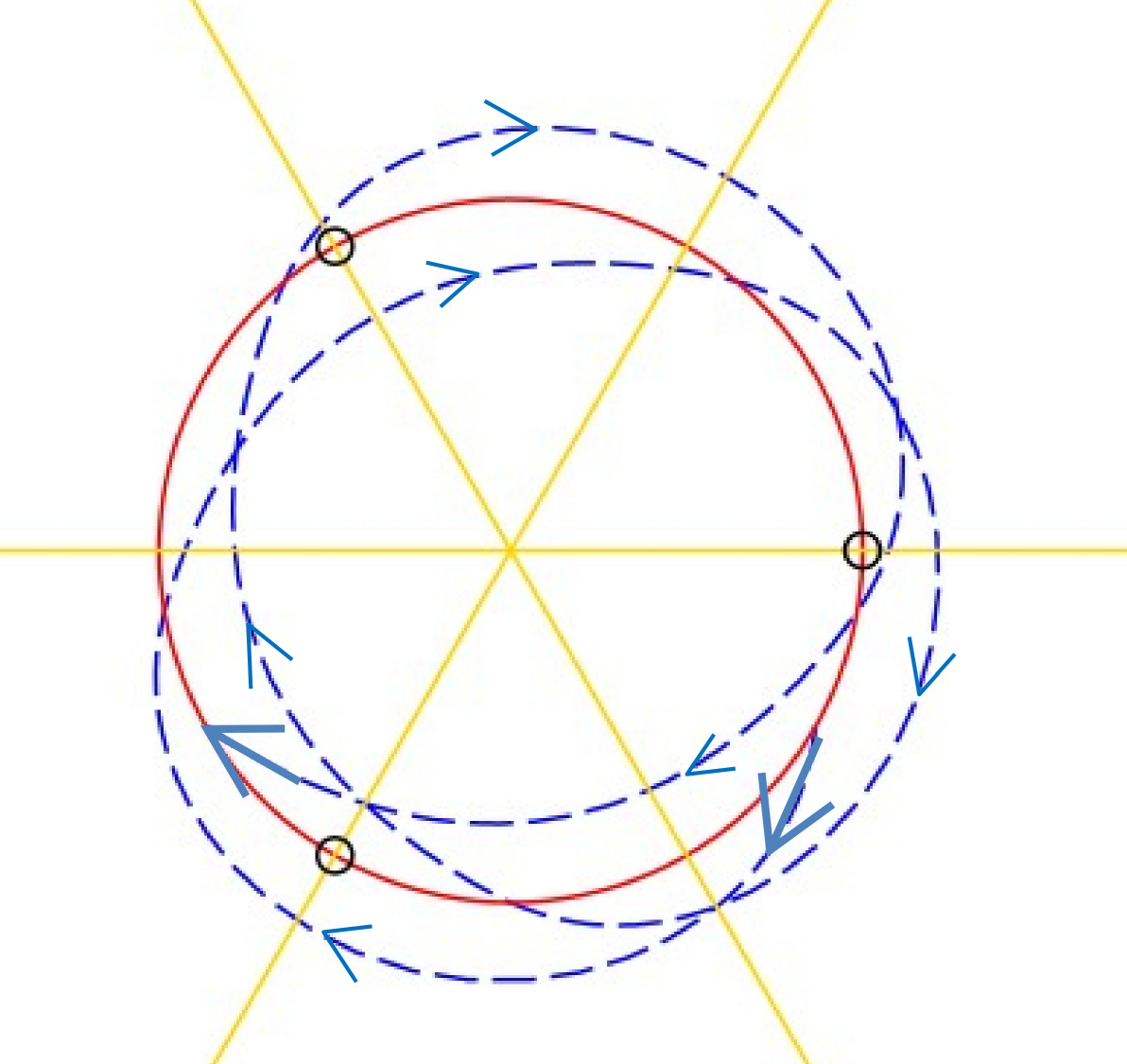}
\end{tabular}
\end{center}
\caption{Shape curve
$\psi(\Delta_{7,-11,-\frac{17\pi}{14}}(t))$ on $\mathbf{P}^1_\psi$
for $-\frac{1}{168}<t<-\frac{1}{168}+\frac16$ (left)\\
and for $-\frac{1}{168}+\frac16<t< -\frac{1}{168}+\frac13$
(right).
}
\label{shape33}
\end{figure}

\end{Example}

\begin{Example}[the second kind, level 1, slope $\frac35$]
In this case,
the standard parameters are given by
$[m,n,\ell,\bphi,t_0]= [-17, 25, -14, \frac{41\pi}{34},-\frac{1}{408}]$ which gives
$\eps_k'=\lfloor -\frac{14}{17}k-\frac{27}{34}\rfloor$                         
and the sequence 
$$
\boldsymbol{\epsilon}' =[0, 1, 0, 1, 1, 0, 1, 0, 1, 0, 0, 1, 0, 1, 0, 0, 1, 0, 1, 0, 1, 1, 0, 1, 0, 1, 0, 0, 1, 0, 1, 0, 0, 1]
$$
of length $2|m|=34$.
From this follows that
$$
\sR_{-17,25}=
({\qq}{\bb}{\qq}{\pp}{\qq}{\bb}{\qq}{\bb}{\dd}{\bb}{\qq}{\bb}{\dd}{\bb})^2
=\bmatx{12996}{49135}{23141}{87491},
\quad
\sV_{-17,25}=
{\qq}{\bb}{\qq}{\pp}{\qq}{\bb}{\qq}{\bb}{\dd}{\bb}{\qq}{\bb}{\dd}{\bb}
=\bmatx{41}{155}{73}{276}.
$$
We also have
$$
\sW_{(1,\frac35)}
=({\dd}{\pp}{\dd}{\bb}{\dd}{\pp}{\dd}{\pp}{\qq}{\pp}{\dd}{\pp}{\qq}{\pp})^2
=(RLRRRLRLLLRLLL)^2=
\bmatx{87491}{23141}{49135}{12996}
$$
and $\lambda(\sW_{(1,\frac35)})=\frac12({100487+951\sqrt{11165}})
=100487.000\cdots$.
\end{Example}

\medskip
{\it Acknowledgement}:
The authors thank the organizers of the workshops
``Riemann sufaces and related topology 2021''
(Nariya Kawazumi et.al.) at University of Tokyo
in August 16--19, 2021
and ``Combinatorics and Arithmetic for Physics''
(by G\'erard H.E. Duchamp et. al.)
at IHES, Bures-sur-Yvette France, November 19--21, 2025,
on the occasions of which the results of 
our series of collaboration were presented.
The present work has been partly supported by 
JSPS Kakenhi  JP20H00115, JP21K03247, JP26K06807, JP25K21993,
JP26K00600.
	
\section*{Tool Use Disclosure}
No generative AI or large language models were used in the research, proving, computation, 
or writing of this manuscript. Symbolic and numerical computations, as well as the graphical 
figures, were produced using Maple or Python. 
All mathematical results and visual representations were independently verified by the authors. 
The manuscript was typeset using \LaTeX{} via TeXworks.

\end{document}